\documentclass[11pt, reqno, a4paper]{amsart}
\usepackage[T1]{fontenc}
\usepackage{graphicx}
\usepackage{float}
\usepackage{tikz}
\usepackage{etoolbox}
\usepackage{xcolor}
\usepackage[a4paper,margin=1in]{geometry}
\usepackage{amsmath,amssymb,amsthm,mathtools,mathrsfs}
\usepackage{enumitem,centernot}
\usepackage{hyperref}

\newtheorem{theorem}{Theorem}[section]
\newtheorem{corollary}[theorem]{Corollary}
\newtheorem{lemma}[theorem]{Lemma}
\newtheorem{proposition}[theorem]{Proposition}
\theoremstyle{definition}
\newtheorem{definition}[theorem]{Definition}
\newtheorem{remark}[theorem]{Remark}
\newtheorem{example}[theorem]{Example}
\theoremstyle{plain}

\AtBeginEnvironment{definition}{\vspace{0.2em}}
\AtEndEnvironment{definition}{\vspace{0.2em}}
\AtBeginEnvironment{remark}{\vspace{0.2em}}
\AtEndEnvironment{remark}{\vspace{0.2em}}
\AtBeginEnvironment{lemma}{\vspace{0.2em}}
\AtEndEnvironment{lemma}
{\vspace{0.2em}}
\AtBeginEnvironment{theorem}{\vspace{0.2em}}
\AtEndEnvironment{theorem}{\vspace{0.2em}}

\newcommand{\diam}{\text{\rm diam}}
\newcommand{\asd}{\mathrm{asdim}_B}
\newcommand{\sasd}{\mathrm{asdim}^*_B}
\newcommand{\asi}{\mathrm{asi}_B}
\newcommand{\sasi}{\mathrm{asi}^*_B}
\newcommand{\F}{\mathfrak{F}}
\newcommand{\lex}{\leq_{\mbox{\rm\scriptsize lex}}}
\newcommand{\slex}{<_{\mbox{\rm\scriptsize lex}}}
\newcommand{\gp}{{\mbox{\rm\scriptsize gp}}}

\title[Strong Borel Asymptotic Dimension and Commuting Function Graphs]{Strong Borel Asymptotic Dimension and Commuting Function Graphs}
\author{Su Gao}
\address{School of Mathematical Sciences and LPMC, Nankai University, Tianjin 300071, P.R. China}
\email{sgao@nankai.edu.cn}
\thanks{The authors acknowledge the partial support of National Science Foundation of China (NSFC) grant 12271263 and the Fundamental Research Funds for the Central Universities for their research.}
\author{Xiangxi Hu}
\address{School of Mathematical Sciences and LPMC, Nankai University, Tianjin 300071, P.R. China}
\email{xxhu@mail.nankai.edu.cn}

\author{Jie Zou}
\address{School of Mathematical Sciences and LPMC, Nankai University, Tianjin 300071, P.R. China}
\email{jzou@mail.nankai.edu.cn}

\begin{document}

\begin{abstract}
In this paper we study the strong Borel asymptotic dimension and some related notions. 
The strong Borel asymptotic dimension is a natural generalization of Borel asymptotic dimension, which was originally introduced to study hyperfiniteness and combinatorial properties of locally finite Borel graphs. 
In this paper we consider locally countable Borel graphs.
We first establish some equivalent characterizations of finite strong Borel asymptotic dimension in the context of Borel extended metric spaces with countable finite-distance equivalence relations. Then we obtain further characterizations in the context of graphs generated by commuting countable-to-one Borel functions. We also characterize the finiteness of  a related notion, the Borel asymptotic separation index, for commuting function graphs. These characterizations give many sufficient conditions for the relevant equivalence relations to be hyperfinite; in both contexts we prove some more sufficient conditions for hyperfiniteness which do not involve strong Borel asymptotic dimension.

\end{abstract}
\maketitle
\tableofcontents

\section{Introduction}
The notion of Borel asymptotic dimension was introduced by Conley, Jackson, Marks, Seward and Tucker-Drob in \cite{ConleyJacksonMarksSewardTuckerDrob2023} as a novel tool to study the Borel combinatorics of Borel graphs.  Finite Borel asymptotic dimension has far-reaching consequences for the combinatorial and descriptive set-theoretic properties of a Borel graph and its connectedness relation. For instance, it follows from results of \cite{ConleyJacksonMarksSewardTuckerDrob2023} that if a locally finite Borel graph has finite Borel asymptotic dimension, then its connectedness relation is hyperfinite and its Borel chromatic number is at most $2\chi-1$, where $\chi$ is the standard chromatic number of the graph. Since then, the Borel asymptotic dimension has become a standard tool to study hyperfiniteness and other Borel combinatorial properties of locally finite Borel graphs, which include the important class of Schreier graphs of Borel actions of marked groups, i.e., countable groups with a specific finite set of generators. For example, Borel asymptotic dimension has been used to prove the hyperfiniteness of slowly growing graphs in \cite{BERNSHTEYN2025110290,GMRS26} and more recently, the hyperfiniteness of bounded-to-one actions of commutative monoids \cite{ShinkoWeilacherYuCommutingFunctions, WYZ26}.

For the hyperfiniteness of general locally countable Borel graphs, the method offered from \cite{ConleyJacksonMarksSewardTuckerDrob2023} is to write them as increasing unions of locally finite Borel graphs and then examine the Borel asymptotic dimensions of these Borel subgraphs. 


In \cite{GHZ26}, the present authors took a different approach to studying \emph{locally countable} Borel graphs generated by commuting Borel functions. We introduced a new notion of \emph{strong Borel asymptotic dimension} and noted that if a locally countable Borel graph has finite strong Borel asymptotic dimension, then its connectedness relation is hyperfinite. A similar concept was also mentioned in \cite{GMRS26}.

Another related notion introduced in \cite{ConleyJacksonMarksSewardTuckerDrob2023} is the \emph{asymptotic separation index}. 
It has numerous applications in Borel edge coloring in \cite{QianWeilacher,BowenWeilacher,Weilacher2024,Murray2026}, Borel matchings in \cite{BernshteynBowenWeilacher2026}, and embeddings of Borel graphs into grids in \cite{BernshteynYuGrids2026}.
For graphs of finite asymptotic separation index, Bernshteyn and Weilacher \cite{BernshteynWeilacher2025} proved a Borel version of the Lov\'asz Local Lemma and used randomized LOCAL algorithms to obtain Borel colorings.

In the first part of this paper we study the notion of strong Borel asymptotic dimension more systematically. As in \cite{ConleyJacksonMarksSewardTuckerDrob2023}, we work with Borel extended metric spaces whose finite-distance equivalence relations are countable. Our first main result gives several equivalent conditions for finite strong Borel asymptotic dimension, as follows.

\begin{theorem}
     Let $(X,\rho)$ be a Borel extended metric space with $E_\rho$ countable. If $\asd(X,\rho)<\infty$, then the following statements are equivalent:
    \begin{enumerate}
        \item $\sasd(X,\rho)<\infty$.
        \item $\sasd(X,\rho)=\asd(X,\rho)=\mathrm{asdim}(X,\rho)$.
        \item $\sasi(X,\rho)<\infty$.
        \item $\sasi(X,\rho)\le 1$.
        \item Every uniformly bounded Borel equivalence relation on $X$ is smooth.
        \item Every bounded Borel equivalence relation on $X$ is smooth.
    \end{enumerate}
\end{theorem}

In addition, under the weaker hypothesis $\operatorname{asdim}(X,\rho)<\infty$, we also show the equivalence of (1)--(4). Moreover, we recover most of the results of \cite{ConleyJacksonMarksSewardTuckerDrob2023} with ``strong Borel asymptotic dimension'' replacing ``Borel asymptotic dimension'', and with ``locally countable'' replacing ``locally finite'' (or with the properness requirement for the Borel extended metric removed).

In the second part of this paper, we continue our study of graphs generated by commuting countable-to-one Borel functions. Following the approach of Gao and Jackson \cite{GaoJackson2015}, we developed a theory of Borel marker decompositions in \cite{GHZ26} to study hyperfiniteness and other Borel combinatorial properties of these graphs.
Let $F(X)$ be the free part of the action generated by $f_1,\dots,f_n$. In \cite[Theorem~1.2]{GHZ26}, we used Borel marker decompositions to prove that $F(X)$ has finite strong Borel asymptotic dimension if there is a constant $C\in\mathbb N^+$ such that for every $r\in\mathbb N^+$ there is a Borel $r$-forward-independent hitting set $H_r\subseteq F(X)$ with syndeticity $Cr$.

Here we prove the converse and show that one can take $C=2n$. In fact, as the following theorem shows, it suffices to assume that the hitting sets have bounded syndeticity for each $r$, with no prescribed dependence on $r$.

\begin{theorem}
Let $X$ be a standard Borel space, $n\in\mathbb{N}^+$, and $f_1,\dots,f_n\colon X\to X$ be commuting countable-to-one Borel functions. Let $\rho$ be the graph metric of $G_{f_1,\dots,f_n}$. Let $F(X)$ be the free part of $G_{f_1,\dots, f_n}$. Assume $F(X)$ is nonempty. Then the following statements are equivalent:
\begin{enumerate}
 \item $\sasd(F(X),\rho)<\infty$.
 \item $\sasd(F(X),\rho)=\asd(F(X),\rho)=\mathrm{asdim}(F(X),\rho)=n$.
 \item For every $r\in\mathbb N^+$,
    $\chi_B(G_r)<\infty$.
 \item For every $r\in\mathbb N^+$, there exists a Borel
    $r$-forward-independent hitting set
    $H\subseteq F(X)$ for $G_{f_1,\ldots,f_n}\upharpoonright F(X)$
    with syndeticity $2nr$.
 \item For every $r\in\mathbb N^+$, there exists a Borel $r$-forward-independent hitting set $H\subseteq F(X)$ for $G_{f_1,\dots,f_n}\upharpoonright F(X)$ with bounded syndeticity.
\end{enumerate}    
\end{theorem}

In clause (3) the graph $G_r$ is an auxiliary graph we call the $r$-proximity graph (defined in Section 4). 

The notion of $r$-forward-independent hitting set in the case of one Borel function ($n=1$) was introduced by Greb\'{\i}k and Higgins in \cite{GH26}, who also proved that, when $n=1$, finite Borel asymptotic dimension on the free part is equivalent to the existence of a Borel $r$-forward-independent hitting set for every $r\in \mathbb{N}^+$ (note that this does not require bounded syndeticity). We will give an example to show that, when $n\geq 2$, the equivalence no longer holds if bounded syndeticity is not assumed.

We also have the following version of the theorem on the whole space.

\begin{theorem}
Let $X$ be a standard Borel space, $n\in\mathbb{N}^+$, and $f_1,\ldots,f_n\colon X\to X$ be commuting countable-to-one Borel functions.
Let $\rho$ be the graph metric of $G_{f_1,\ldots,f_n}$.
The following statements are equivalent:
\begin{enumerate}
    \item $\sasd(X,\rho)<\infty$.
    \item
    $\sasd(X,\rho)=\asd(X,\rho)=\mathrm{asdim}(X,\rho)<\infty$.
    \item For every $r\in\mathbb N^+$, there is $s\in\mathbb N$ such that $\chi_B(G_r^s)<\infty$.
    \item For every $r\in\mathbb N^+$, there are $s\in\mathbb N$ and a Borel $G_r^s$-independent hitting set $H\subseteq X$ with syndeticity $2nr$.
    \item For every $r\in\mathbb N^+$, there are $s\in\mathbb N$ and a Borel $G_r^s$-independent hitting set $H\subseteq X$ with bounded syndeticity.
\end{enumerate}
\end{theorem}

We call the auxiliary graph $G^s_r$ in clause (3) the $s$-strong $r$-proximity graph and will define it in Section 4.

In case the functions $f_1, \dots, f_n$ are bounded-to-one, it is easy to see that the equivalent conditions in the above theorem hold. Thus our technique gives another proof of a recent theorem of Shinko, Weilacher and Yu \cite{ShinkoWeilacherYuCommutingFunctions} that the connectedness relation of a graph generated by a countable family of commuting bounded-to-one Borel functions is hyperfinite. A more recent theorem of Wang, Yu and Zhu \cite{WYZ26} shows that $\asd(X,\rho)=\mathrm{asdim}(X,\rho)\leq n$ when $f_1, \dots, f_n$ are bounded-to-one. Our technique does not give this sharp bound.







In the third part of this paper, we study the strong Borel asymptotic separation index and the Borel asymptotic smooth separation index.
In \cite{ConleyJacksonMarksSewardTuckerDrob2023}, the authors asked whether the Borel asymptotic separation index,
if finite, is at most one. Weilacher \cite{WeilacherMeasureASI2021} also asked whether finite Borel asymptotic separation index implies hyperfiniteness for locally finite Borel graphs. Greb\'{\i}k and Higgins \cite{GH26} observed that the first question has a positive answer for graphs generated by a single acyclic Borel function.

We answer both questions positively for Borel graphs generated by finitely many commuting countable-to-one Borel functions.
The following characterization uses the stable part $\mathcal{S}(X)$, studied by Shinko, Weilacher and Yu \cite{ShinkoWeilacherYuCommutingFunctions}.

\begin{theorem} Let $X$ be a standard Borel space, $n\in\mathbb{N}^+$, and $f_1,\dots, f_n\colon X\to X$ be commuting countable-to-one Borel functions. Let $\rho$ be the graph metric on $G_{f_1,\dots, f_n}$. Then the following statements are equivalent:
\begin{enumerate}
\item $\operatorname{asi}_B(X, \rho)<\infty$.
\item $\sasi(X,\rho)\leq 1$.
\item $\sasi(\mathcal{S}(X), \rho\upharpoonright \mathcal{S}(X))\leq 1$.
\item $\sasd(\mathcal{S}(X),\rho\upharpoonright \mathcal{S}(X))\leq n$.
\item There is a Borel complete section $A\subseteq X$ such that $\operatorname{asi}_B(A,\rho\upharpoonright A)<\infty$.
\item For every Borel subset $A\subseteq X$, $\asi(A,\rho\upharpoonright A)\leq 1$.
\item For any $r\in\mathbb{N}^+$ there is a Borel $G^r_r$-independent hitting set $H\subseteq \mathcal{S}(X)$ for $G_{f_1,\dots, f_n}\upharpoonright \mathcal{S}(X)$ with syndeticity $2nr$.
\end{enumerate}
Moreover, if any of the statements holds, then $E_\rho$ is hyperfinite.
\end{theorem}

We also show that, for commuting function graphs, the finiteness of the (strong) Borel asymptotic separation index and of the Borel asymptotic smooth separation index are the same, and thus they both imply hyperfiniteness. 

The following theorem characterizes the finiteness of the Borel asymptotic separation index in terms of the free parts of graphs generated by nonempty subfamilies of the given functions.

\begin{theorem} Let $X$ be a standard Borel space, $n\in\mathbb{N}^+$, and $f_1,\dots, f_n\colon X\to X$ be commuting countable-to-one Borel functions. Let $\rho$ be the graph metric of $G_{f_1,\dots, f_n}$. For every $I\subseteq \{1,\dots, n\}$, let $F_I(X)$ be the free part of $G_I=G_{\{f_i\colon i\in I\}}$, and let $\rho_I$ be the corresponding graph metric. Then the following statements are equivalent:
\begin{enumerate}
\item $\asi(X,\rho)<\infty$.
\item $\asi(F(X), \rho\upharpoonright F(X))<\infty$ and for every $I\subseteq\{1,\dots, n\}$ with $|I|=n-1$, $\asi(X,\rho_I)<\infty$.
\item For every nonempty $I\subseteq\{1,\dots,n\}$, $\asi(F_I(X), \rho_I\upharpoonright F_I(X))<\infty$.
\item For every nonempty $I\subseteq\{1,\dots, n\}$, $\asd(F_I(X), \rho_I\upharpoonright F_I(X))\leq |I|$.
\end{enumerate}
\end{theorem}

In the final part of this paper we prove more hyperfiniteness results. The following theorem relates hyperfiniteness of all commuting function graphs to the hyperfiniteness of their free parts.

\begin{theorem} For any $N\in\mathbb{N}^+$, the following statements are equivalent:
\begin{enumerate}
\item Every graph generated by $N$ commuting countable-to-one Borel functions is hyperfinite.
\item The free part of every graph generated by $n$ commuting countable-to-one Borel functions is hyperfinite for every $1\leq n\leq N$.
\item The nonfree part of every graph generated by $N+1$
commuting countable-to-one Borel functions is hyperfinite.
\end{enumerate}
In particular, when $N=2$, $E_{f_1,f_2}$ is hyperfinite if and only if $E_{f_1,f_2}\upharpoonright F(X)$ is hyperfinite.
\end{theorem}

Using a theorem of Naryshkin and Vaccaro \cite{hyperuamenable}, we obtain the following two results relating hyperfiniteness to treeability.

\begin{theorem} Let $(X, \rho)$ be a Borel extended metric space with $E_\rho$ countable. If $\sasi(X, \rho)<\infty$ and $E_\rho$ is treeable, then $E_\rho$ is hyperfinite.
\end{theorem} 

\begin{theorem}
    Let $X$ be a standard Borel space, and let
$\{f_i\}_{i\ge1}$ be a countable sequence of commuting countable-to-one
 Borel functions on $X$.
Then $E_{\{f_i\}_{i\ge1}}$ is hyperfinite if and
only if it is treeable.
\end{theorem}

Finally, we give a sufficient condition for hyperfiniteness in the finite-to-one case. The condition holds for pairwise $*$-commuting (defined in Section 6) finite-to-one Borel functions.

\begin{theorem}
   Let $X$ be a standard Borel space, and let $\{f_i\}_{i\ge1}$ be a sequence of commuting finite-to-one  Borel functions on $X$.
Suppose that for every $i\ge1$ there is a Borel function $\varphi_i:X\to\mathbb N^+$ such that $|f_i^{-1}(f_i(x))|\le \varphi_i(x)$, and $\varphi_i(f_j(x))=\varphi_i(x)$ for $i\ne j$ and $x\in X$.
Then $E_{\{f_i\}_{i\ge1}}$ is hyperfinite.

\end{theorem}

We note that a recent preprint by Bursics, Imolay-Kocsis, Lyons and Vidny\'{a}nszky \cite{BIKLV26} announced an example of two commuting Borel functions (one of which is uncountable-to-one) $f_1, f_2$ where $E_{f_1,f_2}$ is not hypersmooth. We still do not have such examples where the functions are countable-to-one.

\medskip
\noindent\textbf{Acknowledgments.} 
We thank Andrew Marks, Forte Shinko, Zolt\'{a}n Vidny\'{a}nszky, Xu Wang, Felix Weilacher and Jing Yu for helpful discussions on the topics of this paper. 
We are especially grateful to Felix Weilacher for suggestions which motivated part of this work. Part of this research was completed while all the authors were attending the BIRS-IASM Workshop on Descriptive Set Theory, Borel Dynamics and Borel Combinatorics (26w5535). We thank the IASM and the BIRS for the hospitality and support.

\section{Preliminaries}

\subsection{Commuting functions on a set}
We fix some notation specific for presenting compositions of commuting functions on a set. 

Let $X$ be a set. Recall that two functions $f,g\colon X\to X$ \emph{commute} if
$f\circ g=g\circ f$, and a collection of functions is
\emph{commuting} if any two of its members commute. When there is no danger of confusion, we write $fg$ for $f\circ g$ and $f^2$ for $f\circ f$; this notational convention also extends to compositions of multiple functions.

Suppose $f_1,\dots, f_n\colon X\to X$ are commuting functions. A typical composition of the functions has the form
$$ f_1^{\alpha_1}\cdots f_n^{\alpha_n} $$
for some $\alpha_1,\dots, \alpha_n\in\mathbb{N}$. For brevity, we write this composition as $f^{\alpha}$ for $\alpha=(\alpha_1,\dots, \alpha_n)\in\mathbb{N}^n$. 

We also use the following notation for the indices. 
For $r\in\mathbb{N}$, we write $\vec{r}=(r,\dots, r)\in\mathbb{N}^n$. 
Let $\alpha=(\alpha_1,\dots, \alpha_n)\in\mathbb{Z}^n$ and 
$\beta=(\beta_1,\dots, \beta_n)\in\mathbb{Z}^n$.  We write 
$$\alpha+\beta=(\alpha_1+\beta_1,\dots, \alpha_n+\beta_n) \quad \mbox{and}\quad \alpha\cdot \beta=(\alpha_1\cdot \beta_1, \dots, \alpha_n\cdot\beta_n). $$

We write $\alpha\leq \beta$ if for all $1\leq i\leq n$, $\alpha_i\leq \beta_i$. 
We write 
$$\min(\alpha, \beta)=(\min\{\alpha_1, \beta_1\}, \dots, \min\{\alpha_n, \beta_n\})$$ and
$$ \max (\alpha,\beta)=(\max\{\alpha_1,\beta_1\},\dots,\max\{\alpha_n,\beta_n\}).$$
Then $\min(\alpha, \beta)$ is the $\leq$-largest element $\gamma\in \mathbb{Z}^n$ such that $\gamma\leq \alpha, \beta$, and $\max(\alpha,\beta)$ is the $\le$-least element $\gamma'$ such that $\alpha,\beta\le \gamma'$.

In addition, we write $\eta=\beta-\alpha$ if $\beta=\alpha+\eta$. For $\alpha\in\mathbb{Z}^n$, let
$$\|\alpha\|_1=\displaystyle\sum_{i=1}^n |\alpha_i|\quad \mbox{ and }\quad \|\alpha\|_\infty=\max_{1\leq i\leq n}|\alpha_i|. $$

\subsection{Basics in descriptive set theory}
We recall some notions from descriptive set theory. 
For background, see \cite{Kechris1995}.

A topological space $X$ is \emph{Polish} if it is separable and completely metrizable.
A \emph{standard Borel space} is a measurable space $(X,\mathcal{B})$ such that $\mathcal{B}$ is the $\sigma$-algebra generated by some Polish topology on $X$; sets in $\mathcal{B}$ are called \emph{Borel sets}.

A function on a standard Borel space is said to be a \emph{Borel function} if the preimage of every Borel set is also Borel.
Let $X$ be a standard Borel space. A Borel function $f\colon X\to X$ is \emph{countable-to-one} (respectively, \emph{finite-to-one}) if for each $x\in X$, $f^{-1}(x)=\{y\in X\colon f(y)=x\}$ is countable (respectively, finite). A finite-to-one Borel function $f\colon X\to X$ is \emph{bounded-to-one} if there is some $M\in\mathbb N$ such that for any $x\in X$, we have $|f^{-1}(x)|\le M$.

\begin{definition}
    Let $X$ be a standard Borel space and let $f_1,\dots,f_n$ be commuting Borel functions on $X$. The \emph{free part} of $f_1,\dots, f_n$ is 
    $$  F_{f_1,\dots, f_n}(X)=\left\{x\in X\colon   \mbox{ for any $\alpha,\beta\in \mathbb{N}^n$,  $f^{\alpha}(x)=f^\beta(x)$ implies  $\alpha=\beta$}\right\}.   $$
    For a countable sequence $\mathcal F=\{f_i\}_{i\ge1}$  of commuting functions, set
$$
F_{\mathcal F}(X)=\bigcap_{n\ge1}F_{f_1,\dots,f_n}(X).
$$
When the generating functions are clear
from the context, we simply write $F(X)$.
\end{definition}

We will need the following uniformization theorem of Arsenin--Kunugui (see \cite[Theorem 18.18]{Kechris1995}) for Borel sets with
$\sigma$-compact sections.

\begin{theorem}[Arsenin--Kunugui]
\label{thm: arsenin-kunugui}
Let $X$ be a standard Borel space, $Y$ a Polish space, and $R\subseteq X\times Y$  a
Borel set whose section
$R_x=\{y\in Y\colon (x,y)\in R\}$
is nonempty and $\sigma$-compact for every $x\in X$. Then there is a
Borel function $f\colon X\to Y$ such that $(x,f(x))\in R$ for every
$x\in X$.
\end{theorem}

\subsection{Background in Borel combinatorics} We recall some standard notions in Borel combinatorics. A standard reference is \cite{KechrisMarks2020}.

Let $X$ be a standard Borel space.
We say that $G=(X,R)$ is a \emph{Borel graph} if $R\subseteq X\times X$ is a Borel, symmetric, and irreflexive relation. For a Borel graph $G=(X,R)$, its restriction to a Borel subset $A\subseteq X$ is defined by $G\upharpoonright A=(A,R\cap (A\times A))$. For $G=(X,R)$, $H\subseteq X$ is \emph{$G$-independent} if for any $x\ne y\in H$, $(x,y)\notin R$.
The \emph{connectedness relation} $E_G$ is an equivalence relation on $X$ defined by
$$ x\, E_G\, y\iff \mbox{ $x$ and $y$ belong to the same connected component of $G$}. $$

A Borel graph $G$ is \emph{locally countable} (respectively, \emph{locally finite}) if for every vertex $x\in X$, its degree
$|R_x|$ is countable (respectively, finite), where
$R_x=\{y\in X\colon (x,y)\in R\}$
is the neighborhood of $x$.

We next recall the definition of the Borel chromatic number.

\begin{definition}
Let $G=(X,R)$ be a Borel graph.  A \emph{Borel proper coloring} of $G$ is a Borel function $c\colon X\to Y$ with $Y$ a Polish space such that 
$$
xRy \ \Longrightarrow\ c(x)\neq c(y)\qquad \text{for }x,y\in X.
$$
The minimum of $\{|Y|\colon \mbox{there is a Borel proper coloring $c\colon X\to Y$} \}$  is called the \emph{Borel chromatic number} of $G$, denoted by $\chi_B(G)$.
\end{definition}

In this paper, we mainly consider graphs generated by functions.
We now introduce the relevant definitions.

\begin{definition}
Let $X$ be a standard Borel space, $n\in\mathbb{N}^+$, and $f_1,\dots,f_n\colon X\to X$
be Borel functions. We denote by
$G_{f_1,\ldots,f_n}=(X,R)$
the undirected \emph{graph generated by $f_1,\ldots,f_n$}, where
$$
xRy
 \Longleftrightarrow 
x\neq y
\ \text{ and }\
\exists\,1\le i\le n\ \bigl[\, f_i(x)=y \mbox{ or } f_i(y)=x\,\bigr].
$$
\end{definition}
\vskip -18pt 
For simplicity, we denote the connectedness relation of $G_{f_1,\dots, f_n}$ by
$E_{f_1,\dots,f_n}$. 
For a countable family $\mathcal F=(f_i)_{i\ge1}$, put $G_{\mathcal F}=\bigcup_{n\ge1}G_{f_1,\ldots,f_n}$. Its connectedness relation is $E_{\mathcal F}=\bigcup_{n\ge1}E_{f_1,\ldots,f_n}$.

We generalize the following concepts defined in \cite{GHZ26} (their versions for one function were introduced in \cite{GH26}).

\begin{definition}
Let $X$ be a standard Borel space, $n\in\mathbb{N}^+$, and $f_1,\dots,f_n\colon X\to X$
be commuting Borel functions. Let $M\in \mathbb{N}$ and $r>0$.
\begin{enumerate}
\item A Borel set
$H\subseteq X$ is \emph{hitting} for
$G_{f_1,\ldots,f_n}$ if, for every $x\in X$, there exists
$\alpha\in\mathbb{N}^n$ such that
$f^\alpha(x)\in H$. Moreover, we say that $H$ has \emph{syndeticity} $M$ if for every $x\in X$ there exists
$\alpha\in\mathbb{N}^n$ with $\|\alpha\|_1\leq M$ such that
$f^\alpha(x)\in H$. The set $H$ has \emph{bounded syndeticity} if it has syndeticity $M$ for some $M$.
\item
 A Borel set
$H\subseteq X$ is \emph{$r$-forward-independent} for
$G_{f_1,\ldots,f_n}$ if, for all distinct $x,y\in H$, we have
$f^\alpha(x)\neq f^\beta(y)$
whenever
$\alpha, \beta \in ([0,r]\cap\mathbb{N})^n$
and
$\alpha\cdot\beta=\vec{0}$.
\end{enumerate}
\end{definition}

Moreover, we say $H\subseteq F(X)$ has one of the above properties for $G_{f_1,\dots,f_n}\upharpoonright F(X)$ if that property holds for $G_{f_1\upharpoonright F(X),\dots,f_n\upharpoonright F(X)}$, where $f_i\upharpoonright F(X)$ is the restriction of $f_i$ to $F(X)$. 

\subsection{Borel equivalence relations} A standard reference is \cite{Gao2008}.

An equivalence relation $E$ on a standard Borel space $X$ is a \emph{Borel equivalence relation} if $E$ is a Borel subset of $X\times X$; $E$ is \emph{countable} (respectively, \emph{finite}) if each $E$-equivalence class is countable (respectively, finite).
A set $A\subseteq X$ is a \emph{complete section} for $E$ if it meets every $E$-class.
A countable Borel equivalence relation is called \emph{hyperfinite} if it can be written as an increasing union of finite Borel equivalence relations. 
A Borel graph is called \emph{hyperfinite} if its connectedness relation is hyperfinite.

Let $X$ be a standard Borel space, $\Gamma$ a countable group, and $\Gamma\curvearrowright X$ a Borel action of $\Gamma$ on $X$. The \emph{orbit equivalence relation} $E_\Gamma$ of the action $\Gamma\curvearrowright X$ is defined by  
$$x\, E_\Gamma\, y\iff \exists \gamma\in \Gamma\ \gamma\cdot x=y.$$

A basic fact about countable Borel equivalence relations is the Feldman-Moore theorem (see, e.g. \cite[Theorem 7.1.4]{Gao2008}), which states that every countable Borel equivalence relation is the orbit equivalence relation of a Borel action of a countable group.

Let $E$ be a countable Borel equivalence relation on a standard Borel space $X$. 
A \emph{selector} for $E$ is a function $s\colon X\to X$ such that for any $(x,y)\in E$, $s(x)=s(y)$ and $s(x)Ex$. 
We say that $E$ is \emph{smooth} if there is a Borel selector for $E$. 
Every finite Borel equivalence relation is smooth. 
Moreover, every Borel subequivalence relation of a countable smooth Borel equivalence relation is smooth (see \cite[Proposition~1.2.3]{CM17}).
An equivalence relation $E$ is \emph{hypersmooth} if $E$ can be written as an increasing union of smooth Borel equivalence relations. 
Every hypersmooth countable Borel equivalence relation is hyperfinite (\cite[Theorem 5.1 (3)]{DoughertyJacksonKechris1994}).

Let $X$ be a set. A function $\rho\colon X\times X\to [0, +\infty]$ is called an \emph{extended metric} if $\rho$ can take the value $+\infty$ but otherwise satisfies the defining properties of a metric.  If $X$ is a standard Borel space and $\rho\colon X\times X\to [0, +\infty]$ is an extended metric that is a Borel function, then $\rho$ is called a \emph{Borel} extended metric and  $(X,\rho)$ is called a \emph{Borel extended metric space}. The \emph{finite-distance equivalence relation} is defined by $E_\rho=\{(x,y)\in X\times X\colon \rho(x,y)<+\infty\}$. If $\rho$ is a Borel extended metric, then $E_\rho$ is Borel.
For any Borel subset $A$ of $X$, $(A,\rho\upharpoonright A)$ is a Borel extended metric space, where $\rho\upharpoonright A$ denotes the restriction of $\rho$ to $A\times A$.

For any Borel graph $G=(X,R)$, we define the
\emph{graph (extended) metric} $\rho_G$ on $X$ by letting
$\rho_G(x,y)$ be the length of the shortest path
in $G$ from $x$ to $y$, with $\rho_G(x,y)=+\infty$
if no such path exists (or equivalently, if $x$ and $y$ belong to different connected components of $G$). Then $E_{\rho_G}=E_G$, that is, the finite-distance equivalence relation for $\rho_G$ coincides with the connectedness relation for $G$. 
If $G$ is locally countable, then $E_{G}$ is Borel and  $\rho_G$ is
a Borel extended metric.

The following notions of u-amenability and hyper-u-amenability were introduced in \cite{hyperuamenable}.

 \begin{definition}
            Let $(X,\rho)$ be a Borel extended metric space and let $E$ be a countable Borel equivalence relation on $X$. 
We say that $E$ is \emph{u-amenable} with respect to $\rho$ if $E\subseteq E_\rho$ and if there are Borel maps $$\lambda_n\colon  E\to \mathbb R_{\ge 0},\ n\in \mathbb N,$$
            such that, letting $\lambda_{n,x}(\cdot)=\lambda_n(x,\cdot)$, the following hold:
            \begin{enumerate}
                \item $\lambda_{n,x}\in\ell^1([x]_E)$ and $||\lambda_{n,x}||_1=1$ for every $n\in \mathbb N$ and $x\in X$, and
                \item $\sup_{\{(x,y)\in E\colon \rho(x,y)<r\}}||\lambda_{n,x}-\lambda_{n,y}||_1\to 0$ as $n\to \infty$, for every $r>0$.
            \end{enumerate}
We say that a locally countable Borel graph $G=(X, R)$ is \emph{u-amenable} if the connectedness relation $E_G$ is u-amenable with respect to the graph metric $\rho_G$.
\end{definition}

\begin{definition}
    Let $X$ be a standard Borel space. A countable Borel equivalence relation $E$ on $X$ is \emph{hyper-u-amenable} if there is a Borel graph $G=(X,R)$ so that $E=E_{G}$ and $G$ is an increasing union of u-amenable Borel graphs.
\end{definition}

A countable Borel equivalence relation $E$ on $X$ is \emph{treeable} if it is the connected component equivalence relation of a Borel acyclic graph on $X$.

The following theorem from \cite{hyperuamenable} relates hyper-u-amenability to hyperfiniteness.

\begin{theorem}[{\cite[Theorem 2]{hyperuamenable}}]\label{thm: hyperuamenable}
    Let $E$ be a countable Borel equivalence relation on a standard Borel space. If $E$ is treeable and hyper-u-amenable, then it is hyperfinite.
\end{theorem}

\subsection{Borel asymptotic dimension and Borel asymptotic separation index} Now we recall various notions of asymptotic dimension and asymptotic separation index. The main framework is from \cite{ConleyJacksonMarksSewardTuckerDrob2023}.

Let $(X, \rho)$ be an extended metric space. For $x\in X$ and $r>0$, 
$B_\rho(x,r)=\{y\in X\colon \rho(x,y)\le r\}$ is the \emph{ball} of radius $r$ centered at $x$. For an equivalence relation $E\subseteq E_\rho$, the \emph{diameter} of an $E$-class $[x]_E$ is $\diam ([x]_E)=\sup\{\rho(y,z)\colon y,z\in[x]_E\}$. The \emph{diameter} of $E$ is $\diam(E)=\sup\{\diam([x]_E)\colon x\in X\}.$
An equivalence relation $E\subseteq E_\rho$ is \emph{bounded} if $\diam ([x]_E)<\infty$ for any $x\in X$, and is \emph{uniformly bounded} if $\diam(E)<\infty$.  For $U\subseteq X$ and $r>0$, we denote by $\F_r(U)$ the
smallest equivalence relation on $U$ such that
$(x,y)\in\F_r(U)$ whenever $x,y\in U$ and 
$\rho(x,y)\leq r$.



\begin{definition}
Let $m\in\mathbb{N}$ and let $(X,\rho)$ be an extended metric space. We say that $(X,\rho)$ has \emph{standard asymptotic dimension} at most
$m$, denoted $\operatorname{asdim}(X, \rho)\leq m$,  if for every $r>0$, there are subsets $U_0,\dots,U_m$ covering $X$ such that, for each $0\leq i\leq m$, $\F_r(U_i)$ is uniformly bounded. The \emph{standard asymptotic dimension}, denoted $\operatorname{asdim}(X,\rho)$, is the least $m\in\mathbb{N}$ such that $\operatorname{asdim}(X,\rho)\leq m$, with the
convention that $\operatorname{asdim}(X,\rho)=+\infty$ if no such
$m$ exists.

\end{definition}
Moreover, $\mathrm{asdim}(X,\rho)\le m$ if and only if for any $r$, there is a uniformly bounded equivalence relation $E_r$ such that each ball of radius $r$ meets at most $m+1$ many $E_r$-classes.

The following Borel version was proved in \cite{ConleyJacksonMarksSewardTuckerDrob2023}. 

\begin{theorem}[{\cite[Lemma 3.1]{ConleyJacksonMarksSewardTuckerDrob2023}}]\label{thm:210}
Let $(X,\rho)$ be a Borel extended metric space with $E_\rho$ countable. Then for each $m\in\mathbb N$ the following statements are equivalent: 
\begin{enumerate}
\item For every $r>0$ there is a uniformly bounded Borel equivalence relation $E_r$ such that for every $x\in X$, the ball $B_\rho(x,r)$ meets at most $m+1$ $E_r$-classes.
\item For every $r>0$ there are Borel sets $U_0,\dots,U_m$ covering $X$ such that, for each $0\leq i\leq m$, $\F_r(U_i)$ is uniformly bounded.
\end{enumerate}
Moreover, the equivalence also holds with ``bounded'' in place of
``uniformly bounded''.
\end{theorem}

This theorem inspired the following definitions.

\begin{definition}
      Let $(X,\rho)$ be a Borel extended metric space with $E_\rho$ countable. We say that the \emph{Borel asymptotic dimension} is at most $m$, denoted $\asd(X,\rho)\le m$, if (1) or (2) in the above theorem holds for $m$. The \emph{Borel  asymptotic dimension}, denoted $\operatorname{asdim}_B(X,\rho)$, is the least $m\in\mathbb{N}$ such that $\operatorname{asdim}_B(X,\rho)\leq m$, with the
convention that $\operatorname{asdim}_B(X,\rho)=+\infty$ if no such
$m$ exists.
   
   Similarly define the \emph{Borel asymptotic separation index}, denoted
$\asi(X,\rho)$, with ``uniformly bounded'' replaced by ``bounded'' in (1) or (2) of the above theorem.
\end{definition}

We will use the following fact about the relationship between
Borel asymptotic dimension and the Borel
asymptotic separation index.

\begin{theorem}[{\cite[Theorem 4.8(a)]{ConleyJacksonMarksSewardTuckerDrob2023}}]\label{thm: asile1}
    Let $(X,\rho)$ be a Borel extended metric space with $E_\rho$ countable. If $\asd(X,\rho)<\infty$, then $\asi(X,\rho)\le 1$.
\end{theorem}

In this paper we study strong versions of the Borel asymptotic dimension and the Borel asymptotic separation index, which are defined below. The notion of strong Borel asymptotic dimension has been introduced by the authors in \cite{GHZ26} following suggestions from Shinko and Weilacher.

\begin{definition}\label{def: sasd}
      Let $(X,\rho)$ be a Borel extended metric space with $E_\rho$ countable. We say that the \emph{strong Borel asymptotic dimension} is at most $m$, denoted $\sasd(X,\rho)\le m$, if for every $r>0$ there is a uniformly bounded smooth Borel equivalence relation $E_r$ such that for every $x\in X$, the ball $B_\rho(x,r)$ meets at most $m+1$ $E_r$-classes. The \emph{strong Borel  asymptotic dimension}, denoted $\sasd(X,\rho)$, is the least $m\in\mathbb{N}$ such that $\sasd(X,\rho)\leq m$, with the
convention that $\sasd(X,\rho)=+\infty$ if no such
$m$ exists.
   
   Similarly define the \emph{strong Borel asymptotic separation index}, denoted
$\sasi(X,\rho)$, with ``uniformly bounded'' replaced by ``bounded'' in the above definition.
\end{definition}

\section{Strong Borel Asymptotic Dimension}
In this section, we prove some basic properties of the strong Borel asymptotic dimension and the strong Borel asymptotic separation index. These properties will be used in the proofs in later
sections to study locally countable graphs.

Since the notions studied in this section rely on smooth Borel equivalence relations, the following lemma is useful.

\begin{lemma}\label{lem: smooth}
    Let $E$ be a countable Borel equivalence relation on a standard Borel space $X$. 
    Suppose that $(F_n)_{n\in\mathbb N}$ is a sequence of smooth countable Borel equivalence relations on $X$ such that every $E$-class meets only finitely many $F_n$-classes for some $n\in\mathbb N$. 
    Then $E$ is smooth.
\end{lemma}
\begin{proof}
   For $x\in X$, we define $t(x)$ as the least $n$ such that $[x]_E$ meets only finitely many $F_n$-classes. 
   By the Feldman-Moore theorem, there is a countable group $\Gamma_n=\{\gamma^n_i\colon i\in\mathbb N\}$ and a Borel action $\Gamma_n\curvearrowright X$ such that $F_n=E_{\Gamma_n}$. Let $s_n$ be a Borel selector of $F_n$ for each $n$. 
   Now, we define a Borel selector of $E$.

   Fix a Borel linear order $\prec$ on $X$. For $x\in X$, we have that $s_{t(x)}([x]_E)$ is finite. Let $y$ be the $\prec$-least element in $s_{t(x)}([x]_E)$ and set $s(x)=\gamma^{t(x)}_k\cdot y$, where $k$ is the least number such that $\gamma^{t(x)}_k\cdot y \in [x]_E$. Then $s$ is a Borel selector of $E$.
\end{proof}

Next,  we show some basic properties of strong Borel asymptotic dimension.

We first prove the ``strong'' version of Theorem~\ref{thm:210}. The proof is similar to that of 
\cite[Lemma 3.1]{ConleyJacksonMarksSewardTuckerDrob2023}.

\begin{theorem}\label{thm: eqsasddef}
    Let $(X,\rho)$ be a Borel extended metric space with $E_\rho$ countable. Then for all $m\in \mathbb N$, the following statements are equivalent: 
    \begin{enumerate}
        \item $\sasd(X,\rho)\leq m$, i.e., for all $r>0$, there is a uniformly bounded smooth Borel equivalence relation $E$ such that for all $x\in X$, the ball $B_{\rho}(x,r)$ meets at most $m+1$ classes of $E$.
        \item For all  $r>0$, there are Borel sets $U_0,\dots,U_m$ covering $X$ such that, for each $0\leq i\leq m$, $\F_r(U_i)$ is uniformly bounded and smooth.
    \end{enumerate}
\end{theorem}

\begin{proof}
$(1)\Rightarrow (2) $.
    Fix $r_0>0$, and let $E$ be the uniformly
bounded smooth Borel equivalence relation
obtained from (1) with $r=(m+2)r_0$. For each $0\leq i\leq m$, define
$$
U_i=\big\{x\in X\colon \,
B_\rho(x,(i+1)r_0)\text{ and }
B_\rho(x,(i+2)r_0) \text{ both meet exactly }i+1
\text{ $E$-classes}\big\}.
$$
    An easy induction on $m$ shows that $U_0,\dots,U_m$ cover $X$ by $(1)$. Since $E_\rho$ is countable, the Feldman-Moore theorem gives a countable group $\Gamma=\{\gamma_n\colon n\in \mathbb N\}$ and a Borel action $\Gamma\curvearrowright X$ such that $E_\rho=E_\Gamma$. Then 
$$
\begin{aligned}
x\in U_i\iff \exists k_0,\dots,k_i\in\mathbb N\ \Big[
&\bigwedge_{j=0}^i
\bigl(\rho(\gamma_{k_j}\cdot x,x)\le(i+1)r_0\bigr)
\land\bigwedge_{0\le j<\ell\le i}
\bigl(\gamma_{k_j}\cdot x \centernot{E}  \gamma_{k_\ell}\cdot x\bigr)\\
&\land\ \forall k\in\mathbb N\,
\Bigl(\rho(\gamma_k\cdot x,x)\le(i+2)r_0
\Longrightarrow
\bigvee_{j=0}^i \gamma_k\cdot x\mathrel{E}\gamma_{k_j}\cdot x
\Bigr)\Big].
\end{aligned}
$$
It follows that $U_i$ is Borel.


Next, we show that $\F_{r_0}(U_i)$ is
uniformly bounded.
Suppose that $x,y\in U_i$ and $\rho(x,y)\le r_0$.
Since
$B_\rho(x,(i+1)r_0)
\subseteq B_\rho(y,(i+2)r_0)$,
and both balls meet exactly $i+1$ $E$-classes by the definition of $U_i$, they meet the same $E$-classes. 
Thus, $B_\rho(x,(i+1)r_0)$ and $B_\rho(y,(i+1)r_0)$ meet the same $E$-classes. It follows that $[x]_{\F_{r_0}(U_i)}$ is contained within distance $(i+1)r_0$ of a single $E$-class. 
Therefore, 
$$\diam(\F_{r_0}(U_i))\le   \diam(E)+2(i+1)r_0.$$ 
Thus, $\F_{r_0}(U_i)$
is uniformly bounded.



Let $M>0$ be a uniform bound on the diameters of all $\F_{r_0}(U_i)$-classes.
Applying (1) with $r=M$, we obtain a smooth Borel equivalence relation $F$
such that every ball of radius $M$
meets at most $m+1$ $F$-classes. Thus, every $\F_{r_0}(U_i)$-class meets
at most $m+1$ $F$-classes. By Lemma~\ref{lem: smooth}, $\F_{r_0}(U_i)$ is smooth.

$(2)\Rightarrow(1)$.
    Fix $r_0>0$. Apply (2) with $r=2r_0$ to get $U_0,\dots,U_m$. By replacing each $U_i$ with $U_i\setminus\bigcup_{j<i}U_j$, we can assume that $\{U_i\}$ is a partition. 
    Let $E=\bigcup_{i=0}^{m} \F_r(U_i)$, and $E$ satisfies the condition in (1).

\end{proof}

\begin{remark}
The equivalence in Theorem~\ref{thm: eqsasddef} holds as well, with a similar proof, if we
replace ``uniformly bounded'' by ``bounded''. 
\end{remark}


There are many examples for which
$\asd(X,\rho)\neq\sasd(X,\rho)$. We give a simple example.

\begin{example}\label{ex: 1}
 Let $X$ be a standard Borel space and $E$ be a non-hyperfinite countable Borel equivalence relation. Define a Borel extended metric $\rho$ on $X$ by 
 $$ \rho (x,y)= \begin{cases}
       0,  &x=y,\\
       1,  & x\not=y\land xEy,\\
       \infty,  & x\centernot{E} y.
    \end{cases}$$
    Then $\asd(X,\rho)=0$, while $\sasd(X,\rho)=\infty$.
\end{example}

The strong Borel asymptotic separation index
provides a sufficient condition for
smoothness of bounded Borel equivalence relations.

\begin{lemma}\label{lem: sasi}
     Let $(X,\rho)$ be a Borel extended metric space with $E_\rho$ countable. If $\sasi(X,\rho)<\infty$, then any bounded Borel equivalence relation is smooth.
\end{lemma}
\begin{proof}
    Assume that $\sasi(X,\rho)=m$. For $r>0$, let $E_r$ be a bounded smooth Borel equivalence relation such that each ball with radius $r$ meets at most $m+1$ $E_r$-classes. 
    
    Let $F$ be a bounded Borel equivalence relation.
    For each $x\in X$, define
$$
t(x)=\min\{k\in\mathbb N\colon  \operatorname{diam}_\rho([x]_F)<k\}.
$$ 
    Note that for every $x\in X$, we have $[x]_F\subseteq B(x,t(x))$.
    Hence $[x]_F$ meets at most $m+1$ $E_{t(x)}$-classes. 
    By Lemma~\ref{lem: smooth}, $F$ is smooth.
\end{proof}
    
    


The following corollary is an immediate consequence of Lemma~\ref{lem: sasi} and the definitions.

\begin{corollary}\label{cor: sasi=asi}
    Let $(X,\rho)$ be a Borel extended metric space with $E_\rho$ countable. If $\sasi(X,\rho)<\infty$, then $\sasi(X,\rho)=\asi(X,\rho)$ and $\sasd(X,\rho)=\asd(X,\rho)$.
\end{corollary}


We next compare standard asymptotic dimension
with Borel asymptotic dimension.
The following lemma shows that when
$\F_r(X)$ is smooth, any partition can be
replaced by a Borel partition without
increasing the diameter bounds.

\begin{lemma}\label{lem: smooth asdB=asd}
    Let $(X,\rho)$ be a Borel extended metric space with $E_\rho$ countable. Suppose $r>0$ and $\F_r(X)$ is smooth. Let $M>0$.
    If there is a partition $V_0,\dots, V_n$ such that $\diam(\F_r(V_i))\le M$ for every $0\leq i\leq n$, then there is a Borel partition $V'_0,\dots, V'_n$ such that  $\diam(\F_r(V'_i))\le M$ for every $0\leq i\leq n$. 
\end{lemma}
\begin{proof}
    Since $\F_r(X)$ is countable and smooth, let $s$ be a Borel selector for $\F_r(X)$. 
    By the Feldman-Moore theorem, there is a countable group $\Gamma=\{\gamma_i\colon i\in \mathbb N\}$ and a Borel action $\Gamma\curvearrowright X$ such that $\F_r(X)=E_\Gamma$.

Let $A\subseteq X\times\{0,\dots,n\}^{\mathbb N}$ consist of all pairs $(x,\pi)$ satisfying the following two conditions: 
\begin{enumerate}
\item for all $i,j\in\mathbb N$, if $\gamma_i\cdot s(x)=\gamma_j\cdot s(x)$,
then $\pi(i)=\pi(j)$;
\item for all $\ell\ge1$ and $i_0,\ldots,i_\ell\in\mathbb N$,
if $\pi(i_0)=\cdots=\pi(i_\ell)$ and 
$\rho(\gamma_{i_t}\cdot s(x),
\gamma_{i_{t+1}}\cdot s(x))\le r$
for all $0\le t<\ell$, then
$\rho(\gamma_{i_0}\cdot s(x),
\gamma_{i_\ell}\cdot s(x))\le M$.
\end{enumerate}
By definition, the set $A$ is Borel, and for each $x\in X$, the
section $A_x$ is closed in $\{0,\dots,n\}^{\mathbb N}$. 
We show that $A_x$ is nonempty for every $x\in X$.
Define $\pi_x \in \{0,\dots,n\}^{\mathbb N}$ by $\pi_x(i)=k$ whenever $\gamma_i\cdot s(x)\in V_k$.
Since $V_0,\dots,V_n$ is a partition, $\pi_x$ is well defined and satisfies condition (1). 
Moreover, if the assumptions in condition (2) hold for $\pi_x$ and $i_0,\ldots,i_\ell$, then all the points $\gamma_{i_0}\cdot s(x),\ldots, \gamma_{i_\ell}\cdot s(x)$ belong to the same $\F_r(V_k)$-class for some $k$.
Since $\diam(\F_r(V_k))\le M$,
condition (2) also holds.

Since $\{0, \dots, n\}^{\mathbb{N}}$ is compact, we have that each $A_x$ is nonempty and compact. 
By Theorem~\ref{thm: arsenin-kunugui}, there is a Borel function $f\colon X\to\{0,\dots,n\}^{\mathbb N}$ such that $(x,f(x))\in A$ for every $x\in X$.

For $k\in\{0,\ldots,n\}$, define
$$
V'_k=\{x\in X\colon \exists i\in\mathbb N,\ x=\gamma_i\cdot s(x) \text{ and }f(s(x))(i)=k\}.
$$
Then the sets $V'_0,\ldots,V'_n$ form a Borel partition of $X$.

It remains to show that $\diam(\F_r(V'_k))\le M$ for every $k$.
Let $x,y$ belong to the same $\F_r(V'_k)$-class.
Then there is a finite sequence $x=x_0,\ldots,x_\ell=y$ in $V'_k$ such that $\rho(x_t,x_{t+1})\le r$ for every $0\le t< \ell$.
Since all these points belong to the same $\F_r(X)$-class, we have $s(x_t)=s(x)$ for every $0\le t\le \ell$.
By the definition of $V'_k$, for each $0\le t\le \ell$, there exists $i\in\mathbb N$ such that
$x_t=\gamma_i\cdot s(x)$ and $f(s(x))(i)=k$.
Thus, condition (2) implies that $\rho(x,y)\le M$, as required.
\end{proof}

Lemma~\ref{lem: smooth asdB=asd} has the following corollary.

\begin{corollary}
    Let $(X,\rho)$ be a Borel extended metric space with $E_\rho$ countable.
    If $E_\rho$ is smooth, then $\sasd(X,\rho)=\asd(X,\rho)=\mathrm{asdim}(X,\rho)$.
\end{corollary}
\begin{proof} Since $E_\rho$ is countable and smooth, every Borel subequivalence relation of $E_\rho$ is smooth.
In particular, $\F_r(X)$ is smooth for every $r>0$. 
By Lemma~\ref{lem: smooth asdB=asd}, we have that for any $n\in \mathbb{N}$, $\asd(X,\rho)\leq n$ iff $\mathrm{asdim}(X,\rho)\leq n$. 
Thus $\asd(X,\rho)=\mathrm{asdim}(X,\rho)$. 
Moreover, every uniformly bounded Borel equivalence relation on $X$ is a subequivalence relation of $E_\rho$ and hence is smooth. 
Therefore, $\sasd(X,\rho)=\asd(X,\rho)=\mathrm{asdim}(X,\rho)$.
\end{proof}

Combining the preceding results, we obtain the following equivalent characterizations.

\begin{theorem}
\label{thm: eq}
    Let $(X,\rho)$ be a Borel extended metric space with   $E_\rho$ countable. 
    If $\asd(X,\rho)$ $<\infty$, then the following statements are equivalent: 
      \begin{enumerate}
        \item $\sasd(X,\rho)<\infty$.
        \item $\sasd(X,\rho)=\asd(X,\rho)=\mathrm{asdim}(X,\rho)$.
        \item $\sasi(X,\rho)<\infty$.
        \item $\sasi(X,\rho)\le 1$.
        \item Every uniformly bounded Borel equivalence relation on $X$ is smooth.
        \item Every bounded Borel equivalence relation on $X$ is smooth.
    \end{enumerate}
\end{theorem}
\begin{proof}
    Obviously, we have $(2)\Rightarrow (1)\Rightarrow(3)$, $(4)\Rightarrow (3)$ and $(6)\Rightarrow (5)\Rightarrow(1)$. 
    Moreover, $(3)\Rightarrow(6)$ follows from Lemma~\ref{lem: sasi}.
Thus, it suffices to prove $(6)\Rightarrow (4)$ and $(4)\Rightarrow (2)$ to complete the proof.


    $(6)\Rightarrow(4)$. Since $\asd(X,\rho)<\infty$, by Theorem~\ref{thm: asile1}, we have $\asi(X,\rho)\le 1$. Thus, by (6), $\sasi(X,\rho)=\asi(X,\rho)\le 1$.

    $(4)\Rightarrow(2)$. 
    By Corollary~\ref{cor: sasi=asi}, $\sasd(X,\rho)=\asd(X,\rho)$. 
   Therefore, we only need to show $\asd(X,\rho)=\mathrm{asdim}(X,\rho)$. In fact, we only need to show the nontrivial direction
$\asd(X,\rho)\leq\mathrm{asdim}(X,\rho)$.

    Suppose $\mathrm{asdim}(X,\rho)\leq n$. Fix $r>0$. 
   There exist a partition $W_0,\dots,W_n$ of $X$ and a constant $M>r$ such that $\diam(\F_r(W_i))\le M$ for every $0\le i\le n$.
     According to our assumption, there is a Borel partition $U_0,U_1$ such that $\F_{3M}(U_0)$, $\F_{3M}(U_1)$ are bounded and smooth. 

    For each $0\leq j\leq n$, let $V_{0,j}=W_j\cap U_0$.
Since $\F_r(U_0)\subseteq\F_{3M}(U_0)$ and $\F_{3M}(U_0)$ is smooth, $\F_r(U_0)$ is also smooth.
Moreover, $V_{0,0},\dots,V_{0,n}$ form a partition of $U_0$ with $\diam(\F_r(V_{0,j}))\le M$ for every $0\leq j\leq n$.
Applying Lemma~\ref{lem: smooth asdB=asd} to $(U_0,\rho\upharpoonright U_0)$, we obtain a Borel partition $V'_{0,0},\dots,V'_{0,n}$ of $U_0$ such that $\diam(\F_r(V'_{0,j}))\le M$ for every $0\leq j\leq n$.
    
   Similarly, there is a partition $V_{1,0},\dots,V_{1,n}$ of $U_1$ such that $\F_{3M}(V_{1,j})$ is uniformly bounded. 
By Lemma~\ref{lem: smooth asdB=asd}, we also obtain a Borel partition $V'_{1,0},\dots, V'_{1,n}$ of $U_1$ so that $\diam(\F_{3M}(V'_{1,j}))$ is uniformly bounded for every $0\leq j\leq n$. 

For each $0\leq j\leq n$, let $V_j=V'_{0,j}\cup V'_{1,j}$.  We claim that for each $0\leq j\leq n$, every $\F_r(V_j)$-class is contained within distance $M+r$ of a single $\F_{3M}(V'_{1,j})$-class or a single $\F_r(V_{0,j}')$-class. 
    
    To verify the claim, consider an $\F_r(V_j)$-class $C$. If $C\subseteq V_{0,j}'$, then $C$ is a single $\F_r(V_{0,j}')$-class, and the claim holds. Assume $C\cap V_{1,j}'\neq \varnothing$. We show that $C\cap V_{1,j}'$ is contained in a single $\F_{3M}(V_{1,j}')$-class. In other words, we show that for any $x,y\in V_{1,j}'$ and $x\mathrel{\F_r(V_j)}y$, we have $x\mathrel{\F_{3M}(V_{1,j}')}y$.
To see this, it suffices to consider the case where there are 
$$ x=x_0,\dots, x_k, u_0, \dots, u_\ell, y_0, \dots, y_m=y, $$
where $x_0, \dots, x_k, y_0, \dots, y_m\in V_{1,j}'$, $u_0, \dots, u_\ell\in V_{0,j}'$, and the $\rho$-distances between all consecutive pairs of points in the sequence are at most $r$. In this case $u_0,\dots, u_\ell$ are in a single $\F_r(V'_{0,j})$-class. Thus, 
$$\rho(x_k,y_0)\le \rho (x_k,u_0)+\rho(u_0,u_\ell)+\rho(u_\ell,y_0)\le r+M+r\le 3M. $$
Thus, the sequence $x=x_0, \dots, x_k, y_0, \dots, y_m=y$ witnesses that $x\mathrel{\F_{3M}(V_{1,j}')}y$.
 
We now check that $C$ is contained within distance $M+r$ of $C\cap V_{1,j}'$. 
In fact, for any $z\in C\cap V'_{0,j}$, there is $x\in C\cap V'_{1,j}$ and a sequence
$$ z=z_0, z_1, \dots, z_k, x$$
such that $z_0, z_1,\dots, z_k\in V'_{0,j}$ and the $\rho$-distances between all consecutive pairs of points in the sequence are at most $r$. Then $z_0, \dots, z_k$ are in a single $\F_{r}(V_{0,j}')$-class, and therefore
$$ \rho(z, x)\leq \rho(z_0, z_k)+\rho(z_k,x)\leq M+r. $$

Thus, we have shown that each $\F_r(V_j)$-class is contained within distance $M+r$ of a single $\F_{3M}(V'_{1,j})$-class or a single $\F_r(V_{0,j}')$-class. This implies that $\F_r(V_j)$ is uniformly bounded for each $0\leq j\leq n$, and $\asd(X,\rho)\leq n$ as required.
\end{proof}

\begin{remark} When the equivalent conditions in Theorem~\ref{thm: eq} hold, e.g. $\sasd(X, \rho)<\infty$, we also have $\asi(X, \rho)=\sasi(X,\rho)\leq 1$ by (4) and (6). 
\end{remark}

We also have the following result with a slightly weaker assumption.

\begin{theorem}
\label{thm: eqw}
    Let $(X,\rho)$ be a Borel extended metric space with   $E_\rho$ countable. 
    If $\operatorname{asdim}(X,\rho)$ $<\infty$, then the following are equivalent: 
      \begin{enumerate}
        \item $\sasd(X,\rho)<\infty$.
        \item $\sasd(X,\rho)=\asd(X,\rho)=\mathrm{asdim}(X,\rho)$.
        \item $\sasi(X,\rho)<\infty$.
        \item $\sasi(X,\rho)\le 1$.
    \end{enumerate}
\end{theorem}

\begin{proof} The implications $(2)\Rightarrow (1)\Rightarrow (4)\Rightarrow (3)$ are obvious.  It suffices to show $(3)\Rightarrow (2)$.

$(3)\Rightarrow (2)$. By Corollary~\ref{cor: sasi=asi}, $\sasd(X,\rho)=\asd(X,\rho)$. 
   Therefore, we only need to show $\asd(X,\rho)\leq \mathrm{asdim}(X,\rho)$. This is done by a proof similar to that for $(4)\Rightarrow (2)$ in Theorem~\ref{thm: eq}, which we sketch below.

Assume $\sasi(X,\rho)\le m$ for some $1\le m<\infty$. Define inductively $a_0=2$, $a_i=2(a_{i-1}+1)$ for $1\leq i \le m$ and $b_i=a_i+1$ for $0\leq i<m$. Fix $r>0$ and suppose $\operatorname{asdim}(X, \rho)\leq n$. There is a partition $W_0, \dots, W_n$ of $X$ and there is some $M_0>r$ such that $\diam(\F_r(W_j))\leq M_0$ for each $0\leq j\leq n$. Inductively, we obtain $M_0<M_1<\dots<M_m$ and partitions of $X$, each consisting of $n+1$ many sets, such that for each $0\leq i\le m$ and for each $W$ in the $i$-th partition, $\diam(\F_{b_iM_i}(W))\leq M_{i+1}$. Finally, by the assumption $\sasi(X, \rho)\le m$, we obtain a Borel partition $U_0, U_1, \dots, U_m$ of $X$ such that for each $0\leq i\le m$, $\F_{b_{m-1}M_{m-1}}(U_i)$ is bounded and smooth.

Using Lemma~\ref{lem: smooth asdB=asd}, we now obtain, for each $0\leq i\leq m$, a Borel partition $V_{i,0}, \dots, V_{i,n}$ of $U_i$ so that $\diam(\F_r(V_{0,j}))\leq M_0$ and $\diam(\F_{b_iM_i}(V_{i+1,j}))\leq M_{i+1}$ for all $0\leq i<m$ and $0\leq j\leq n$.



For each $0\leq j\leq n$, let $V_j=\bigcup_{0\leq i\leq m}V_{i,j}$.
We claim that for each $0\leq j\leq n$, every $\F_r(V_j)$-class is contained within distance $a_{m-1}M_{m-1}$ of a single $\F_r(V_{0,j})$-class or a single $\F_{b_iM_i}(V_{i+1,j})$-class for some $0\leq i<m$.
This implies that $\F_r(V_j)$ is uniformly bounded for each $0\leq j\leq n$ and finishes the proof.

The claim is proved by induction on $m$. When $m=1$, the proof of $(4)\Rightarrow(2)$ in Theorem~\ref{thm: eq} already establishes the claim, since $M_0+r\leq a_0M_0$.
Suppose that $m>1$ and consider an $\F_r(V_j)$-class $C$.
If $C\subseteq\bigcup_{0\leq i<m}V_{i,j}$, the inductive hypothesis establishes the claim.

Suppose that $C\cap V_{m,j}\neq\varnothing$.
By the inductive hypothesis, every $\F_r(\bigcup_{0\leq i<m}V_{i,j})$-class $C'$ satisfies
$\diam(C')\leq M_{m-1}+2a_{m-2}M_{m-2}\leq (a_{m-1}-1)M_{m-1}$.
Since
$(a_{m-1}-1)M_{m-1}+2r\leq b_{m-1}M_{m-1}$, an argument similar to that in the proof of $(4)\Rightarrow(2)$ in Theorem~\ref{thm: eq} shows that $C\cap V_{m,j}$ is contained in a single $\F_{b_{m-1}M_{m-1}}(V_{m,j})$-class.
Moreover, $C$ is contained within distance
$(a_{m-1}-1)M_{m-1}+r \leq a_{m-1}M_{m-1}$ of $C\cap V_{m,j}$.
This completes the induction.
\end{proof}






Next we extend
\cite[Theorem 8.1]{ConleyJacksonMarksSewardTuckerDrob2023} to locally countable Borel graphs by using the strong Borel asymptotic separation index in place of the Borel asymptotic separation index.
The proof follows the same argument, using the fact that $\chi_{\mathbf B}(G)=\chi(G)$ whenever $G$ is a locally countable Borel graph with a smooth connectedness relation \cite[Proposition~1]{ConleyMiller16}.

\begin{theorem}
\label{thm: Borel coloring}
    Let $X$ be a standard Borel space, and let $G$ be a locally countable Borel graph on $X$ with $\rho$ the graph metric. If $\sasi(X,\rho)< \infty$, then $\chi_B(G)\le (\sasi(X,\rho)+1)\cdot(\chi(G)-1)+1$.
\end{theorem}
\vskip -12pt

For the rest of this section, we consider connections to hyperfiniteness. Example~\ref{ex: 1} shows that finite Borel
asymptotic dimension does not imply
hyperfiniteness for locally countable
Borel graphs. However, every locally
countable Borel graph with finite strong
Borel asymptotic dimension is hyperfinite.

\begin{lemma}[{\cite[Lemma 2.9]{GHZ26}}]\label{lem: sasdhf} 
   Let $(X,\rho)$ be a Borel extended metric
space with $E_\rho$ countable. If $\sasd(X,\rho)<\infty$, then $E_\rho$ is hyperfinite.
\end{lemma}

Next we note that increasing unions of equivalence relations with finite strong asymptotic dimension are still hyperfinite, generalizing \cite[Theorem 7.3]{ConleyJacksonMarksSewardTuckerDrob2023} without assuming properness.

\begin{theorem}\label{thm: sversionofcjm+}
   Let $X$ be a standard Borel space,
and let $(\rho_n)_{n\in\mathbb N}$
be a sequence of Borel extended metrics
on $X$ such that each $E_{\rho_n}$ is
countable.
    Assume for  all $r>0$ and $n\in \mathbb N$ that 
    $$
   \sup\{\rho_{n+1}(x,y)\colon x,y\in X, \rho_n(x,y)<r\}
    $$
    is finite. 
    If $\sasd(X,\rho_n)<\infty$ for every $n\in \mathbb{N}$, then $\bigcup_n E_{\rho_n}$ is hyperfinite.
\end{theorem}

In the original proof of \cite[Theorem 7.3]{ConleyJacksonMarksSewardTuckerDrob2023}, properness ensures that uniformly bounded Borel equivalence relations are finite, thus smooth.
In our setting, these relations are also smooth by Lemma~\ref{lem: sasi}. 
The same construction shows that $\bigcup_n E_{\rho_n}$ is an increasing union of smooth Borel equivalence relations. 
Since this union is countable and hypersmooth, it is hyperfinite.

As a consequence of Theorem~\ref{thm: sversionofcjm+}, we have the following characterization of hyperfiniteness.

\begin{proposition}\label{prop: increasingunion}
Let $X$ be a standard Borel space, and let
$G=(X,R)$ be a locally countable Borel graph
with graph metric $\rho$.
 Then the following statements are equivalent: 
    \begin{enumerate}
        \item $G=\bigcup_n G_n$, where $(G_n)$ is an increasing sequence of Borel subgraphs, each with strong Borel asymptotic dimension $0$.

         \item $G=\bigcup_n G_n$, where $(G_n)$ is an increasing sequence of Borel subgraphs, each with finite strong Borel asymptotic dimension.
         \item $E_\rho$ is hyperfinite.
    \end{enumerate}
\end{proposition}
\begin{proof}
    $(1)\Rightarrow(2)$ is trivial and $(2)\Rightarrow(3)$ follows from Theorem~\ref{thm: sversionofcjm+}.
    
    Now we prove $(3)\Rightarrow(1)$. By \cite[Theorem 5.1]{DoughertyJacksonKechris1994}, we can write $E_\rho$ as an increasing union of finite Borel subequivalence relations $E_n$ and each $E_n$-class contains at most $n$ elements. 
    Let $R_n=R\cap E_n$, $G_n=(X,R_n)$ and $\rho_n$ be the graph metric of $G_n$. 
    Since each component of $G_n$ consists of at most $n$ points, the connectedness relation is smooth and has diameter at most $n$. Therefore, $\sasd(X,\rho_n)=0$.

\end{proof}

\section{Graphs Generated by Commuting Functions}

In this section, we characterize finite strong Borel asymptotic dimension for graphs generated by finitely many commuting countable-to-one Borel functions, both on the free part and on the whole space. 
On the free part, we relate finite Borel colorings of auxiliary graphs to Borel $r$-forward-independent hitting sets. 
For the whole space, where different exponent vectors may give the same image, we modify the auxiliary graphs and the independence condition to obtain an analogous characterization. 
We also obtain consequences for bounded-to-one functions and countable families of commuting Borel functions.


Finite strong Borel asymptotic dimension and finite strong Borel asymptotic separation index may be much stronger conditions than their ordinary Borel versions in general. 
But we show that they are the same when we focus on graphs generated by commuting countable-to-one functions.

\begin{proposition}
\label{prop:ctb to one sasd=asd}
    Let $X$ be a standard Borel space, $n\in\mathbb{N}^+$, and $f_1,\dots,f_n\colon X\to X$ be commuting countable-to-one  Borel functions.
Let $\rho$ be the graph metric of $G_{f_1,\ldots,f_n}$.
Then every $\rho$-bounded Borel subequivalence relation of $E_\rho$ is smooth. Consequently, we have $\sasi(X,\rho)=\asi(X,\rho)$ and 
$\sasd(X,\rho)=\asd(X,\rho)$.
\end{proposition}
\begin{proof}
    Let $E\subseteq E_\rho$ be a bounded Borel equivalence relation. For $x\in X$, define $$
t(x)=\min\{k\in\mathbb N\colon \operatorname{diam}_\rho([x]_E)<k\}.
$$  
    Note that $$f^{\overrightarrow{t(x)}}([x]_E)\subseteq \{f^\alpha(x)\colon \alpha\in[0,2t(x)]^n\cap\mathbb N^n\}$$ is finite. 
    Fix a Borel linear order $\prec$ on $X$. Define $q(x)$ to be the $\prec$-least element in $f^{\overrightarrow{t(x)}}([x]_E)$. 
    Since $E_\rho$ is countable, by the Feldman-Moore theorem, there is a countable group $\Gamma=\{\gamma_k\colon k\in \mathbb N\}$ and a Borel action $\Gamma\curvearrowright X$ such that $E_\rho=E_\Gamma$.
    Define $s(x)=\gamma_k\cdot q(x)$, where $k$ is the least natural number such that $x\mathrel E\gamma_k\cdot q(x)$. 
    Then $s$ is a Borel selector for $E$.
\end{proof}

\subsection{Graphs on the free part}

For $r\in\mathbb{N}^+$, the \emph{$r$-proximity graph}
$G_r=(G_{f_1,\dots,f_n})_r$ on $F(X)$ is defined by

$$\begin{aligned}
x\,G_r\,y\iff
    &x\ne y\text{ and there exist }
      \alpha,\beta\in\{0,\ldots,r\}^n\text{ such that }\\&\alpha\cdot\beta=\vec{0}\mbox{ and } f^\alpha(x)=f^\beta(y).
      \end{aligned}$$

By construction, a Borel set $H\subseteq F(X)$ is $r$-forward-independent in $G_{f_1,\dots,f_n}\upharpoonright F(X)$ if and only if it is $G_r$-independent. Recall that $H$ is a hitting set with
syndeticity $M$ if, for every $x\in F(X)$, there exists
$\alpha\in\mathbb N^n$ such that $\|\alpha\|_1\le M$ and
$f^\alpha(x)\in H$.

In \cite{GHZ26}, we showed that the existence of $r$-forward-independent hitting sets with linear syndeticity in $r$ implies several desirable properties for graphs generated by commuting countable-to-one Borel functions. 
One of these properties is that the strong Borel asymptotic dimension is finite on the free part.

\begin{theorem}[{\cite[Theorem 1.2]{GHZ26}}]\label{thm:GHZ-linear}
Let $X$ be a standard Borel space, $n\in\mathbb{N}^+$, and $f_1,\dots,f_n\colon X\to X$ be commuting countable-to-one  Borel functions. Let $\rho$ be the graph metric on $G_{f_1,\dots,f_n}\upharpoonright F(X)$. Assume that for every $r\in \mathbb{N}^+$, there is a Borel $r$-forward-independent hitting set with syndeticity $Cr$ for $G_{f_1,\ldots,f_n}\upharpoonright F(X)$, where $C\in\mathbb N^+$ is independent of $r$. 
Then $(F(X),\rho)$ has finite strong Borel asymptotic dimension. In particular,
$E_{f_1,\dots,f_n}\upharpoonright F(X)$ is hyperfinite.
\end{theorem}

Thus, a natural question is: What kind of graphs admit such a family of
marker sets? The following theorem shows that such a family exists
whenever  the Borel chromatic numbers of the proximity graphs are finite.

\begin{theorem}
\label{thm:finite-coloring to hitting}
Let $X$ be a standard Borel space, $n\in\mathbb{N}^+$, and $f_1,\dots,f_n\colon X\to X$ be commuting countable-to-one Borel functions. 
For $r\in \mathbb{N}^+$, if $\chi_B(G_r)<\infty$, then there exists a Borel $r$-forward-independent hitting set $H\subseteq F(X)$ for $G_{f_1,\ldots,f_n}\upharpoonright F(X)$ with syndeticity $2nr$.
\end{theorem}
\begin{proof}
Fix a Borel proper coloring $c\colon F(X)\to\{1,\dots,m\}$ of
$G_r$. Define a graph $G'$ on $\mathbb N^n$ by
$$ u\,G'\,v\iff 0<\|u-v\|_\infty\le r.
$$
For each $x\in F(X)$, define $c_x\colon\mathbb N^n\to\{1,\dots,m\}$ by
$c_x(u)=c\bigl(f^u(x)\bigr).$

The map $c_x$ is a proper coloring of $G'$. 
To see this, suppose $u\,G'\,v$. Since $x\in F(X)$ and $u\ne v$, the points $f^u(x)$ and $f^v(x)$ are distinct. 
Let $\mu=\max(v-u,\vec 0)$ and $\nu=\max(u-v,\vec 0)$.
Then $\mu\cdot\nu=\vec0$, $\vec0\le\mu,\nu\le \vec r$,  $u+\mu=v+\nu$, and $f^{u+\mu}(x)=f^{v+\nu}(x)$. 
Thus, $f^u(x)\,G_r\,f^v(x)$, and hence $c_x(u)\ne c_x(v)$.

For each $x\in F(X)$, set
$P_0(x)=\varnothing$ and, for $1\le j\le m$, recursively define
$$
    P_j(x)=P_{j-1}(x)\cup\bigl\{ u\in\mathbb N^n\colon \,c_x(u)=j\text{ and }\|u-v\|_\infty>r\text{ for every }v\in P_{j-1}(x)\bigr\}.
$$

Let $P(x)=P_m(x)$. 
Clearly, $P(x)$ is a maximal $G'$-independent Borel set.
Set $t=mr+r$, and define
$$
    H=\{x\in F(X)\colon \vec t\in P(x)\}.
$$
Then $H$ is Borel.

First, we show that $H$ is $r$-forward-independent.
Suppose that there are $x\neq y\in H$ satisfying $f^\alpha(x)=f^\beta(y)$, where $\alpha,\beta\in\{0,\dots,r\}^n$ and $\alpha\cdot\beta=\vec{0}$.
By the recursive definition, membership of $u$ in $P(x)$ depends only on the colors $c_x(v)$ at points $v\in\mathbb N^n$ satisfying $|v_i-u_i|\le mr$ for every $i$.
Since $t-\alpha_i\ge mr$ for every $i$, commutativity implies $c_x(\vec t+v) =c_y(\vec t-\alpha+\beta+v)$ for every $v\in\{-mr,\dots,mr\}^n$.
Therefore,
$$\vec t\in P(x) \iff \vec t-\alpha+\beta\in P(y).$$
Since $x,y\in H$, both $\vec t$ and $\vec t-\alpha+\beta$ belong to $P(y)$. 
These two points in $\mathbb N^n$ are distinct, since $\alpha=\beta$ would imply $\alpha=\beta=\vec 0$ and hence $x=y$. 
Therefore, $   0<\|\beta-\alpha\|_\infty\le r$ leads to a contradiction to the $G'$-independence of $P(y)$.

It remains to show that $H$ is hitting with syndeticity $2nr$.
Fix $x\in F(X)$. By the maximality of $P(x)$, there exists $\beta\in P(x)$ such that $\|\beta-(\vec t+\vec r)\|_\infty\le r$.
Set $\alpha=\beta-\vec t\in\{0,\ldots,2r\}^n$.
By commutativity, we have $c_{f^\alpha(x)}(u)=c_x(\alpha+u)$ for every $u\in\mathbb N^n$.
Since $t\ge mr$, the recursive definition implies
$$
\vec t\in P(f^\alpha(x))
\iff
\vec t+\alpha\in P(x).
$$
As $\vec t+\alpha=\beta\in P(x)$, we have $f^\alpha(x)\in H$.
Moreover, $\|\alpha\|_1\le2nr$.
Thus, $H$ has syndeticity $2nr$.
\end{proof}





We next show that finite Borel asymptotic dimension on the free part gives an upper bound
on the Borel chromatic number of $G_r$.

\begin{theorem}
\label{thm:G_r coloring}
Let $X$ be a standard Borel space, $n\in\mathbb{N}^+$, and $f_1,\dots,f_n\colon X\to X$ be commuting countable-to-one  Borel functions. Let $\rho$ denote the graph metric of $G_{f_1,\dots,f_n}$.
If $\asd(F(X),\rho\upharpoonright F(X))<\infty$, then for every
$r\in \mathbb{N}^+$,
$\chi_B(G_r)\le 2(r+1)^n-1$.
\end{theorem}

\begin{proof}
Fix $r\in \mathbb{N}^+$, and let $\rho'$ be the graph metric on $G_r$.
Since $G_{f_1,\dots,f_n}\upharpoonright F(X)$ is a subgraph of $ G_r$ and $\rho(x,y)\leq nr$ whenever $xG_ry$, we have $\rho'(x,y)\le \rho(x,y)\le nr\cdot\rho'(x,y)$.

By Proposition~\ref{prop:ctb to one sasd=asd}, we set $\sasd(F(X),\rho)=\asd(F(X),\rho)=d$.

Fix $r_0>0$.
Choose a uniformly $\rho$-bounded smooth Borel equivalence relation
$E$ on $F(X)$ such that each $\rho$-ball of radius $nr\cdot r_0$ meets at most
$d+1$ classes of $E$.
Since $\rho'\le\rho$, the relation $E$ is also uniformly
$\rho'$-bounded.
Moreover,
$ B_{\rho'}(x,r_0)\subseteq B_\rho(x,nr\cdot r_0)$,
so each $\rho'$-ball of radius $r_0$ meets at most $d+1$ classes of $E$.
Thus, $\operatorname{asdim}_B^*(F(X),\rho')    \le d<\infty$.
Since $G_r$ is locally countable, Theorem~\ref{thm: eq} implies that $\operatorname{asi}_B^*(F(X),\rho')\le 1$.

We show that $\chi(G_r)\le (r+1)^n$.
Fix an $E_{f_1,\dots,f_n}\upharpoonright F(X)$-class $C$ and a point $x_0\in C$.
For each $x\in C$, choose $\alpha,\beta\in\mathbb N^n$ such that $f^\alpha(x_0)=f^\beta(x)$, and define $h(x)=\alpha-\beta\in\mathbb Z^n$. We can see that $h$ is well defined on the free part.
Moreover, if $xG_ry$, then there are $\mu,\nu\in\{0,\ldots,r\}^n$ such that $\mu\cdot\nu=\vec{0}$ and $f^\mu(x)=f^\nu(y)$.
Thus, $h(x)+\mu=h(y)+\nu$.
Since $x\ne y$ are in the free part and $\mu\cdot\nu=\vec0$, we obtain $0<\|h(x)-h(y)\|_\infty\le r$.
Therefore, 
$$
c(x)=\bigl((h(x))_i\bmod (r+1)\bigr)_{i=1}^n
$$
defines a proper coloring of $G_r\upharpoonright C$ with at most $(r+1)^n$ colors.

Thus, we have $\chi(G_r)\le(r+1)^n$. 
Then Theorem~\ref{thm: Borel coloring} yields
$$
    \chi_B(G_r)
    \le \bigl(\operatorname{asi}_B^*(F(X),\rho')+1\bigr)
\bigl(\chi(G_r)-1\bigr)+1\le 2(r+1)^n-1.
$$
\end{proof}

In addition, we need to show that the free part of a graph generated by $n$ commuting functions has standard asymptotic dimension $n$ whenever the free part is nonempty.

\begin{proposition}\label{functionasd}
    Let $n\in\mathbb{N}^+$ and let $f_1,\dots,f_n$ be commuting functions on a set $X$.
    Let $\rho$ be the graph metric of $G_{f_1,\dots,f_n}$. If $F(X)$ is nonempty, then $\mathrm{asdim}(F(X),\rho)=n$.
\end{proposition}
\begin{proof}
We first show that
$\mathrm{asdim}(F(X),\rho)\ge n$.
Fix $x\in F(X)$.
By commutativity and freeness, the map $\alpha\longmapsto f^\alpha(x)$ from $\mathbb N^n$ to $F(X)$
is an isometric embedding, where
$\mathbb N^n$ is equipped with the
$\ell^1$ metric.
By \cite[Proposition 2.2.6]{BellDranishnikov11},
we have that
$
\mathrm{asdim}(F(X),\rho)
\ge \mathrm{asdim}(\mathbb N^n).
$
Since $\mathbb Z^n$ is the union of
$2^n$ copies of
$\mathbb N^n$, the finite union theorem
\cite[Corollary 2.3.3]{BellDranishnikov11} implies that
$
\mathrm{asdim}(\mathbb N^n)
=\mathrm{asdim}(\mathbb Z^n)=n,
$
according to \cite[Section 2.2]{NowakYu2012}.
Thus, $\mathrm{asdim}(F(X),\rho)\ge n$.

We now prove that $\mathrm{asdim}(F(X),\rho)\le n$.
For each $E_\rho\upharpoonright F(X)$-class $C$, fix a point $x_C\in C$.
For every $x\in C$, there are $\alpha,\beta\in\mathbb N^n$ such that $f^\alpha(x_C)=f^\beta(x)$.
Define
$$
h_C(x)=\alpha-\beta\in\mathbb Z^n.
$$
We have $h_C(f_i(x))=h_C(x)+e_i$
for every $i$, where $e_i$ is the $i$-th standard generator.
Thus, $h_C$ is $1$-Lipschitz as a map from $(C, \rho\upharpoonright C)$ to $\mathbb{Z}^n$ with the $\ell^1$ metric.

Fix $r\in\mathbb N^+$.
Since $\mathrm{asdim}(\mathbb Z^n)=n$, there is a partition $\{U_j\}_{j\in \mathbb N}$ of $\mathbb Z^n$ into sets of diameter at most $D$ for some $D>0$ such that every $\ell_1$-ball of radius $r$ in $\mathbb{Z}^n$ meets at most $n+1$ members of $\{U_j\}_{j\in \mathbb N}$.
For each $j\in\mathbb N$, define
$$
V_j=\bigcup_C h_C^{-1}(U_j),
$$
where $C$ ranges over the $E_\rho\upharpoonright F(X)$-classes.

Then $\{V_j:j\in\mathbb N\}$ is a partition of $F(X)$.
Take
$$
E=\bigcup_{j\in\mathbb N}
\F_{2r}(V_j).
$$
We first show that in $F(X)$ every $\rho$-ball of radius $r$ meets at most $n+1$ $E$-classes.
Fix $x\in F(X)$ and we then only focus on $C=[x]_{E_\rho}$.
For $y,z\in B_\rho(x,r) \cap V_j$, we have $\rho(y,z)\le2r$, so $y \mathrel{\F_{2r}(V_j)}z$.
Since $h_C$ is $1$-Lipschitz,
the image of $B_\rho(x,r)$ is contained
in $B_{\ell^1}(h_C(x),r)$, which meets at most $n+1$ members of $\{U_j\}_{j\in \mathbb N}$.
Thus, $B_\rho(x,r)$ meets at
most $n+1$ $E$-classes.

It remains to show that $E$ is uniformly bounded.
For each $U_j$, define $\beta^j\in\mathbb Z^n$ by
$$
\beta^j_i=\max_{\alpha \in U_j}\alpha_i+2r,
\qquad 1\le i\le n.
$$
Suppose that $x,y\in V_j$ satisfy
$\rho(x,y)\le2r$.
Thus, there exist
$u,v\in\mathbb N^n$ with $\|u\|_1+\|v\|_1\le2r$ such that
$f^u(x)=f^v(y)$.
Set
$$
w=h_C(x)+u=h_C(y)+v.
$$
Since $h_C(x),h_C(y)\in U_j$,
we have $w\le \beta^j$.
Hence
$$
f^{\beta^j-h_C(x)}(x)=f^{\beta^j-w}(f^u(x))=f^{\beta^j-w}(f^v(y))=f^{\beta^j-h_C(y)}(y).
$$
By the definition of
$\F_{2r}(V_j)$,
the same equality holds whenever
$x\mathrel{\F_{2r}(V_j)}y$.

Since the diameter of $U_j$ is at most $D$, we have
$\|\beta^j-h_C(x)\|_1\le n(D+2r)$
for every $x\in V_j$.
Consequently, if
$x\mathrel{\F_{2r}(V_j)}y$,
then
$$
\rho(x,y)\le\|\beta^j-h_C(x)\|_1
+\|\beta^j-h_C(y)\|_1\le2n(D+2r).
$$
Thus, $E$ is uniformly bounded.
\end{proof}

We now prove the equivalence of the following five statements.

\begin{theorem}
\label{gfeq}
Let $X$ be a standard Borel space, $n\in\mathbb{N}^+$, and $f_1,\dots,f_n\colon X\to X$ be commuting countable-to-one Borel functions. Let $\rho$ be the graph metric of $G_{f_1,\dots,f_n}$. Assume $F(X)$ is nonempty. 
Then the following statements are equivalent:
\begin{enumerate}
 \item $\sasd(F(X),\rho)<\infty$.
 \item $\sasd(F(X),\rho)=\asd(F(X),\rho)=\mathrm{asdim}(F(X),\rho)=n$.
 \item For every $r\in \mathbb{N}^+$,
    $\chi_B(G_r)<\infty$.
 \item For every $r\in \mathbb{N}^+$, there exists a Borel
    $r$-forward-independent hitting set
    $H\subseteq F(X)$ for $G_{f_1,\ldots,f_n}\upharpoonright F(X)$
    with syndeticity $2nr$.
 \item For every $r\in \mathbb{N}^+$, there exists a Borel $r$-forward-independent hitting set $H\subseteq F(X)$ for $G_{f_1,\dots,f_n}\upharpoonright F(X)$ with bounded syndeticity.
\end{enumerate}   
\end{theorem}

\begin{proof}

The equivalence of (1) and (2) follows from Theorem~\ref{thm: eq}, Proposition~\ref{prop:ctb to one sasd=asd}, and Proposition~\ref{functionasd}.
The implications $(1)\Rightarrow(3)$ and $(3)\Rightarrow(4)$ follow from Theorem~\ref{thm:G_r coloring} and Theorem~\ref{thm:finite-coloring to hitting}, respectively.
The implication $(4)\Rightarrow(1)$ follows from Theorem~\ref{thm:GHZ-linear} with $C=2n$.
Clearly, $(4)\Rightarrow(5)$.

We now prove $(5)\Rightarrow(3)$.
Fix $r\in\mathbb N^+$, and let $H\subseteq F(X)$ be a Borel $r$-forward-independent hitting set with syndeticity $M$ for some $M\in \mathbb{N}$.
Define a finite Borel coloring $c$ by letting $c(x)$ be the lexicographically least $\eta\in\mathbb N^n$ with $\|\eta\|_1\le M$ such that $f^\eta(x)\in H$.

Suppose that $xG_ry$ and $c(x)=c(y)=\eta$.
Choose $\alpha,\beta\in\{0,\ldots,r\}^n$ such that $\alpha\cdot\beta=\vec{0}$ and $f^\alpha(x)=f^\beta(y)$.
By commutativity, $f^\alpha(f^\eta(x))=f^\beta(f^\eta(y))$.
If $f^\eta(x)=f^\eta(y)$, then freeness implies $\alpha=\beta=\vec 0$.
Hence, $x=y$, a contradiction.
Thus, $f^\eta(x)$ and $f^\eta(y)$ are distinct points of $H$, contradicting the $r$-forward-independence of $H$.
Therefore, $c$ is a Borel proper coloring of $G_r$, proving (3).
\end{proof}

When $G$ is generated by a single function, the existence of $r$-forward-independent hitting sets is equivalent to the existence of such sets with bounded syndeticity for every $r\in\mathbb N^+$ (\cite[Corollary 5.5]{GHZ26}). 
The following example shows that this equivalence fails for graphs generated by two commuting finite-to-one Borel functions.
In fact, the graph admits a Borel $r$-forward-independent hitting set for every $r\in\mathbb N^+$, but admits no such set with bounded syndeticity for any $r\in\mathbb N^+$.
   
\begin{example}
        Let $[\mathbb N]^{\mathbb N}$ be the space of strictly increasing sequences of natural numbers equipped with the Borel structure inherited from the Baire space.
Define the shift map $S\colon[\mathbb N]^{\mathbb N}\to[\mathbb N]^{\mathbb N}$ by $S(x)(n)=x(n+1)$.
Let $X=[\mathbb N]^{\mathbb N}\times\mathbb N$ and define
$$
f_1(x,n)=(S(x),n),\qquad
f_2(x,n)=(x,n+1).
$$
Then $f_1$ and $f_2$ are commuting finite-to-one
Borel functions, and $F(X)=X$.

For $r\in \mathbb{N}^+$, let $$H_r=\{(x,n)\colon n=(r+1)\cdot x(0)\}.$$
Clearly, $H_r$ is Borel.


First, we show that $H_r$ is $r$-forward-independent.
Suppose that $(x,n),(y,m)\in H_r$ satisfy
$f_1^{\alpha_1}f_2^{\alpha_2}(x,n) =f_1^{\beta_1}f_2^{\beta_2}(y,m)$, where $\alpha,\beta\in\{0,\ldots,r\}^2$ and $\alpha
\cdot\beta=\vec{0}$.
Then $S^{\alpha_1}(x)=S^{\beta_1}(y)$ and $n+\alpha_2=m+\beta_2$.
Since $(x,n),(y,m)\in H_r$, we have $(r+1)\cdot(x(0)-y(0))=\beta_2-\alpha_2$.
As $|\beta_2-\alpha_2|\leq r$, it follows that $x(0)=y(0)$ and $n=m$.
Moreover, $\alpha_2=\beta_2=0$.
Since $x$ and $y$ are strictly increasing, the equality $S^{\alpha_1}(x)=S^{\beta_1}(y)$, together with $x(0)=y(0)$ and $\alpha_1\cdot\beta_1=0$, implies that $\alpha_1=\beta_1=0$.
Thus, $(x,n)=(y,m)$, proving that $H_r$ is $r$-forward-independent.

Next, we show $H_r$ is hitting. For $(x,n)\in [\mathbb N]^{\mathbb N}\times\mathbb N$, since $x$ is strictly increasing, there is some $k\in \mathbb N$ such that $(r+1)\cdot x(k)\ge n$. 
Thus, $$f_1^kf_2^{(r+1)\cdot x(k)- n}(x,n)\in H_r.$$
Therefore, $H_r$ is a Borel $r$-forward-independent hitting set.

        


On the other hand, the restriction of
$G_{f_1,f_2}$ to
$[\mathbb N]^{\mathbb N}\times\{0\}$
is isomorphic to the shift graph, whose  Borel chromatic number is infinite
(see \cite[Example 3.2]{KechrisSoleckiTodorcevic1999}).
Since $G_{f_1,f_2}$ is a subgraph of $ G_r$ for every
$r\in \mathbb{N}^+$, we have
$$
\chi_B(G_r)\ge\chi_B(G_{f_1,f_2})=\infty.
$$
By the proof of $(5)\Rightarrow(3)$ in Theorem~\ref{gfeq}, no Borel $r$-forward-independent hitting set with bounded syndeticity exists for any $r\in \mathbb{N}^+$.
 \end{example}


In \cite[Corollary~5.6]{GHZ26}, we obtained a Borel $3$-coloring on the free part for commuting finite-to-one Borel functions assuming the existence of Borel $r$-forward-independent hitting sets with syndeticity $Cr$ for every $r\in\mathbb N^+$, where $C$ is independent of $r$.
Here we extend this result to countable-to-one functions, requiring only bounded syndeticity at each scale.

\begin{corollary}
Let $X$ be a standard Borel space, $n\in\mathbb{N}^+$, and $f_1,\cdots,f_n\colon X\to X$ be commuting countable-to-one Borel functions. 
If for every $r\in \mathbb{N}^+$, there exists a Borel $r$-forward-independent hitting set $H\subseteq F(X)$ for $G_{f_1,\ldots,f_n}\upharpoonright F(X)$ with bounded syndeticity, then $\chi_B(G_{f_1,\dots,f_n}\upharpoonright F(X))\le 3.$
\end{corollary}

\begin{proof}
    By Theorems~\ref{thm: eq}, ~\ref{thm: Borel coloring} and ~\ref{gfeq}, we have $$\chi_B(G_{f_1,\dots,f_n}\upharpoonright F(X))\le 2\chi(G_{f_1,\dots,f_n}\upharpoonright F(X))-1.$$
    Since there is no odd cycle in the free part, we have $\chi(G_{f_1,\dots,f_n}\upharpoonright F(X))\le 2$.  
    Thus, $\chi_B(G_{f_1,\dots,f_n}\upharpoonright F(X))\le 3$.
\end{proof}

We say that a locally countable Borel graph has finite Borel asymptotic dimension (respectively, finite strong Borel asymptotic dimension) if its vertex set equipped with the graph metric has finite Borel asymptotic dimension (respectively, finite strong Borel asymptotic dimension).


In general, finite Borel asymptotic dimension (respectively, finite strong Borel asymptotic dimension) need not be preserved under taking Borel subgraphs. 
However, for commuting countable-to-one Borel functions, removing a generator
does not increase the strong Borel asymptotic dimension
on the original free part.
\begin{corollary}
    Let $X$ be a standard Borel space, $n\ge 2$, and $f_1,\dots,f_n\colon X\to X$ be commuting countable-to-one  Borel functions. Let $\rho$ be the graph metric of $G_{f_1,\dots,f_n}$ and $\rho'$ be the graph metric of $G_{f_1,\dots,f_{n-1}}$. 
    Then $\sasd(F_{f_1,\dots,f_n}(X),\rho')\leq\sasd(F_{f_1,\dots,f_n}(X),\rho)$.
\end{corollary}

\begin{proof}
We may assume that $F_{f_1,\dots,f_n}(X)\neq\varnothing$ and $\sasd(F_{f_1,\dots,f_n}(X),\rho)<\infty$.
By Theorem~\ref{gfeq}, we have $\sasd(F_{f_1,\dots,f_n}(X),\rho)=n$ and  $\chi_B\bigl((G_{f_1,\dots,f_n}\upharpoonright F_{f_1,\dots,f_n}(X))_r\bigr)<\infty$ for every $r\in \mathbb{N}^+$. 
Note that $(G_{f_1,\dots,f_{n-1}}\upharpoonright F_{f_1,\dots,f_n}(X))_r$ is a Borel subgraph of $(G_{f_1,\dots,f_n}\upharpoonright F_{f_1,\dots,f_n}(X))_r$, so its Borel chromatic number is also finite. 
By $(3)\Rightarrow(2)$ of Theorem~\ref{gfeq}
applied to $f_1\upharpoonright F_{f_1,\dots,f_n}(X),\dots,f_{n-1}\upharpoonright F_{f_1,\dots,f_n}(X)$, we have
$$
\sasd(F_{f_1,\dots,f_n}(X),\rho')=n-1<n=\sasd(F_{f_1,\dots,f_n}(X),\rho).
$$
\end{proof}

\subsection{Graphs on the whole space}

We now turn to the whole space $X$.
For this purpose, we introduce the following modification of the auxiliary graphs $G_r$.

For $r\in \mathbb{N}^+$ and $k\in\mathbb N$, define the \emph{$k$-strong $r$-proximity graph}
$G_r^k$ on $X$ by
$$
\begin{aligned}
x\,G_r^k\,y \iff
&f^{\vec k}(x)\ne f^{\vec k}(y)\text{ and there are } \alpha,\beta\in\{0,\ldots,r\}^n\text{ such that}\\
&\alpha\cdot\beta=\vec{0} \mbox{ and } f^\alpha(x)=f^\beta(y).
\end{aligned}
$$
These are locally countable Borel graphs, and $G_r^{k+1}\subseteq G_r^k$.
Moreover, for every $r\in\mathbb N^+$ and $k\in\mathbb N$, $G_r^k\upharpoonright F(X)=G_r$.


We next extend Theorem~\ref{thm:finite-coloring to hitting} to the whole space using the modified auxiliary graphs.

\begin{theorem}
\label{thm:whole-coloring-hitting}
    Let $X$ be a standard Borel space, $n\in\mathbb{N}^+$, and $f_1,\dots,f_n\colon X\to X$ be commuting countable-to-one Borel functions.
Let $r,m\in\mathbb N^+$ and $s\in\mathbb N$. If $\chi_B(G_r^s)\le m$, then there exists
a Borel $G_r^{s+(m+1)r}$-independent hitting set $H\subseteq X$ for
$G_{f_1,\ldots,f_n}$ with syndeticity $2nr$.
\end{theorem}

\begin{proof}
Fix a Borel proper coloring $c\colon X\to\{1,\ldots,m\}$ of $G_r^s$.
For each $x\in X$, define $c_x\colon\mathbb N^n\to\{1,\dots,m\}$ by $c_x(u)=c\bigl(f^u(x)\bigr).$

For each $x\in X$, set $P_0(x)=\varnothing$ and, for $1\le j\le m$, recursively define
$$
\begin{aligned}
    P_j(x)=P_{j-1}(x)\cup\bigl\{ u\in\mathbb N^n\colon \,c_x(u)=j\text{ and }\|u-v\|_\infty>r\text{ for every }v\in P_{j-1}(x)\bigr\}.
\end{aligned}    
$$
Let $P(x)=P_m(x)$.

By construction, for any $u,v\in P(x)$,
\begin{equation}\label{eq:P-color}
\|u-v\|_\infty\le r
\quad\Longrightarrow\quad
c_x(u)=c_x(v).
\end{equation}
Moreover, for every $u\in\mathbb N^n$, there exists $v\in P(x)$ such that
\begin{equation}\label{eq:P-cover}
\|u-v\|_\infty\le r.
\end{equation}
Set $t=mr+r$, and define
$$
    H=\{x\in X\colon \vec t\in P(x)\}.
$$
Then $H$ is Borel.

First, we show that $H$ is $G_r^{s+(m+1)r}$-independent.
Suppose that there are $x\neq y\in H$ satisfying $f^\alpha(x)=f^\beta(y)$, where $\alpha,\beta\in\{0,\dots,r\}^n$ and $\alpha\cdot\beta=\vec{0}$.
By the recursive definition, membership of $u$ in $P(x)$ depends only on the colors $c_x(v)$ at points $v\in\mathbb N^n$ satisfying $|v_i-u_i|\le mr$ for every $i$.
Since $t-\alpha_i\ge mr$ for every $i$, commutativity implies $c_x(\vec t+v) =c_y(\vec t-\alpha+\beta+v)$ for every $v\in\{-mr,\dots,mr\}^n$.
Therefore, 
$$\vec t\in P(x) \iff \vec t-\alpha+\beta\in P(y).$$
Since $x,y\in H$, both $\vec t$ and $\vec t-\alpha+\beta$ belong to $P(y)$.

Since $\|\beta-\alpha\|_\infty\le r$, by \eqref{eq:P-color}, we have
$c(f^{\vec t}(y))=c(f^{\vec t-\alpha+\beta}(y))$.
As $f^\beta(f^{\vec t}(y)) =f^\alpha(f^{\vec t-\alpha+\beta}(y))$, the definition of $G_r^s$ and the properness of $c$ imply
$$
f^{\vec s+\vec t}(y)=f^{\vec s+\vec t-\alpha+\beta}(y).
$$
Moreover, $f^\alpha(x)=f^\beta(y)$ gives $f^{\vec t}(x)=f^{\vec t-\alpha+\beta}(y)$.
Hence, $f^{\vec s+\vec t}(x)=f^{\vec s+\vec t}(y)$, which proves that $H$ is $G_r^{s+(m+1)r}$-independent.

It remains to show that $H$ is hitting with syndeticity $2nr$.
Fix $x\in X$.
By \eqref{eq:P-cover}, there exists $\beta\in P(x)$ such that
$\|\beta-(\vec t+\vec r)\|_\infty\le r$.
Set $\alpha=\beta-\vec t\in\{0,\ldots,2r\}^n$.
Since $c_{f^\alpha(x)}(u)=c_x(\alpha+u)$ for all $u\in\mathbb N^n$ and $t\ge mr$, the recursive definition implies
$$
\vec t\in P(f^\alpha(x)) \iff \vec t+\alpha\in P(x).
$$
Since $\vec t+\alpha=\beta\in P(x)$, we have $f^\alpha(x)\in H$.
Moreover, $\|\alpha\|_1\le2nr$. 
Thus, $H$ has syndeticity $2nr$.
\end{proof}

We next give a sufficient condition for finite strong Borel asymptotic dimension on the whole space in terms of Borel hitting sets.

\begin{theorem}
\label{thm:whole-hitting-dimension}
Let $X$ be a standard Borel space, $n\in\mathbb{N}^+$, and $f_1,\ldots,f_n\colon X\to X$ be commuting countable-to-one Borel functions.
Let $\rho$ be the graph metric of $G_{f_1,\ldots,f_n}$.
Suppose that there is $C\in\mathbb N^+$ such that, for every $r\in\mathbb N^+$, there exist $s\in\mathbb N$ and a Borel $G_r^{s}$-independent hitting set $H_r\subseteq X$ with syndeticity $Cr$.
Then $\sasd(X,\rho)\le(C+2)^n-1$.
\end{theorem}

\begin{proof}
Fix $r\in\mathbb N^+$, and let $s$ and $H_r$ be as in the assumption.
Since $H_r$ has syndeticity $Cr$, for each $x\in X$, there exists $\eta\in\mathbb N^n$ with $\|\eta\|_1\leq Cr$ such that $f^{\vec r+\eta}(x)\in H_r$.
Let $\eta(x)$ be the lexicographically least such $\eta$.
Define
$$
h(x)=f^{\vec r+\eta(x)}(x).
$$
Then $h$ is Borel. 
Define a Borel equivalence relation $E_r$ on $X$ by
$$
xE_ry\iff f^{\vec s}(h(x))=f^{\vec s}(h(y)).
$$

For every $x\in X$, we have $\rho(x,f^{\vec s}(h(x)))\le(n+C)r+ns$.
Thus, every $E_r$-class has diameter at most $2\bigl((n+C)r+ns\bigr)$.
By Proposition~\ref{prop:ctb to one sasd=asd}, $E_r$ is smooth.

We now show that every ball of radius $r$
meets at most $(C+2)^n$ classes of $E_r$.
Fix $x\in X$.
For any $y\in B_\rho(x,r)$, there exist
$\alpha,\beta\in\mathbb N^n$ such that $f^\alpha(y)=f^\beta(x)$ and $\|\alpha\|_1+\|\beta\|_1\le r$.

Since $\alpha_i\le r$ for every $i$,
we have
$$
h(y)=f^{\vec r+\eta(y)}(y)=f^{\vec r+\eta(y)-\alpha+\beta}(x).
$$
Hence, every point of $h(B_\rho(x,r))$ has the form $f^\xi(x)$ for some $\xi\in\{0,\ldots,(C+2)r\}^n$.

For each such $\xi$, consider
$$
\left(
\left\lfloor\frac{\xi_1}{r+1}\right\rfloor,
\ldots,
\left\lfloor\frac{\xi_n}{r+1}\right\rfloor
\right)
\in\{0,\ldots,C+1\}^n.
$$
There are at most $(C+2)^n$ possible values.

Suppose that $h(y)=f^u(x)$ and
$h(z)=f^v(x)$ for $y,z\in B_\rho(x,r)$, where $u,v\in\{0,\ldots,(C+2)r\}^n$ satisfy
$$
\left\lfloor\frac{u_i}{r+1}\right\rfloor=\left\lfloor\frac{v_i}{r+1}\right\rfloor
$$
for every $i$.
Then
$|u_i-v_i|\le r$ for every $i$.
Let $\mu=\max(v-u,\vec 0)$ and
$\nu=\max(u-v,\vec 0)$.
Then $\mu,\nu\in\{0,\ldots,r\}^n$, $\mu \cdot\nu=\vec{0}$, and $f^\mu(h(y))=f^\nu(h(z))$.
Since $h(y),h(z)\in H_r$ and $H_r$ is
$G_r^s$-independent, we obtain
$f^{\vec s}(h(y))=f^{\vec s}(h(z))$.
Thus, $yE_rz$.
Note that each $\lfloor u_i/(r+1)\rfloor$ has at most $C+2$ possible values, and two points belong to the same $E_r$-class whenever these values agree for all $i$. It follows that every ball of radius $r$ meets at most $(C+2)^n$ classes of $E_r$.
Therefore, $\sasd(X,\rho)\le(C+2)^n-1$.
\end{proof}

We now establish the analog of Theorem~\ref{gfeq}
for the whole space.

\begin{theorem}
\label{thm: whole-gfeq}
Let $X$ be a standard Borel space, $n\in\mathbb{N}^+$, and $f_1,\ldots,f_n\colon X\to X$ be commuting countable-to-one Borel functions.
Let $\rho$ be the graph metric of $G_{f_1,\ldots,f_n}$.
The following statements are equivalent:
\begin{enumerate}
    \item $\sasd(X,\rho)<\infty$.
    \item
    $\sasd(X,\rho)=\asd(X,\rho)=\mathrm{asdim}(X,\rho)<\infty$.
    \item For every $r\in\mathbb N^+$, there exists $s\in\mathbb N$ such that $\chi_B(G_r^s)<\infty$.
    \item For every $r\in\mathbb N^+$, there exist $s\in\mathbb N$ and a Borel $G_r^s$-independent hitting set $H\subseteq X$ with syndeticity $2nr$.
    \item For every $r\in\mathbb N^+$, there exist $s\in\mathbb N$ and a Borel $G_r^s$-independent hitting set $H\subseteq X$ with bounded syndeticity.
\end{enumerate}
\end{theorem}

\begin{proof}
The implication $(1)\Rightarrow(2)$ follows from Theorem~\ref{thm: eq}, and the reverse implication is immediate.

We prove $(1)\Rightarrow(3)$.
Let $d=\asd(X,\rho)<\infty$, and fix $r\in\mathbb N^+$.
There exist a Borel partition $U_0,\dots,U_d$ of $X$ and a constant $M\in\mathbb N$ such that $\diam(\F_{nr}(U_i))\leq M$ for every $0\leq i\leq d$.

For $0\leq i\leq d$ and $x\in U_i$, define
$$
H_i(x)=f^{\vec M}\left([x]_{\F_{nr}(U_i)}\right).
$$
Then $f^{\vec{M}}(x)\in H_i(x)\subseteq \{f^\alpha(x):\alpha\in\{0,\ldots,2M\}^n\}$.
Thus, $H_i(x)$ is nonempty and has at most $(2M+1)^n$ elements.

Fix a Borel linear order $\prec$ on $X$.
For $x\in U_i$, let
$$
h_i(x)=\big|\{z\in H_i(x):z\prec f^{\vec M}(x)\}\big|,
$$
and define $c(x)=(i,h_i(x))$.
Then $c$ is Borel and takes at most $(d+1)(2M+1)^n$ values.

Suppose that $xG_r^M y$ and $c(x)=c(y)$.
Then $x,y\in U_i$ for some $i$.
By the definition of $G_r^M$, there are $\alpha,\beta\in\mathbb N^n$ such that $f^\alpha(x)=f^\beta(y)$ and $\rho(x,y)\le\|\alpha\|_1+\|\beta\|_1\le nr$, so $x\mathrel{\F_{nr}(U_i)}y$.
Consequently, $H_i(x)=H_i(y)$.
Since $h_i(x)=h_i(y)$, we obtain
$f^{\vec M}(x)=f^{\vec M}(y)$, contradicting $xG_r^M y$.
Hence $c$ is a Borel proper coloring of $G_r^M$, proving (3).

The implication $(3)\Rightarrow(4)$ follows from Theorem~\ref{thm:whole-coloring-hitting}.
Under (4), we can apply Theorem~\ref{thm:whole-hitting-dimension} with $C=2n$ to obtain (1).
Clearly, $(4)\Rightarrow(5)$.

Finally, we prove $(5)\Rightarrow(3)$.
Fix $r\in\mathbb N^+$ and let $H\subseteq X$ be a Borel $G_r^s$-independent hitting set with syndeticity $M$ for some $s,M\in\mathbb N$.
Define a finite Borel coloring $c$ by letting $c(x)$ be the lexicographically least $\eta\in\mathbb N^n$ with $\|\eta\|_1\le M$ such that $f^\eta(x)\in H$.

Now, we show that $c$ is a Borel proper coloring of $G_r^{s+M}$.
Suppose that $xG_r^{s+M}y$ and
$c(x)=c(y)=\eta$.
Choose $\alpha,\beta\in\{0,\ldots,r\}^n$ such that $\alpha\cdot\beta=\vec{0}$  and $f^\alpha(x)=f^\beta(y)$.
By commutativity, $f^\alpha(f^\eta(x))=f^\beta(f^\eta(y))$.
Since $f^\eta(x),f^\eta(y)\in H$ and $H$ is $G_r^s$-independent, we obtain $f^{\vec s}(f^\eta(x))
=f^{\vec s}(f^\eta(y))$, which implies $f^{\vec s+\vec M}(x)=f^{\vec s+\vec M}(y)$.
This contradicts $xG_r^{s+M}y$.
Thus, we have $\chi_B(G_r^{s+M})<\infty$, proving (3).
\end{proof}

\begin{remark}
\label{remark}
Suppose in Theorem~\ref{thm: whole-gfeq}  that each of $f_1, \dots, f_n$ is bounded-to-one.
Then $G_r^0$ has bounded degree and hence $\chi_B(G_r^0)<\infty$ for every $r\in\mathbb N^+$. Theorem~\ref{thm: whole-gfeq}  implies that
$\sasd(X, \rho)<\infty$, and hence $E_{f_1,\dots, f_n}$ is hyperfinite. This recovers a recent theorem of Shinko, Weilacher and Yu \cite{ShinkoWeilacherYuCommutingFunctions}. Moreover, 
by Theorem~\ref{thm: whole-gfeq} and \cite[Corollary~1.3]{WYZ26}, we obtain
$$
\sasd(X,\rho)=\asd(X,\rho)
=\mathrm{asdim}(X,\rho)\le n.
$$
\end{remark}

\vskip -12pt
As a direct consequence of Proposition~\ref{prop: increasingunion},
we obtain the following result.

\begin{proposition}\label{prop4.14}
    Let $X$ be a standard Borel space, and let
 $\mathcal F=\{f_i\}_{i\ge1}$ be a countable sequence of commuting
countable-to-one Borel functions on $X$.
For each $n\in\mathbb N^+$, let $\rho_n$ be the graph metric on
$G_{f_1,\ldots,f_n}$.
If $\sasd(X,\rho_n)<\infty$ for every $n\in\mathbb N^+$,
then $E_\mathcal F$ is hyperfinite.
\end{proposition}

\section{Borel Asymptotic Separation Index}

In this section, we characterize the finiteness of the Borel asymptotic separation index for graphs generated by commuting countable-to-one Borel functions and study its connection with hyperfiniteness.

\subsection{Monoidal actions}
We will need some results from \cite[Section 2]{ShinkoWeilacherYuCommutingFunctions} and \cite[Section 2]{WYZ26} in our proofs, which are formulated in terms of monoidal actions. Thus, we review the terminology and results in this subsection.

We will only work with finitely generated commutative monoids such as $\mathbb{N}^n$ for some $n\geq 1$.  Let $M$ be a finitely generated commutative (additive) monoid. A \emph{congruence} on $M$ is an equivalence relation $\sim$ such that for any $\alpha, \beta, \gamma\in M$, if $\alpha\sim\beta$, then $\alpha+\gamma\sim\beta+\gamma$. If $\sim$ is a congruence on $M$, then $M/\sim$ is again a finitely generated commutative monoid. Recall R\'{e}dei's theorem that any increasing sequence of congruences on a finitely generated commutative monoid is eventually constant, or equivalently that any congruence on such a monoid is finitely generated. It follows that there are only countably many congruences on $M$.

A commutative monoid $M$ is \emph{cancellative} if $\alpha+\gamma=\beta+\gamma$ implies $\alpha=\beta$ for any $\alpha, \beta, \gamma\in M$. For any commutative monoid $M$, the \emph{group completion} $M^{\gp}$ is the abelian group of formal differences $\alpha-\beta$ for $\alpha, \beta\in M$. The map $\iota\colon M\to M^{\gp}$ naturally defined by $\iota(\alpha)=\alpha-0^M$ is injective if and only if $M$ is cancellative. If $M$ is a finitely generated commutative monoid, and $N=\iota(M)\subseteq M^{\gp}$, then $N$ is cancellative and $N^{\gp}=M^{\gp}$ (\cite[Lemma 2.9]{WYZ26}).

Let $M$ be a finitely generated commutative monoid. An action $M\curvearrowright X$ of $M$ on a set $X$ is \emph{free} if for all $\alpha, \beta\in M$ and $x\in X$, if $\alpha\cdot x=\beta\cdot x$ then $\alpha=\beta$. Let $M\curvearrowright X$ be an action. For any $x\in X$, we define $\sim_x$ on $M$ by 
$$ \alpha\sim_x\beta\iff \alpha\cdot x=\beta\cdot x. $$
Then $\sim_x$ is a congruence on $M$ (\cite[Lemma 2.3]{ShinkoWeilacherYuCommutingFunctions}). Moreover, for any $x\in X$ and $\gamma\in M$, we have $\sim_x\,\subseteq\, \sim_{\gamma\cdot x}$ (\cite[Lemma 2.4]{ShinkoWeilacherYuCommutingFunctions}). Let $E_M$ be the equivalence relation given by the action $M\curvearrowright X$, i.e., 
$$ xE_M y\iff \exists \alpha, \beta\in M\ \alpha\cdot x=\beta\cdot y. $$
Then for any $E_M$-class $C$, there is $x\in C$ such that $\sim_y\,\subseteq\, \sim_x$ for any $y\in C$, i.e., $\sim_x$ is maximum in the inclusion order among all $\{\sim_y\colon yE_Mx\}$ (\cite[Proposition 2.5]{ShinkoWeilacherYuCommutingFunctions}). Call $x\in X$ \emph{stable} if $\sim_x$ is maximum in $\{\sim_y\colon yE_Mx\}$. Let $\mathcal{S}(X)$ be the set of all stable points in $X$. Then
$$ x\in \mathcal{S}(X)\iff \forall \alpha, \beta, \gamma\in M\ [ (\alpha+\gamma)\cdot x=(\beta+\gamma)\cdot x\rightarrow \alpha\cdot x=\beta\cdot x]. $$
The set $\mathcal{S}(X)$ is a complete section for $E_M$, and is invariant under the action of $M$ (\cite[Proposition 2.6]{ShinkoWeilacherYuCommutingFunctions}). If $X$ is a standard Borel space and the action $M\curvearrowright X$ is Borel, then $\mathcal{S}(X)$ is a Borel subset of $X$.

For any commutative monoid $M$ and action $M\curvearrowright X$, for any $x\in X$ and congruence $\sim$ with $\sim\,\subseteq\, \sim_x$, the action $M\curvearrowright M\cdot x$ \emph{descends} to an action of $M/\sim$, i.e., if $\alpha\sim\beta$ then $\alpha\cdot y=\beta\cdot y$ for any $y\in M\cdot x$. It follows that if $x$ is stable and $\sim\,=\,\sim_x$, then the induced action $(M/\sim)\,\curvearrowright M\cdot x$ is free (\cite[Lemma 2.11]{ShinkoWeilacherYuCommutingFunctions}). 

These facts are applicable to the graphs generated by commuting Borel functions. Let $X$ be a standard Borel space and $f_1,\dots, f_n\colon X\to X$ be commuting Borel functions. This situation is naturally associated with an action of the monoid $\mathbb{N}^n$ on $X$, where $\alpha\cdot x=f^\alpha(x)$. For each $E_{f_1,\dots,f_n}$-class $C$, there exists a maximum element of $\{\sim_x\colon x\in C\}$, which we denote by $\sim_C$. In fact, for any $x\in \mathcal{S}(X)\cap C$, we have $\sim_x\,=\, \sim_C$. We then have that the action $\mathbb{N}^n\curvearrowright \mathcal{S}(X)\cap C$ descends to an action of $\mathbb{N}^n/\sim_C$, and the induced action $(\mathbb{N}^n/\sim_C)\, \curvearrowright \mathcal{S}(X)\cap C$ is free (\cite[Corollary 2.12]{ShinkoWeilacherYuCommutingFunctions}).

It is also easy to see that $\mathcal{S}(X)$ is hitting and it contains the free part $F(X)$. In fact, for any $x\in X$, there exists $k\in\mathbb{N}$ such that $f^{\vec{k}}(x)\in \mathcal{S}(X)$. For $x\in X$, define
$$ t(x)=\min\{k\in\mathbb{N}\colon f^{\vec{k}}(x)\in \mathcal{S}(X)\}. $$
Then for any $1\leq i\leq n$, we have $t(f_i(x))\leq t(x)\leq t(f_i(x))+1$ (\cite[Proposition 2.8]{ShinkoWeilacherYuCommutingFunctions}). For $x\in X$, define
$$ T(x)=f^{\vec{t(x)}}(x)\in \mathcal{S}(X). $$
Let $\rho$ be the graph metric on $G_{f_1,\dots, f_n}$. Then it is easy to check that $T\colon X\to X$ is $n$-Lipschitz, i.e., for any $x,y\in X$,
$$ \rho(T(x), T(y))\leq n\rho(x,y). $$

\subsection{Borel asymptotic separation index}
In this subsection, we establish several equivalent
conditions for the finiteness of the Borel asymptotic
separation index for graphs generated by commuting
countable-to-one Borel functions. 

We begin with the
following result on the stable part.

\begin{theorem}\label{thm:asdS} Let $X$ be a set, $n\in\mathbb{N}^+$, and $f_1,\dots, f_n\colon X\to X$ be commuting functions. Let $\rho$ be the graph metric of $G_{f_1,\dots, f_n}\upharpoonright \mathcal{S}(X)$. Then $\operatorname{asdim}(\mathcal{S}(X), \rho)\leq n$.
\end{theorem}

\begin{proof} 
 This is similar to the proof of Proposition~\ref{functionasd}. For each $(E_\rho\upharpoonright \mathcal{S}(X))$-class $C$, fix a point $x_C\in C$. There is a congruence $\sim_C$ on $\mathbb{N}^n$ such that the induced action $(\mathbb{N}^n/\sim_C)\,\curvearrowright \mathcal{S}(X)\cap C$ is free. Let $\Gamma_C=(\mathbb{N}^n/\sim_C)^{\gp}$. Then $\Gamma_C$ is a finitely generated abelian group and hence countable. By stability, $\mathbb{N}^n/\sim_C$ is cancellative, so we identify it with its image in $\Gamma_C$. For $v\in\mathbb{Z}^n$, write $[v]_{\sim_C}=\sum_i v_i[e_i]_{\sim_C}$ in $\Gamma_C$.

For any $x\in C$, there are $\alpha, \beta\in\mathbb{N}^n$ such that $f^{\alpha}(x_C)=f^{\beta}(x)$. We define
$$ h_C(x)=[\alpha]_{\sim_C}-[\beta]_{\sim_C}\,\in \Gamma_C. $$
It is routine to check that this definition does not depend on the choice of $\alpha$ and $\beta$. Moreover, for any $1\leq i\leq n$, we have
$$ h_C(f_i(x))=h_C(x)+[e_i]_{\sim_C}, $$
where $e_i$ is the $i$-th generator of $\mathbb{N}^n$. We equip $\Gamma_C$ with the graph metric $\rho_C$ of the graph generated by the functions $y\mapsto y+[e_i]_{\sim_C}$ for $1\leq i\leq n$. Then $h_C\colon C\to \Gamma_C$ is $1$-Lipschitz, i.e., for any $x,x'\in C$, $\rho_C(h_C(x), h_C(x'))\leq \rho(x,x')$.

Let $\mathcal{C}$ be the set of $\sim_C$ for all $(E_\rho\upharpoonright \mathcal{S}(X))$-classes $C$. By R\'{e}dei's theorem, $\mathcal{C}$ is countable. Let $Y$ be the disjoint union of all $\Gamma_C$ for $\sim_C\,\in \mathcal{C}$. Then $Y$ is a countable set. Define, for each $1\leq i\leq n$, a function $\varphi_i\colon Y\to Y$ by letting
$$ \varphi_i(y)=y+[e_i]_{\sim_C} $$
if $y\in \Gamma_C$. Then $\varphi_1, \dots, \varphi_n$ are commuting bijections on $Y$. Let $\rho_Y$ be the graph metric on $Y$. Then in fact $\rho_Y$ is a disjoint union of $\rho_C$ for $\sim_C\,\in \mathcal{C}$, with $\rho_Y(y,y')=\infty$ for $y$ and $y'$ coming from different $\sim_C\in \mathcal{C}$. Since $\varphi_1,\dots, \varphi_n$ are bounded-to-one, by \cite[Theorem 1.2]{WYZ26}, we have $\operatorname{asdim}(Y, \rho_Y)\leq n$. 

Fix $r\in\mathbb{N}^+$. There is an integer $D>0$ and there is a partition $\{U_j\}_{j\in\mathbb{N}}$ of $Y$ into sets of $\rho_Y$-diameter at most $D$ such that every $\rho_Y$-ball of radius $r$ meets at most $n+1$ members of $\{U_j\}_{j\in\mathbb{N}}$. Note that for each $j\in\mathbb{N}$ and $\Gamma_C\subseteq Y$, if $U_j\cap \Gamma_C\neq\varnothing$ then $U_j\subseteq \Gamma_C$. 

For any $j\in\mathbb{N}$, define $V_j=\bigcup_Ch_C^{-1}(U_j)$, where $C$ ranges over all $(E_\rho\upharpoonright \mathcal{S}(X))$-classes. Then $\{V_j\}_{j\in\mathbb{N}}$ is a partition of $\mathcal{S}(X)$. Take $E=\bigcup_{j\in\mathbb{N}}\F_{2r}(V_j)$.

We first show that in $\mathcal{S}(X)$ every $\rho$-ball of radius $r$ meets at most $n+1$ many $E$-classes. For this, fix an $(E_\rho\upharpoonright \mathcal{S}(X))$-class $C$ and an $x\in C$. For $y, z\in B_\rho(x,r)\cap V_j$, we have $\rho(y,z)\leq 2r$, so $y\,\F_{2r}(V_j)\, z$. Since $h_C$ is $1$-Lipschitz, the image of $B_\rho(x,r)$ is contained in $B_{\rho_Y}(h_C(x), r)$, which meets at most $n+1$ members of $\{U_j\}_{j\in\mathbb{N}}$. Thus, $B_\rho(x,r)$ meets at most $n+1$ $E$-classes.

It remains to show that $E$ is uniformly bounded. For this, fix an $(E_\rho\upharpoonright \mathcal{S}(X))$-class $C$ and $j\in\mathbb{N}$ with $U_j\cap \Gamma_C\neq\varnothing$. We have $U_j\subseteq \Gamma_C$. Fix $a\in U_j$. Since $\operatorname{diam}_{\rho_Y}(U_j)\leq D$, for each $x\in C\cap V_j$, there is some $\alpha_x\in \mathbb{Z}^n$ such that $\|\alpha_x\|_1\leq D$ and
$h_C(x)=a+[\alpha_x]_{\sim_C}$. Define $\beta=\vec D+2\vec r$. Then $\beta-\alpha_x\in\mathbb{N}^n$ and $\|\beta-\alpha_x\|_1\leq 2n(D+r)$. Now suppose $x, y\in C\cap V_j$ and $\rho(x,y)\leq 2r$. Then there are $\mu, \nu\in\mathbb{N}^n$ with $\|\mu\|_1+\|\nu\|_1\leq 2r$ such that $f^{\mu}(x)=f^{\nu}(y)$. We have
$$\begin{aligned}a+[\alpha_x+\mu]_{\sim_C}&=h_C(x)+[\mu]_{\sim_C}=h_C(f^{\mu}(x))\\&=h_C(f^{\nu}(y))=h_C(y)+[\nu]_{\sim_C}=a+[\alpha_y+\nu]_{\sim_C}.\end{aligned} $$

Let $w=\alpha_x+\mu$ and $w'=\alpha_y+\nu$. Then $\beta-w,\beta-w'\in\mathbb{N}^n$ and $[\beta-w]_{\sim_C}=[\beta-w']_{\sim_C}$ in $\Gamma_C$. By cancellativity, $\beta-w\sim_C\beta-w'$. Applying this at $z=f^\mu(x)=f^\nu(y)\in C$, we obtain $$ f^{\beta-\alpha_x}(x)=f^{\beta-w}(z)=f^{\beta-w'}(z)=f^{\beta-\alpha_y}(y). $$

Suppose further $x\, \F_{2r}(V_j)\, y$. Then there exist $k\in\mathbb{N}$ and $x=x_0,x_1,\dots, x_k=y$ such that for all $0\leq \ell<k$, $x_{\ell}\in V_j$ and $\rho(x_{\ell}, x_{\ell+1})\leq 2r$. We then have that for all $0\leq \ell<k$, $f^{\beta-\alpha_{x_\ell}}(x_\ell)=f^{\beta-\alpha_{x_{\ell+1}}}(x_{\ell+1})$. It follows that $f^{\beta-\alpha_x}(x)=f^{\beta-\alpha_y}(y)$. Hence
$$ \rho(x,y)\leq \|\beta-\alpha_x\|_1+\|\beta-\alpha_y\|_1\leq 4n(D+r). $$

We have thus shown that $\operatorname{asdim}(\mathcal{S}(X), \rho)\leq n$.
\end{proof}

As the first application, we obtain the following hyperfiniteness result.

\begin{theorem}\label{thm:asihyp} Let $X$ be a standard Borel space, $n\in\mathbb{N}^+$, and $f_1, \dots, f_n\colon X\to X$ be commuting countable-to-one Borel functions. Let $\rho$ be the graph metric of $G_{f_1,\dots, f_n}$. If $\operatorname{asi}_B(X,\rho)<\infty$, then $E_{f_1,\dots, f_n}$ is hyperfinite.
\end{theorem}

\begin{proof}
By Proposition~\ref{prop:ctb to one sasd=asd}, we have $\sasi(X,\rho)=\operatorname{asi}_B(X,\rho)<\infty$. Let $\mathbb{N}^n\curvearrowright X$ be the monoidal action given by $f_1, \dots, f_n$. Since $\mathcal{S}(X)$ is invariant for the action of $\mathbb{N}^n$, $\rho\upharpoonright \mathcal{S}(X)$ is the graph metric of $G_{f_1,\dots, f_n}\upharpoonright \mathcal{S}(X)$. It follows that $\sasi(\mathcal{S}(X), \rho\upharpoonright \mathcal{S}(X))\leq \sasi(X, \rho)<\infty$. By Theorem~\ref{thm: eqw} and Theorem~\ref{thm:asdS}, we have $$\begin{aligned}\sasd(\mathcal{S}(X), \rho\upharpoonright \mathcal{S}(X))&=\operatorname{asdim}_B(\mathcal{S}(X), \rho\upharpoonright \mathcal{S}(X))\\&=\operatorname{asdim}(\mathcal{S}(X), \rho\upharpoonright \mathcal{S}(X))\leq n.\end{aligned}$$ By Lemma~\ref{lem: sasdhf}, $E_{f_1,\dots, f_n}\upharpoonright \mathcal{S}(X)$ is hyperfinite. Since $\mathcal{S}(X)$ is a Borel complete section for $E_{f_1,\dots, f_n}$, $E_{f_1,\dots, f_n}$ is hyperfinite by \cite[Proposition 5.2 (4)]{DoughertyJacksonKechris1994}.
\end{proof}


We temporarily turn to general locally countable Borel graphs and show an upper bound on the Borel asymptotic separation index of the whole space given by that of a Borel complete section.

\begin{theorem}\label{thm:asicompletesection} Let $(X, \rho)$ be a Borel extended metric space with $E_\rho$ countable. Let $A\subseteq X$ be a Borel complete section for $E_\rho$. The following hold.
\begin{enumerate}
\item If $\operatorname{asi}_B(A, \rho\upharpoonright A)<\infty$, then $\operatorname{asi}_B(X, \rho)\leq 2\cdot \operatorname{asi}_B(A, \rho\upharpoonright A)+1<\infty$.
\item If $\sasi(A, \rho\upharpoonright A)<\infty$, then $\sasi(X, \rho)\leq 2\cdot \sasi(A, \rho\upharpoonright A)+1<\infty$.
\end{enumerate}
\end{theorem}

\begin{proof} 

For each $x\in X$, define $c(x)=\rho(x,A)$.
Since $A$ is a complete section, $c(x)<\infty$ for all
$x\in X$.
Note that $c$ is Borel and $1$-Lipschitz.


Now fix $r>0$.
For $j\in\mathbb{N}$, define
$$
X_j=\{x\in X\colon 2jr\leq c(x)<2(j+1)r\}.
$$
Then $X$ is the disjoint union of $X_j$ for
$j\in\mathbb{N}$.
By the Feldman-Moore theorem, there is a Borel function
$s\colon X\to A$ such that for each $j\in\mathbb{N}$
and $x\in X_j$, $\rho(x,s(x))<2(j+1)r$.
Note that for $x, y\in X_j$ with $\rho(x,y)\leq 2r$, we have
$$
\begin{aligned}
\rho(s(x),s(y))
&\leq \rho(s(x),x)+\rho(x,y)+\rho(y,s(y))\\
&<4(j+1)r+2r=(4j+6)r.
\end{aligned}
$$

We now prove (1). Suppose $\operatorname{asi}_B(A,\rho\upharpoonright A)=m<\infty$. Then for any $j\in\mathbb{N}$ there is a bounded Borel equivalence relation $E_j$ on $A$ such that every ball of radius $(4j+6)r$ meets at most $m+1$ many $E_j$-classes. Define an equivalence relation $F_r$ on $X$ by
$$ x\,F_r\,y\iff \exists j\in \mathbb{N}\ \big(\,x, y\in X_j \mbox{ and } s(x)\,E_j\, s(y)\,\big). $$
Then $F_r$ is bounded. In fact, for $x\,F_r\, y$ with $x,y\in X_j$, we have
$$ 
\begin{aligned}\rho(x,y)&\leq \rho(x, s(x))+\rho(s(x), s(y))+\rho(s(y), y)\\
&< 4(j+1)r+\diam_\rho([s(x)]_{E_j})<\infty. 
\end{aligned}$$

It remains to show that every ball of radius $r$ meets at most $2(m+1)$ many $F_r$-classes. 
To see this, fix $x\in X$. Since $c$ is $1$-Lipschitz, we have $c(B_\rho(x,r))\subseteq [c(x)-r, c(x)+r]$. Clearly, $c^{-1}([c(x)-r, c(x)+r])$ meets at most two distinct $X_j$. For each $j$ with $B_\rho(x,r)\cap X_j\ne\varnothing$, fix $y\in B_{\rho}(x,r)\cap X_j$. For any $z\in B_{\rho}(x,r)\cap X_j$, we have $\rho(y,z)\leq 2r$ and then $\rho(s(y), s(z))< (4j+6)r$ .

Thus,
$$ s(B_{\rho}(x,r)\cap X_j)\subseteq B_\rho(s(y), (4j+6)r)\cap A. $$

Since $B_\rho(s(y),(4j+6)r)\cap A$ meets at most $m+1$ $E_j$-classes, $B_\rho(x,r)$ meets at most $2(m+1)$ $F_r$-classes.
Therefore $\operatorname{asi}_B(X,\rho)\leq 2m+1=2\cdot\operatorname{asi}_B(A, \rho\upharpoonright A)+1$.

The proof of (2) is the same, except that each $E_j$ can be assumed to be smooth, which implies that the equivalence relation $F_r$ is smooth.
\end{proof}

We now return to graphs generated by commuting countable-to-one Borel functions.
The following theorem shows that if the Borel asymptotic separation index is finite, then it is at most $1$.

\begin{theorem}\label{thm:asileq1} Let $X$ be a standard Borel space, $n\in\mathbb{N}^+$, and $f_1, \dots, f_n\colon X\to X$ be commuting countable-to-one Borel functions. Let $\rho$ be the graph metric of $G_{f_1,\dots, f_n}$. If $\asi(X,\rho)<\infty$, then $\sasi(X,\rho)\leq 1$.
\end{theorem}

\begin{proof} By Proposition~\ref{prop:ctb to one sasd=asd}, $\sasi(X,\rho)=\operatorname{asi}_B(X,\rho)<\infty$. Let $\mathcal{S}(X)$ be the set of all stable points in $X$. Then $\mathcal{S}(X)$ is invariant under the action of the monoid $\mathbb{N}^n$ given by $f_1, \dots, f_n$. It follows that the graph metric on $\mathcal{S}(X)$ is $\rho\upharpoonright \mathcal{S}(X)$. Thus, $\sasi(\mathcal{S}(X), \rho\upharpoonright \mathcal{S}(X))\leq \sasi(X, \rho)<\infty$. For notational simplicity, we also denote $\rho\upharpoonright \mathcal{S}(X)$ by $\rho$. 

By Theorem~\ref{thm:asdS} and Theorem~\ref{thm: eqw}, we have 
$$\sasd(\mathcal{S}(X), \rho)=\operatorname{asdim}_B(\mathcal{S}(X), \rho)=\operatorname{asdim}(\mathcal{S}(X), \rho)\leq n $$
and 
$$ \sasi(\mathcal{S}(X), \rho)\leq 1. $$

For any $x\in X$, recall that $t(x)=\min\{k\colon f^{\vec{k}}(x)\in \mathcal{S}(X)\}$ and $T(x)=f^{\overrightarrow{t(x)}}(x)$. Then $T\colon X\to \mathcal{S}(X)$ is $n$-Lipschitz. Define $h(x)=(T(x), t(x))\in \mathcal{S}(X)\times \mathbb{N}$. Consider $\mathcal{S}(X)\times\mathbb{N}$ with the extended metric 
$$ d((x,k), (y, \ell))=\rho(x,y)+|k-\ell|. $$
Then for any $x, y\in X$,
$$ d(h(x), h(y))=\rho(T(x), T(y))+|t(x)-t(y)|\leq (n+1)\rho(x,y). $$
Thus, $h$ is $(n+1)$-Lipschitz. 

We claim that if $A\subseteq \mathcal{S}(X)\times\mathbb{N}$ is $d$-bounded, then $h^{-1}(A)$ is $\rho$-bounded. To see this, suppose $\diam_d(A)\leq M$. Then for $x, y\in h^{-1}(A)$, we have $d(h(x), h(y))=\rho(T(x), T(y))+|t(x)-t(y)|\leq M$, and thus
$$ \begin{array}{rcl} \rho(x,y)&\leq& \rho(x, T(x))+\rho(T(x), T(y))+\rho(T(y), y) \\
&\leq& nt(x)+M+nt(y) \\
&\leq& nt(x)+M+nt(x)+nM=2nt(x)+(n+1)M. 
\end{array}$$
Since $x$ is arbitrary, we have that $\diam_\rho(h^{-1}(A))<\infty$.

Next, we prove that $\operatorname{asdim}(\mathcal{S}(X)\times\mathbb{N},d)\leq n+1$. For this, define functions on $X\times \mathbb{N}$:
$$ g_i(x,k)=(f_i(x),k) \mbox{ for $1\leq i\leq n$ and } g_{n+1}(x,k)=(x,k+1). $$

Then $g_1, \dots, g_{n+1}$ are commuting countable-to-one functions, and $d$ is the graph metric of $G_{g_1,\dots, g_{n+1}}\upharpoonright(\mathcal{S}(X)\times\mathbb N)$. 
We verify that $\mathcal{S}(X\times\mathbb{N})=\mathcal{S}(X)\times\mathbb{N}$. 
Note that
$$\begin{array}{rcl} (\alpha, a)\sim_{(x,k)}(\beta, b)&\iff &g^{(\alpha, a)}(x,k)=g^{(\beta, b)}(x,k) \\
&\iff & f^{\alpha}(x)=f^{\beta}(x) \mbox{ and } k+a=k+b \\
&\iff &\alpha\sim_x\beta\mbox{ and } a=b. 
\end{array}$$
It follows that 
$$ \sim_{(y,\ell)}\ \subseteq\ \sim_{(x,k)}\iff \sim_y\ \subseteq\ \sim_x. $$
Thus,
$$\begin{array}{rcl} (x,k)\in \mathcal{S}(X\times\mathbb{N})&\iff &\sim_{(y,\ell)}\ \subseteq\ \sim_{(x,k)} \mbox{ for all $(y,\ell)\in [x]_{E_\rho}\times \mathbb{N}$} \\
&\iff & \sim_y\ \subseteq\ \sim_x \mbox{ for all $y\in [x]_{E_\rho}$} \\
&\iff & x\in \mathcal{S}(X). 
\end{array}
$$
By Theorem~\ref{thm:asdS}, we have that $\operatorname{asdim}(\mathcal{S}(X)\times \mathbb{N},d)=\operatorname{asdim}(\mathcal{S}(X\times\mathbb{N}), d)\leq n+1$.

Now we prove $\sasi(\mathcal{S}(X)\times\mathbb{N}, d)<\infty$. Note that $\mathcal{S}(X)\times\{0\}$ is a Borel complete section for $E_d$. Moreover, $d((x,0), (y,0))=\rho(x,y)$ for any $x, y\in \mathcal{S}(X)$. Thus, $\sasi(\mathcal{S}(X)\times\{0\}, d)=\sasi(\mathcal{S}(X), \rho)$. By Theorem~\ref{thm:asicompletesection}, $\sasi(\mathcal{S}(X)\times\mathbb{N}, d)\leq 2\cdot \sasi(\mathcal{S}(X)\times\{0\}, d)+1<\infty$.

By Theorem~\ref{thm: eqw} and the facts $\operatorname{asdim}(\mathcal{S}(X)\times\mathbb{N}, d)<\infty$ and $\sasi(\mathcal{S}(X)\times\mathbb{N}, d)<\infty$, we have $\sasi(\mathcal{S}(X)\times\mathbb{N}, d)\leq 1$. 

We are now ready to verify $\sasi(X,\rho)\leq 1$. Fix $r>0$. There is a bounded smooth Borel equivalence relation $F$ such that every $d$-ball of radius $(n+1)r$ in $\mathcal{S}(X)\times \mathbb{N}$ meets at most two $F$-classes. Define an equivalence relation $E$ on $X$ by $x\, E\, y$ if and only if $h(x)\, F\,h(y)$. Since $h$ is Borel and $F$ is smooth, $E$ is smooth and Borel. For each $x\in X$, $[x]_E=h^{-1}([h(x)]_F)$ is $\rho$-bounded. Since $h$ is $(n+1)$-Lipschitz, we also have $h(B_\rho(x,r))\subseteq B_d(h(x), (n+1)r)$. Thus, every $\rho$-ball of radius $r$ meets at most two $E$-classes. This shows $\sasi(X,\rho)\leq 1$.
\end{proof}

Combining the preceding results, we obtain the following equivalent characterizations.

\begin{theorem}\label{thm:asieq} Let $X$ be a standard Borel space, $n\in\mathbb{N}^+$, and $f_1,\dots, f_n\colon X\to X$ be commuting countable-to-one Borel functions. Let $\rho$ be the graph metric on $G_{f_1,\dots, f_n}$. Then the following statements are equivalent:
\begin{enumerate}
\item $\operatorname{asi}_B(X, \rho)<\infty$.
\item $\sasi(X,\rho)\leq 1$.
\item $\sasi(\mathcal{S}(X), \rho\upharpoonright \mathcal{S}(X))\leq 1$.
\item $\sasd(\mathcal{S}(X),\rho\upharpoonright \mathcal{S}(X))\leq n$.
\item There is a Borel complete section $A\subseteq X$ such that $\operatorname{asi}_B(A,\rho\upharpoonright A)<\infty$.
\item For every Borel subset $A\subseteq X$, $\asi(A,\rho\upharpoonright A)\leq 1$.
\item For any $r\in\mathbb{N}^+$ there is a Borel $G^r_r$-independent hitting set $H\subseteq \mathcal{S}(X)$ for $G_{f_1,\dots, f_n}\upharpoonright \mathcal{S}(X)$ with syndeticity $2nr$.
\end{enumerate}
Moreover, if any of the statements holds, then $E_\rho$ is hyperfinite.
\end{theorem}

\begin{proof} By Theorem~\ref{thm:asihyp}, (1) implies the hyperfiniteness of $E_\rho$. As for the equivalence of the clauses, $(1)\Rightarrow(2)$ follows from Theorem~\ref{thm:asileq1}. 

$(2)\Rightarrow(3)\Rightarrow(5)$ and $(2)\Rightarrow(6)\Rightarrow (5)$ are obvious.

$(5)\Rightarrow(1)$ holds by Theorem~\ref{thm:asicompletesection}.

$(3)\Rightarrow(4)$ follows from Theorems~\ref{thm: eqw} and ~\ref{thm:asdS}. 

$(4)\Rightarrow(3)$ holds by Theorem~\ref{thm: eq}.

$(7)\Rightarrow(4)$ follows from Theorems~\ref{thm: whole-gfeq} and \ref{thm:asdS} since the graph metric on $\mathcal{S}(X)$ is $\rho\upharpoonright \mathcal{S}(X)$.

Finally we show $(4)\Rightarrow(7)$. By Theorem~\ref{thm: whole-gfeq}, for any $r\in\mathbb{N}^+$, there exist $s\in \mathbb{N}$ and a Borel $G^s_r$-independent hitting set $H\subseteq \mathcal{S}(X)$ for $G_{f_1,\dots, f_n}\upharpoonright \mathcal{S}(X)$ with syndeticity $2nr$. We claim that for any $s\geq r$, $G^s_r\upharpoonright \mathcal{S}(X)=G^r_r\upharpoonright \mathcal{S}(X)$. First, note that if $s\geq r$ then $G^s_r\subseteq G^r_r$. Thus, we only need to show $G^r_r\upharpoonright \mathcal{S}(X)\subseteq  G^s_r\upharpoonright \mathcal{S}(X)$. For this, consider $x,y\in \mathcal{S}(X)$ with $xG^r_ry$. Then there are $\alpha, \beta\in\{0,\dots, r\}^n$ such that $\alpha\cdot\beta=\vec 0$, $f^\alpha(x)=f^\beta(y)$ and $f^{\vec{r}}(x)\neq f^{\vec{r}}(y)$. Assume that $xG^s_ry$ does not hold. Then $f^{\vec{s}}(x)=f^{\vec{s}}(y)$. Denote this element by $z$. Then $f^\alpha(z)=f^\beta(z)$, and therefore $\alpha\sim_z\beta$. By the definition of $\mathcal{S}(X)$, the points $x, y, z$ are all stable, and thus $\sim_x$, $\sim_y$ and $\sim_z$ are the same. Thus, $\alpha\sim_x\beta$, which means that $f^\alpha(x)=f^\beta(x)$. Since $f^\alpha(x)=f^\beta(y)$, we get $f^\beta(x)=f^\beta(y)$. Since $\beta\in\{0,\dots, r\}^n$, we have $f^{\vec{r}}(x)=f^{\vec{r}}(y)$, contradicting our assumption. Thus, we must have $xG^s_ry$, and so $G^s_r\upharpoonright \mathcal{S}(X)=G^r_r\upharpoonright \mathcal{S}(X)$. 

By the claim, if $s\geq r$, then $H$ is $G^r_r$-independent. If $s<r$, then $G^r_r\subseteq G^s_r$, and so $H$ is also $G^r_r$-independent. 
\end{proof}

Before closing this subsection, we briefly touch upon a notion defined in \cite{ShinkoWeilacherYuCommutingFunctions} (for locally finite Borel graphs) that is even weaker than the strong Borel asymptotic separation index.

\begin{definition} Let $(X, \rho)$ be a Borel extended metric space. We say that $(X, \rho)$ has \emph{Borel asymptotic smooth separation index} at most $m$, denoted $\operatorname{assi}_B(X, \rho)\leq m$, if for any $r>0$ there is a smooth Borel subequivalence relation $E$ of $E_\rho$ such that every ball of radius $r$ meets at most $m+1$ many $E$-classes. 
\end{definition}

In other words, in the definition of $\operatorname{assi}_B(X,\rho)$ the equivalence relation $E$ is not required to be bounded. It is obvious that $\operatorname{assi}_B(X,\rho)\leq \sasi(X,\rho)$. It was shown in \cite[Lemma 5.10]{ShinkoWeilacherYuCommutingFunctions} that if $G=(X,R)$ is a locally finite Borel graph and $\rho$ is the graph metric of $G$, then
$$ \operatorname{assi}_B(X,\rho)\leq \operatorname{asi}_B(X,\rho)\leq 2\cdot \operatorname{assi}_B(X,\rho)+1. $$
Here we show a more general but similar result (which was suggested by Weilacher) with a similar proof.

\begin{theorem}\label{thm:assi} Let $(X, \rho)$ be a Borel extended metric space with $E_\rho$ countable. Then 
$$ \operatorname{assi}_B(X,\rho)\leq \sasi(X,\rho)\leq 2\cdot \operatorname{assi}_B(X,\rho)+1. $$
\end{theorem}

\begin{proof} We only show the inequality on the right. Assume that $\operatorname{assi}_B(X,\rho)=m<\infty$. Fix $r\in\mathbb{N}^+$. Let $E\subseteq E_\rho$ be a smooth Borel equivalence relation such that every $\rho$-ball of radius $r$ meets at most $m+1$ many $E$-classes. Let $s\colon X\to X$ be a Borel selector for $E$, and let $T=\{x\in X\colon s(x)=x\}$. 

Let $F\subseteq E$ be the Borel equivalence relation whose classes are of the form
$$ \{x\in C\colon 2jr\leq \rho(x,x_0)<2(j+1)r\} $$
for $x_0\in T$, $C=[x_0]_E$ and $j\in\mathbb{N}$. Then $F$ is smooth and $\rho$-bounded. Since every $\rho$-ball of radius $r$ meets at most two $F$-classes in an $E$-class, we have that every $\rho$-ball of radius $r$ meets at most $2(m+1)$ many $F$-classes. This gives $\sasi(X,\rho)\leq 2m+1$.
\end{proof}

Thus, the finiteness of $\operatorname{assi}_B(X,\rho)$ is the same as that of $\sasi(X,\rho)$, and the results in this section are applicable to $\operatorname{assi}_B(X,\rho)$ as appropriate. The following result generalizes \cite[Lemma 5.11]{ShinkoWeilacherYuCommutingFunctions}.

\begin{corollary} Let $(X,\rho)$ be a Borel extended metric space with $E_\rho$ countable. If $\operatorname{assi}_B(X,\rho)<\infty$, then 
$$ \sasd(X,\rho)=\operatorname{asdim}_B(X,\rho)=\operatorname{asdim}(X,\rho). $$
\end{corollary}

\begin{proof} By Theorem~\ref{thm:assi}, we have $\sasi(X,\rho)<\infty$. If $\operatorname{asdim}(X,\rho)<\infty$, then the conclusion holds by Theorem~\ref{thm: eqw}. If $\operatorname{asdim}(X,\rho)=\infty$, then the conclusion holds trivially. 
\end{proof}

\subsection{One, two, and \texorpdfstring{$n$}{n} functions}


In this subsection, we relate the Borel asymptotic separation index on the whole space to those on the free parts of subfamilies of the given functions.

We begin with the case of a single function.

\begin{lemma}\label{single function}
Let $X$ be a set and let $f\colon X\to X$ be a function.
Let $\rho$ be the graph metric of $G_f$.
Then $\operatorname{asdim}(X,\rho)\leq 1$.
\end{lemma}

\begin{proof}
For each connected component $C$ of $G_f$, fix a point $x_C\in C$ and let $h(x)=\rho(x,x_C)$ for $x\in C$.
We construct a spanning tree $T_C$ of $C$ rooted at $x_C$
as follows. For each $x\in C\setminus\{x_C\}$, choose
a neighbor $y$ of $x$ with $h(y)=h(x)-1$ and include
the edge $\{x,y\}$ in $T_C$.
Since $C$ contains at most one cycle, there is at most one edge of $C$ that does not belong to $T_C$.

Fix $r>0$.
For each $j\in\mathbb N$, let $A_j=\{x\in X\colon jr\leq h(x)<(j+1)r\}$.
For $i=0,1$, let $U_i=\bigcup_{j\in\mathbb N}A_{2j+i}$.
Since $h$ is $1$-Lipschitz, every $\F_r(U_i)$-class is contained in some $A_j$.

We show that $\diam(\F_r(U_i))\leq 9r$ for $i=0,1$.
Suppose that $x\ne y$ and $x\mathrel{\F_r(U_i)}y$.
Then there is a finite sequence $x=x_0,\dots,x_k=y$
in some $A_j$ such that $\rho(x_\ell,x_{\ell+1})\leq r$
for every $0\leq \ell<k$.
For each $0\leq \ell<k$, let $P_\ell$ be a shortest path
from $x_\ell$ to $x_{\ell+1}$ in $G_f$.
Let $P=\bigcup_{\ell<k}P_\ell$.
Since each $P_\ell$ has length at most $r$ and $h$ is
$1$-Lipschitz, we have $h(z)\geq (j-1)r$ for every
vertex $z$ of $P$.

Let $C$ be the connected component containing $x$ and $y$.
Since at most one edge of $P$ is not in $T_C$, the graph $P\cap T_C$ has at most two connected components.
For each connected component $D$ of $P\cap T_C$, we have $\diam_\rho(D\cap A_j)\leq 4r$.
Indeed, let $u,v\in D\cap A_j$ and let $w$ be the vertex of minimum height on the path from $u$ to $v$ in $D$.
Then $$\rho(u,v)\leq h(u)+h(v)-2h(w)\leq 4r.$$

If $x$ and $y$ lie in the same connected component of $P\cap T_C$, then $\rho(x,y)\leq 4r$.
Otherwise, let $D_0,D_1$ be the two connected components of $P\cap T_C$ containing $x$ and $y$, respectively.
Since $x_0\in D_0$ and $x_k\in D_1$, there is some $0\leq \ell<k$ such that $x_\ell\in D_0$ and $x_{\ell+1}\in D_1$.
Thus,
$$
\begin{aligned}
\rho(x,y)
&\leq \rho(x,x_\ell)
+\rho(x_\ell,x_{\ell+1})
+\rho(x_{\ell+1},y)\\
&\leq 4r+r+4r=9r.
\end{aligned}
$$
Therefore, $\diam(\F_r(U_i))\leq 9r$ for $i=0,1$, and hence $\mathrm{asdim}(X,\rho)\leq 1$.
\end{proof}


\begin{theorem} Let $X$ be a standard Borel space and let $f\colon X\to X$ be a countable-to-one Borel function. Let $\rho$ be the graph metric of $G_f$. Then the following statements are equivalent:
\begin{enumerate}
\item $\asi(X, \rho)<\infty$.
\item $\asd(X, \rho)\leq 1$.
\item $\asi(F_f(X), \rho\upharpoonright F_f(X))<\infty$.
\item $\asd(F_f(X), \rho\upharpoonright F_f(X))\leq 1$.
\end{enumerate}
\end{theorem}

\begin{proof} 
The implications $(2)\Rightarrow(4)\Rightarrow(3)$ are obvious. 
For notational simplicity, we use $\rho$ to also denote the restrictions of $\rho$ on Borel subsets. 

$(1)\Rightarrow(2)$. 
By Proposition~\ref{prop:ctb to one sasd=asd}, we have
$\sasi(X,\rho)=\asi(X,\rho)<\infty$.
By Theorem~\ref{thm: eqw} and  Lemma~\ref{single function}, we have
$\asd(X,\rho)=\operatorname{asdim}(X,\rho)\leq 1$.

$(3)\Rightarrow(1)$. Define $P_f(X)=\{x\in X\colon \exists k\in\mathbb{N}^+\ f^k(x)=x\}$. Then for any $x\in X$, $[x]_{E_f}\cap P_f(X)$ is finite. Thus, $\asi(P_f(X), \rho)=0$. Since $F_f(X)\cup P_f(X)$ is a Borel complete section for $E_f$, and 
$$ \asi(F_f(X)\cup P_f(X), \rho)<\infty, $$
we have $\asi(X, \rho)<\infty$ by Theorem~\ref{thm:asieq}.
\end{proof}

We next consider the case of two commuting functions.

\begin{theorem} Let $X$ be a standard Borel space and let $f, g\colon X\to X$ be commuting countable-to-one Borel functions. Let $\rho_f, \rho_g, \rho$ be the graph metrics of $G_f, G_g$ and $G_{f, g}$, respectively. Then the following statements are equivalent:
\begin{enumerate}
\item $\asi(X, \rho)<\infty$.
\item $\asi(F_f(X), \rho_f\upharpoonright F_f(X))<\infty$, $\asi(F_g(X), \rho_g\upharpoonright F_g(X))<\infty$, and $\asi(F_{f,g}(X), \rho\upharpoonright F_{f,g}(X))<\infty$.
\end{enumerate}
\end{theorem}

\begin{proof} For notational simplicity, we use $\rho_f, \rho_g, \rho$ to also denote their restrictions to Borel subsets. 

$(1)\Rightarrow(2)$. Assume $\asi(X, \rho)=m<\infty$. Then $\asi(F_{f,g}(X), \rho)\leq m<\infty$. By symmetry, it suffices to show $\asi(F_f(X), \rho_f)\leq 2m+1<\infty$. 

Note that $\rho(x,y)\leq \rho_f(x,y)$ for any $x,y\in X$. Thus, for any $r>0$, we have $B_{\rho_f}(x,r)\subseteq B_{\rho}(x,r)$. Now fix $r\in\mathbb{N}^+$ and let $E$ be a $\rho$-bounded Borel equivalence relation on $X$ such that every $\rho$-ball of radius $r$ meets at most $m+1$ many $E$-classes. It follows that every $\rho_f$-ball of radius $r$ meets at most $m+1$ many $E$-classes. The issue is that $E$ might not be $\rho_f$-bounded. 

Let $H=E\cap E_{\rho_f}$. Then $H$ is $\rho$-bounded. By Proposition~\ref{prop:ctb to one sasd=asd}, $H$ is smooth. Let $s\colon X\to X$ be a Borel selector for $H$, and let $T=\{x\in X\colon s(x)=x\}$.  Since $H\subseteq E_{\rho_f}$, we have that $\rho_f(x, s(x))<\infty$ for any $x\in X$. Let $F\subseteq H$ be the Borel equivalence relation whose classes are of the form
$$ \{x\in C\colon 2jr\leq \rho_f(x, x_0)<2(j+1)r\} $$
for $x_0\in T$, $C=[x_0]_H$ and $j\in\mathbb{N}$.  Then $F$ is smooth and $\rho_f$-bounded. Since every $\rho_f$-ball of radius $r$ meets at most $m+1$ many $H$-classes, and meets at most two $F$-classes in each such $H$-class, we conclude that $\sasi(X, \rho_f)\leq 2m+1$. Thus, $\asi(F_f(X), \rho_f)\leq 2m+1<\infty$ as required.

$(2)\Rightarrow(1)$. By Theorem~\ref{thm:asieq}, it suffices to show $\asi(\mathcal{S}(X),\rho)<\infty$.

Define
$$\begin{array}{rcl}
X_1&=& F_{f,g}(X), \\
X_2&=& \mathcal{S}(X)\cap (F_f(X)\setminus F_{f,g}(X)), \\
X_3&=& \mathcal{S}(X)\cap (F_g(X)\setminus F_f(X)),\\
X_4&=& \mathcal{S}(X)\setminus (F_f(X)\cup F_g(X)).
\end{array}
$$
Since $F_{f,g}(X)\subseteq F_f(X)\cap F_g(X)$ and $F_{f,g}(X)\subseteq \mathcal{S}(X)$, we have that 
$$\mathcal{S}(X)=X_1\sqcup X_2\sqcup X_3\sqcup X_4. $$
Moreover, each $X_i$, $i=1,2,3,4$, is an $(E_{f,g}\upharpoonright \mathcal{S}(X))$-invariant Borel subset of $\mathcal{S}(X)$. By our assumption, $\asi(X_1,\rho)<\infty$. 

Now we show that $\asi(X_2,\rho)\le 1$. First note that, for any $x\in X_2$, there exist distinct $(a,b), (c,d)\in\mathbb{N}^2$ such that $f^ag^b(x)=f^cg^d(x)$. Since $X_2$ is $\mathbb{N}^2$-invariant and $X_2\subseteq F_f(X)$, we must have $b\neq d$. Without loss of generality, assume $b>d$. Then we have $f^ag^{b-d}(x)=f^c(x)$. In fact, we have $f^ag^{b-d}(g^d(x))=f^c(g^d(x))$, which means $(a, b-d)\sim_{g^d(x)}(c,0)$. Since $x\in \mathcal{S}(X)$ and therefore $\sim_{g^d(x)}$ and $\sim_x$ are the same, we have $(a, b-d)\sim_x(c,0)$.

For $a, c\in\mathbb{N}$ and $q\in\mathbb{N}^+$, define
$$ A_{a,c,q}=\{x\in X_2\colon f^ag^q(x)=f^c(x)\}. $$
Then each $A_{a,c,q}$ is an $(E_{f,g}\upharpoonright \mathcal{S}(X))$-invariant Borel subset of $\mathcal{S}(X)$, and
$$ X_2=\bigcup_{a, c\in\mathbb{N}, q\in\mathbb{N}^+}A_{a,c,q}. $$
Enumerating these sets as $\{A_k\}_{k\in\mathbb{N}}$ and letting $B_k=A_k\setminus\bigcup_{j<k}A_j$ for $k\in\mathbb{N}$, we also have $X_2=\bigcup_{k\in\mathbb{N}}B_k$.

Fix a nonempty set $B_k$. Choose $a,c,q$ corresponding to $A_k$. Then for every $y\in B_k$, $f^ag^q(y)=f^c(y)$. Let $L=\max\{1, a+c\}$. Then for any $y\in B_k$, we have $\rho_f(y, g^q(y))\leq L$. Write $P(y)=\{g^j(y):0\leq j<q\}$. 
The following observations are also clear:
\begin{itemize}
\item for any $y,z\in B_k$, if $z=f(y)$, then $\rho_f(g^j(z), g^j(y))\leq 1\leq L$ for any $0\leq j<q$; 
\item for any $y, z\in B_k$, if $z=g(y)$, then each point of $P(z)$ is within $\rho_f$-distance $L$ of some point of $P(y)$, and conversely, since $\rho_f(y,g^q(y))\leq L$.
\end{itemize}
Now we claim that for any $x\in B_k$ and $r\in\mathbb{N}^+$,
$$ B_\rho(x,r)\cap B_k\subseteq \bigcup_{j=0}^{q-1}B_{\rho_f}(g^j(x), Lr). $$
To prove the claim, consider $y\in B_k$ with $\rho(x,y)\leq r$. Since $B_k$ is $\mathbb{N}^2$-invariant, we know that the graph metric on  $B_k$ is $\rho\upharpoonright B_k$. Consequently, there is a path $x=x_0,\dots, x_\ell=y$ in $B_k$ of length $\ell\leq r$ such that for each $0\leq \lambda<\ell$, $x_\lambda$ and $x_{\lambda+1}$ are adjacent in $G_{f,g}$. By the observations, we know that for each $0\leq \lambda<\ell$, each point of $P(x_{\lambda+1})$ is within $\rho_f$-distance $L$ of some point of $P(x_\lambda)$. By the triangle inequality, we obtain an element of $\{x, \dots, g^{q-1}(x)\}$ within $\rho_f$-distance $Lr$ of $y$. This proves the claim.

Now assume $\asi(F_f(X), \rho_f)=m<\infty$. Since $B_k\subseteq F_f(X)$, we have that for each $k\in\mathbb{N}$, $\asi(B_k, \rho_f)\leq m<\infty$. Then for any $r\in\mathbb{N}^+$, there is a $\rho_f$-bounded Borel equivalence relation $E_k$ on $B_k$ such that each $\rho_f$-ball of radius $Lr$ meets at most $m+1$ many $E_k$-classes. Since $\rho\leq \rho_f$, $E_k$ is also $\rho$-bounded. By the above claim, each $\rho$-ball of radius $r$ in $B_k$ meets at most $q(m+1)$ many $E_k$-classes. Thus, we have $\asi(B_k,\rho)\leq q(m+1)-1$. 
By Theorem~\ref{thm:asileq1}, $\asi(B_k,\rho)\leq 1$
for every $k\in\mathbb N$.
Since the $B_k$ form an invariant Borel partition of $X_2$,
we have $\asi(X_2,\rho)\leq 1$.

Similarly, we also have $\asi(X_3, \rho)\leq 1$. 

Finally, we show $\asi(X_4,\rho)=0$. This is because, for any $x\in X_4$, there are $a, b\in\mathbb{N}$ and $p, q\in\mathbb{N}^+$ such that $f^{a+p}(x)=f^a(x)$ and $g^{b+q}(x)=g^b(x)$. From $x\in \mathcal{S}(X)$, we conclude that $f^p(x)=x$ and $g^q(x)=x$. Thus, $[x]_{E_\rho}\cap X_4=\{f^ig^j(x)\colon 0\leq i<p, 0\leq j<q\}$ is finite. This implies that $\asi(X_4,\rho)=0$.

We have thus shown that $\asi(\mathcal{S}(X), \rho)<\infty$, from which it follows that $\asi(X,\rho)<\infty$ according to Theorem~\ref{thm:asicompletesection} and the fact that $\mathcal{S}(X)$ is a Borel complete section of $E_\rho$.
\end{proof}

\begin{remark} Condition (2) in the above theorem cannot be improved to
\begin{enumerate}
\item[(2')] $\asi(F_f(X), \rho_f\upharpoonright F_f(X))<\infty$ and $\asi(F_g(X), \rho_g\upharpoonright F_g(X))<\infty$.
\end{enumerate}
In fact, consider $X=[\mathbb{N}]^{\mathbb{N}}\times \mathbb{N}$, $f(x,k)=(S(x), k+1)$ and $g(x,k)=(x,k+1)$. Then $F_{f,g}(X)=F_f(X)=F_g(X)=X$. For $r\in\mathbb{N}^+$, the set $H_r=\{(x,k)\in X\colon k\equiv 0\pmod{r+1}\}$ is a Borel $r$-forward-independent hitting set with bounded syndeticity for $G_f$ and $G_g$. Thus, $\sasi(X,\rho_f)=\sasi(X, \rho_g)\le1$. But since 
$$ f(x,0)=(S(x),1)=g(S(x),0), $$
we have $(x,0)\,(G_{f,g})_1\,(S(x),0)$ and thus $G_{S}$ can be viewed as a Borel subgraph of $(G_{f,g})_1$. Since $\chi_B(G_S)=\infty$, we get $\chi_B((G_{f,g})_1)=\infty$, and thus $\asi(X,\rho)=\infty$ by Theorems~\ref{gfeq} and \ref{thm:asieq}, since $F_{f,g}(X)=X$.
\end{remark}

\begin{remark}
We learned from a private discussion with Jing Yu that there exist two commuting finite-to-one Borel functions $f,g\colon X\to X$ such that $\asi(X,\rho)<\infty$ and $\operatorname{asdim}(X,\rho)=\infty$, where $\rho$ is the graph metric of $G_{f,g}$.
Thus, unlike the case of a single function, the finiteness of the Borel asymptotic separation index is not equivalent to the finiteness of the Borel asymptotic dimension, even for two commuting finite-to-one Borel functions.
\end{remark}

We are now ready to consider the general case of
$n$ commuting functions.

\begin{theorem}\label{thm:58} Let $X$ be a standard Borel space, $n\in\mathbb{N}^+$, and let $f_1,\dots, f_n\colon X\to X$ be commuting countable-to-one Borel functions. Let $\rho$ be the graph metric of $G_{f_1,\dots, f_n}$. For every $I\subseteq \{1,\dots, n\}$, let $F_I(X)$ be the free part of $G_I=G_{\{f_i\colon i\in I\}}$, and let $\rho_I$ be the corresponding graph metric. Then the following statements are equivalent:
\begin{enumerate}
\item $\asi(X,\rho)<\infty$.
\item $\asi(F(X), \rho\upharpoonright F(X))<\infty$ and for all $I\subseteq\{1,\dots, n\}$ with $|I|=n-1$, $\asi(X,\rho_I)<\infty$.
\item For every nonempty $I\subseteq\{1,\dots,n\}$, $\asi(F_I(X), \rho_I\upharpoonright F_I(X))<\infty$.
\item For every nonempty $I\subseteq\{1,\dots, n\}$, $\asd(F_I(X), \rho_I\upharpoonright F_I(X))\leq |I|$.
\end{enumerate}
\end{theorem}

\begin{proof} For notational simplicity, we use $\rho$ and $\rho_I$ to denote also the restrictions of $\rho$ and $\rho_I$, respectively, to Borel subsets. 

We claim that if $J\subseteq I\subseteq\{1,\dots, n\}$ are nonempty and $\asi(X, \rho_I)<\infty$, then $\asi(X, \rho_J)\leq 2\cdot\asi(X, \rho_I)+1$.

Assume that $\asi(X, \rho_I)=m<\infty$. A basic fact is that $\rho_I(x,y)\leq \rho_J(x,y)$ for any $x, y\in X$. Thus, for any $r>0$ and $x\in X$, $B_{\rho_J}(x, r)\subseteq B_{\rho_I}(x,r)$. Now fix $r\in\mathbb{N}^+$ and let $E$ be a $\rho_I$-bounded Borel equivalence relation such that every $\rho_I$-ball of radius $r$ meets at most $m+1$ many $E$-classes. Then every $\rho_J$-ball of radius $r$ also meets at most $m+1$ $E$-classes. Let $H=E\cap E_{\rho_J}$. Then $H$ is $\rho_I$-bounded. By Proposition~\ref{prop:ctb to one sasd=asd}, $H$ is smooth. Let $s\colon X\to X$ be a Borel selector for $H$ and let $T=\{x\in X\colon s(x)=x\}$. Since $H\subseteq E_{\rho_J}$, we have that $\rho_J(x,s(x))<\infty$ for all $x\in X$. Now let $F\subseteq H$ be the Borel equivalence relation whose classes are of the form
$$ \{x\in C\colon 2jr\leq \rho_J(x,x_0)<2(j+1)r\} $$
for $x_0\in T$, $C=[x_0]_{H}$ and $j\in\mathbb{N}$. Then $F$ is smooth and $\rho_J$-bounded. Since every $\rho_J$-ball of radius $r$ meets at most $m+1$ many $H$-classes, we have that every $\rho_J$-ball of radius $r$ meets at most $2(m+1)$ many $F$-classes. This shows $\asi(X, \rho_J)\leq 2m+1$ as claimed.

Now $(1)\Rightarrow(2)$ and $(2)\Rightarrow(3)$ follow from the above claim.

$(3)\Rightarrow(4)$. Let $I\subseteq\{1,\dots, n\}$ be nonempty. Then by Proposition~\ref{prop:ctb to one sasd=asd}, $$\sasi(F_I(X),\rho_I)=\asi(F_I(X), \rho_I)<\infty.$$ By Theorem~\ref{thm: eqw} and Proposition~\ref{functionasd}, we have that $$\asd(F_I(X), \rho_I)=\operatorname{asdim}(F_I(X), \rho_I)\leq |I|.$$

$(4)\Rightarrow(1)$. By Theorem~\ref{thm:asieq}, it suffices to show $\asi(\mathcal{S}(X),\rho)<\infty$. 

Enumerate all subsets of $\{1,\dots, n\}$ as $I_1,\dots, I_{2^n}$ such that $I_1=\{1,\dots, n\}$, $I_{2^n}=\varnothing$, and 
$$ |I_1|\geq |I_2|\geq \cdots\geq |I_{2^n}|. $$
We use the convention that $F_{\varnothing}(X)=X$. Inductively define, for $1\leq k\leq 2^n$,
$$ X_k=\mathcal{S}(X)\cap \Big( F_{I_k}(X)\setminus \bigcup_{j<k}F_{I_j}(X)\Big). $$
Then $\mathcal{S}(X)=\bigcup_{k=1}^{2^n}X_k$ is a disjoint union, and each $X_k$ is an $(E_\rho\upharpoonright \mathcal{S}(X))$-invariant subset of $\mathcal{S}(X)$.

It suffices to verify that $\asi(X_k, \rho)<\infty$ for all $1\leq k\leq 2^n$. For $k=1$, $X_1=F(X)$; by our assumption, $\asi(X_1,\rho)\leq \asd(X_1,\rho)\leq n<\infty$. For $k=2^n$, it is easy to see that for any $x\in X_{2^n}$, $[x]_{E_\rho}\cap X_{2^n}$ is finite; therefore $\asi(X_{2^n}, \rho)=0$. 

For the rest of the proof, fix $1<k<2^n$. By our construction of $X_k$, we have $X_k\subseteq F_{I_k}(X)$ and $X_k\cap F_{I_k\cup\{j\}}(X)=\varnothing$ 
for any $j\not\in I_k$. Thus, for any $x\in X_k$ and $j\not\in I_k$, there exist $\alpha, 
\beta\in\mathbb{N}^{I_k}$ and $a, b\in\mathbb{N}$ such that 
$(\alpha, a)\neq (\beta, b)$ and $f^\alpha f_j^a(x)=f^{\beta} f_j^b(x)$. 
Since $X_k$ is $\mathbb{N}^n$-invariant and $X_k\subseteq F_{I_k}(X)$, we must have $a\neq b$. Without loss of generality, assume $a>b$. Then a standard argument on $\mathcal{S}(X)$ shows that for any $y\in [x]_{E_\rho}\cap X_k$, $f^\alpha f_j^{a-b}(y)=f^\beta(y)$. 


For any $\alpha,\beta\in\mathbb N^{I_k}$, $j\notin I_k$
and $q\in\mathbb N^+$, define
$$
\begin{aligned}
A_{\alpha,\beta,q}^j
=\{x\in X_k\colon f^\alpha f_j^q(x)=f^\beta(x)\}.
\end{aligned}
$$
Enumerate all sets of the form
$$
\begin{aligned}
\bigcap_{j\notin I_k} A_{\alpha^j,\beta^j,q_j}^j,
\end{aligned}
$$
where $\alpha^j,\beta^j\in\mathbb N^{I_k}$
and $q_j\in\mathbb N^+$, as $\{A_\ell\}_{\ell\in\mathbb N}$. Then each $A_\ell$ is an
$(E_\rho\upharpoonright X_k)$-invariant Borel subset
of $X_k$, and $X_k=\bigcup_{\ell\in\mathbb N}A_\ell$.
Letting $B_\ell=A_\ell\setminus
\bigcup_{\lambda<\ell}A_\lambda$,
we still have $X_k=\bigcup_{\ell\in\mathbb N}B_\ell$.

For the rest of the proof, fix a nonempty set $B_\ell$. For any $j\not\in I_k$, there exist $\alpha^j, \beta^j\in \mathbb{N}^{I_k}$ and $q_j\in \mathbb{N}^+$ such that $f^{\alpha^j}f_j^{q_j}(x)=f^{\beta^j}(x)$ for all $x\in B_\ell$. Let $L=\max\bigl(\{1\}\cup\{\|\alpha^j\|_1+\|\beta^j\|_1:j\notin I_k\}\bigr)$. Then for any $x\in B_\ell$ and $j\not\in I_k$, $\rho_{I_k}(x, f_j^{q_j}(x))\leq L$. Let
$$ Q=\{\eta=(\eta_1,\dots, \eta_n)\in \mathbb{N}^n\colon \mbox{$\eta_i=0$ for $i\in I_k$, and $0\leq \eta_j<q_j$ for $j\not\in I_k$}\}. $$
For any $x\in B_\ell$, define
$$ P(x)=\{f^\eta(x)\colon \eta\in Q\}. $$
Then $P(x)\subseteq B_\ell$ and $|P(x)|\leq |Q|=\prod_{j\not\in I_k} q_j$.

We claim that for any $y, z\in B_\ell$, if $z=f_i(y)$ for some $1\leq i\leq n$, then each point of $P(z)$ is within $\rho_{I_k}$-distance $L$ of some point of $P(y)$, and conversely. In fact, if $i\in I_k$, then $\rho_{I_k}(f^\eta(z), f^\eta(y))\leq 1\leq L$ for all $\eta\in Q$. If $i\not\in I_k$, then $f^\eta(z)=f^{\eta+e_i}(y)$ for all $\eta\in Q$. Define
$$ \eta'=\left\{\begin{array}{ll} \eta+e_i, & \mbox{ if $\eta_i<q_i-1$,} \\ \eta-(q_i-1)e_i, & \mbox{ if $\eta_i=q_i-1$.} \end{array}\right. $$
Then $\eta'\in Q$. If $\eta_i<q_i-1$, then $f^{\eta}(z)=f^{\eta'}(y)$, and $f^{\eta}(z)\in P(y)$. If $\eta_i=q_i-1$, then $f^{\eta}(z)=f_i^{q_i}(f^{\eta'}(y))$, and 
$$ \rho_{I_k}(f^{\eta}(z), f^{\eta'}(y))\leq \rho_{I_k}(f_i^{q_i}(f^{\eta'}(y)), f^{\eta'}(y))\leq L. $$
This proves the claim. 

Next we claim that for any $x\in B_\ell$ and $r\in \mathbb{N}^+$,
$$ B_{\rho}(x, r)\cap B_\ell\subseteq \bigcup_{u\in P(x)} B_{\rho_{I_k}}(u, Lr). $$
For this, fix $r\in \mathbb{N}^+$ and let $y\in B_{\rho}(x,r)\cap B_\ell$ with $\rho(x,y)\leq r$. Then there is a path $x=x_0, \dots, x_t=y$ in $B_\ell$, where $t\leq r$ and for each $0\leq \tau<t$, $x_{\tau}$ and $x_{\tau+1}$ are adjacent in $G_{f_1,\dots, f_n}$. By repeatedly applying the preceding claim, we get that $y\in P(y)$ is within $\rho_{I_k}$-distance $tL\leq Lr$ of some point $u\in P(x)$, that is, $y\in B_{\rho_{I_k}}(u, Lr)$ as claimed.

Now we are ready to finish the argument for $\asi(X_k, \rho)\le 1$. By our assumption, we have $\asd(B_\ell, \rho_{I_k})\leq \asd(F_{I_k}(X), \rho_{I_k})\leq |I_k|$. Fix $r\in\mathbb N^+$. Let $E$ be a $\rho_{I_k}$-uniformly bounded Borel equivalence relation on $B_\ell$ such that each $\rho_{I_k}$-ball of radius $Lr$ meets at most $|I_k|+1$ many $E$-classes. Since $\rho\leq \rho_{I_k}$, $E$ is also $\rho$-uniformly bounded. By the above claim, for each $x\in B_\ell$, the ball $B_\rho(x,r)\cap B_\ell$ meets at most $|P(x)|(|I_k|+1)$ many $E$-classes. Thus,
$$ \asd(B_\ell, \rho)\leq |Q|(|I_k|+1)-1<\infty. $$
By Theorem~\ref{thm:asileq1}, $\asi(B_\ell,\rho)\leq 1$
for every $\ell\in\mathbb N$.
Since the $B_\ell$ form an invariant Borel partition of $X_k$,
we have $\asi(X_k,\rho)\leq 1$.
\end{proof}

\begin{remark} Condition (2) in the above theorem cannot be improved to 
\begin{enumerate}
\item[(2')] $\asi(F(X), \rho\upharpoonright F(X))<\infty$ and for all $I\subseteq\{1,\dots, n\}$ with $|I|=n-1$, $\asi(F_I(X),\rho_I\upharpoonright F_I(X))<\infty$.
\end{enumerate}
Indeed, consider $X=[\mathbb{N}]^{\mathbb{N}}\sqcup \mathbb{N}^n$ for $n\geq 3$, and for each $1\leq i\leq n$, 
$$ f_i(x)=\left\{\begin{array}{ll} S^i(x), & \mbox{ if $x\in [\mathbb{N}]^{\mathbb{N}}$,} \\ x+e_i, & \mbox{ if $x\in \mathbb{N}^n$.}\end{array}\right. $$
Then $[\mathbb{N}]^{\mathbb{N}}$ and $\mathbb{N}^n$ are $\mathbb{N}^n$-invariant Borel subsets, and for nonempty $I\subseteq \{1, \dots, n\}$, we have $F_I(X)=X$ if $|I|=1$ and $F_I(X)=\mathbb{N}^n$ if $|I|\geq 2$. In particular, since $F(X)=F_I(X)=\mathbb{N}^n$ for $I\subseteq\{1,\dots, n\}$ with $|I|=n-1$, we have that (2') holds. On the other hand, let $\rho$ be the graph metric of $G_{f_1,\dots, f_n}$ and $\rho_S$ be the graph metric on $([\mathbb{N}]^{\mathbb{N}}, S)$. Then for any $x, y\in [\mathbb{N}]^{\mathbb{N}}$, we have
$$ \rho(x,y)\leq \rho_S(x,y)\leq n\cdot\rho(x,y). $$
Thus, $\asi([\mathbb{N}]^{\mathbb{N}}, \rho)=\asi([\mathbb{N}]^{\mathbb{N}}, \rho_S)=\infty$, which implies that $\asi(X, \rho)=\infty$.
\end{remark}


Finally, we consider countably many commuting functions.
The following theorem strengthens Proposition~\ref{prop4.14} by replacing finite strong Borel asymptotic dimension with finite Borel asymptotic separation index.

\begin{theorem} Let $X$ be a standard Borel space, and let $\{f_i\}_{i\geq1}$ be a countable sequence of commuting countable-to-one Borel functions on $X$. Let $\rho_n$ be the graph metric on $G_{f_1,\dots, f_n}$. If $\asi(X, \rho_n)<\infty$ for every $n\in\mathbb{N}^+$, then $E_{\{f_i\}_{i\geq 1}}=\bigcup_{n\geq 1}E_{f_1,\dots, f_n}$ is hyperfinite.
\end{theorem}

\begin{proof}
Let $\mathcal{S}_n(X)$ be the set of stable points for $f_1,\dots, f_n$. Then for all $n\in\mathbb{N}^+$, $\rho_{n+1}\leq \rho_n$, each $E_{\rho_n}$ is countable, and $E_{\{f_i\}_{i\geq1}}=\bigcup_{n\geq 1}E_{\rho_n}$. 

By Theorem~\ref{thm:asieq}, we have $\sasd(\mathcal{S}_n(X), \rho_n\upharpoonright \mathcal{S}_n(X))\leq n$ for all $n\in\mathbb{N}^+$.
 Recall that for any $x\in X$, there exists $\vec{k}=(k,\dots, k)\in\mathbb{N}^n$ such that $f^{\vec{k}}(x)\in \mathcal{S}_n(X)$. For $x\in X$, define
$$ t_n(x)=\min\{k\in \mathbb{N}\colon f^{\vec{k}}(x)\in \mathcal{S}_n(X)\} \quad \mbox{ and } \quad T_n(x)=f^{\overrightarrow{t_n(x)}}(x). $$
Then $T_n\colon (X, \rho_n)\to (X,\rho_n)$ is $n$-Lipschitz. Let $h_n=T_n\cdots T_1$. Set $d_n(x,x)=0$ for every $x\in X$, and for distinct $x,y\in X$, define
$$ d_n(x,y)=\displaystyle\frac{\rho_n(h_n(x), h_n(y))}{n!}+1. $$
Then $d_n$ is a Borel extended metric on $X$.
Since $x\,E_{\rho_n}\,h_n(x)$ for every $x\in X$, we have $E_{d_n}=E_{\rho_n}=E_{f_1,\dots,f_n}$.
Moreover, for any distinct $x, y\in X$, 
$$\begin{array}{rcl} d_{n+1}(x,y)&=&\displaystyle\frac{\rho_{n+1}(h_{n+1}(x), h_{n+1}(y))}{(n+1)!}+1 \\ \\
&=& \displaystyle\frac{\rho_{n+1}(T_{n+1}(h_{n}(x)), T_{n+1}(h_{n}(y)))}{(n+1)!}+1 \\ \\
&\leq& \displaystyle\frac{(n+1)\cdot\rho_{n+1}(h_{n}(x), h_{n}(y))}{(n+1)!}+1 \\ \\
&\leq& \displaystyle\frac{\rho_{n}(h_{n}(x), h_{n}(y))}{n!}+1=d_n(x,y).
\end{array}
$$ 

We now show that $\sasd(X, d_n)\leq n$ for all $n\in\mathbb{N}^+$. 
Fix $r\in \mathbb{N}^+$. By $\sasd(\mathcal{S}_n(X), \rho_n\upharpoonright \mathcal{S}_n(X))\leq n$, we obtain a $\rho_n$-uniformly bounded smooth Borel equivalence relation $E$ on $\mathcal{S}_n(X)$ such that every $\rho_n$-ball of radius $n!\cdot r$ meets at most $n+1$ many $E$-classes. Define a Borel equivalence relation $F$ on $X$ by letting $x\,F\, y$ if and only if $h_n(x)\, E\, h_n(y)$. Since $h_n$ is Borel and $E$ is smooth, $F$ is also smooth. Then for distinct $x, y\in X$ with $x\, F\,y$, 
$$ d_n(x,y)=\displaystyle\frac{\rho_n(h_n(x), h_n(y))}{n!}+1\leq \displaystyle\frac{\operatorname{diam}_{\rho_n}([h_n(x)]_E)}{n!}+1. $$
Thus, $F$ is $d_n$-uniformly bounded.  It follows also that for any $x\in X$,
$$ h_n(B_{d_n}(x,r))\subseteq B_{\rho_n}(h_n(x), n!\cdot r)\cap \mathcal{S}_n(X). $$
Thus, every $d_n$-ball of radius $r$ meets at most $n+1$ many $F$-classes. 

We have thus shown that $\sasd(X,d_n)\leq n$ for every $n\in\mathbb N^+$.
Since $d_{n+1}\leq d_n$, it follows from Theorem~\ref{thm: sversionofcjm+} that $E_{\{f_i\}_{i\geq1}}=\bigcup_{n\geq1}E_{d_n}$
is hyperfinite.
\end{proof}

\section{Miscellaneous Results on Hyperfiniteness}

In this final section, we prove several results on the hyperfiniteness of equivalence relations generated by commuting Borel functions.

\subsection{Free parts versus nonfree parts}

Let $X$ be a standard Borel space, $n\in\mathbb{N}^+$, and $f_1, \dots, f_n\colon X\to X$ be commuting countable-to-one Borel functions. Let $\mathcal{F}=\{f_1,\dots, f_n\}$ and $E=E_{\mathcal{F}}=E_{f_1,\dots, f_n}$. Suppose the nonfree part $X\setminus F(X)$ is nonempty. We have the following analysis of the nonfree part.

First we set up some notation. For $\alpha=(\alpha_1,\dots, \alpha_n)\in\mathbb{N}^n$ and $\beta=(\beta_1,\dots, \beta_n)\in\mathbb{N}^n$,  we let
$$\langle \alpha, \beta\rangle=(\alpha_1, \beta_1,\dots, \alpha_n,\beta_n)\in \mathbb{N}^{2n}.$$
For notational simplicity, we write $+\infty$ for the unique element $(+\infty, \dots, +\infty)$ of $\{+\infty\}^{2n}$.
 Let $\lex$ denote the lexicographic order on $\mathbb{N}^{2n}\cup\{+\infty\}$.

\begin{lemma}\label{lem:hdef} For any $x\in X\setminus F(X)$, there exist $y\in [x]_E$ and distinct $\alpha, \beta\in \mathbb{N}^n$ such that $\alpha\cdot\beta=\vec{0}$ and $f^\alpha(y)=f^\beta(y)$.
\end{lemma}
 
\begin{proof} Since $x$ is in the nonfree part, there are distinct $\alpha', \beta'\in \mathbb{N}^n$ such that $f^{\alpha'}(x)=f^{\beta'}(x)$. Let $\eta=\min(\alpha', \beta')$. Let $\alpha=\alpha'-\eta$ and $\beta=\beta'-\eta$. Then $\alpha\neq\beta$ and $\alpha\cdot \beta=\vec{0}$. Let $y=f^\eta(x)$. Then $f^\alpha(y)=f^\beta(y)$.
\end{proof}

For each $x\in X\setminus F(X)$, define the \emph{height} of $x$, denoted $h(x)$, to be the $\lex$-least $\langle \alpha,\beta\rangle\in \mathbb{N}^{2n}$ such that $\alpha\neq\beta$, $\alpha\cdot\beta=\vec{0}$ and $f^\alpha(x)=f^\beta(x)$, if such $\alpha$ and $\beta$ exist; if no such $\alpha, \beta$ exist, we set $h(x)=+\infty$.

\begin{lemma}\label{lem:hdec} For any $x\in X\setminus F(X)$ and $1\leq i\leq n$, $h(f_i(x))\lex h(x)$.
\end{lemma}

\begin{proof} If $h(x)=+\infty$, then the inequality holds. Suppose $h(x)\slex +\infty$ and let $\alpha\neq \beta\in \mathbb{N}^n$ be such that $h(x)=\langle \alpha,\beta\rangle$. Then $f^\alpha(x)=f^\beta(x)$. Note that $f^\alpha(f_i(x))=f^\beta(f_i(x))$. Thus, $h(f_i(x))\lex h(x)$. 
\end{proof}


Define
$$ S=\{x\in X\setminus F(X)\colon h(x)\lex h(y)
\mbox{ for all $y\in [x]_E$}\}. $$
Clearly, $S$ is Borel.
It follows from Lemmas~\ref{lem:hdef} and \ref{lem:hdec}
that $S$ is hitting on $X\setminus F(X)$,
$h(x)\slex +\infty$ for all $x\in S$, and
$f_i(S)\subseteq S$ for each $1\leq i\leq n$.
Moreover, $h(x)=h(y)$ whenever $x,y\in S$ and $xEy$.

\begin{lemma} \label{lem:hpart}
There is a Borel partition $S_1,\dots,S_n$ of $S$ into
$E\upharpoonright S$-invariant sets such that, for each
$1\leq i\leq n$, every $E\upharpoonright S_i$-class is
a union of finitely many $E_i$-classes, where
$E_i=E_{\{f_j\colon j\ne i\}}\upharpoonright S_i$.
\end{lemma}

\begin{proof}
For each $x\in S$, suppose $h(x)=\langle \alpha,\beta\rangle$, where $\alpha=(\alpha_1,\dots,\alpha_n)$ and $\beta=(\beta_1,\dots,\beta_n)$.
Note that $\beta\neq\vec{0}$, and
set $t(x)$ to be the least $1\leq i\leq n$ such that $\beta_i\neq 0$. Define $$ S_i=\{x\in S\colon t(x)=i\}. $$
Then $S_1,\dots,S_n$ form a Borel partition of $S$ into $E\upharpoonright S$-invariant sets.

Fix $1\leq i\leq n$ and $x\in S_i$.
Again let $h(x)=\langle\alpha,\beta\rangle$.
Then $\alpha_j=\beta_j=0$ for all $1\leq j<i$ and $\alpha_i=0$.
We claim that for any $\xi\in\mathbb N^n$, there is $0\leq k<\beta_i$ such that $f^\xi(x)\in[f_i^k(x)]_{E_i}$.
To see this, fix $\xi\in\mathbb{N}^n$ and let $0\leq k<\beta_i$ be such that $k\equiv \xi_i\pmod{\beta_i}$. Then there is an $\eta\in\mathbb{N}^n$ with $\eta_i=0$ such that
$\eta+\xi=\eta'+s\beta$ for some $s\in \mathbb{N}$ and $\eta'\in\mathbb{N}^n$ with $\eta'_i=k$. Then $$ f^{\eta+\xi}(x)=f^{\eta'+s\beta}(x)=f^{\eta'+s\alpha}(x)\in [f^k_i(x)]_{E_i}. $$
Since $\eta_i=0$, we have $f^\xi(x)\in[f^k_i(x)]_{E_i}$.

Now for any $y\in [x]_E\cap S$, there are $\xi, \eta\in\mathbb{N}^n$ such that $f^\xi(x)=f^\eta(y)$. By increasing $\xi$ and $\eta$ we may assume without loss of generality that one can write $\eta=\eta'+s\beta$ for some $s\in \mathbb{N}$ and $\eta'\in\mathbb{N}^n$ with $\eta'_i=0$. Since $h(y)=h(x)$, we have $$ f^\xi(x)=f^\eta(y)=f^{\eta'+s\beta}(y)=f^{\eta'+s\alpha}(y)\in [y]_{E_i}. $$ This shows that $y\in [f^\xi(x)]_{E_i}=[f^k_i(x)]_{E_i}$ for some $0\leq k<\beta_i$.  Thus, $$[x]_E\cap S_i=\bigcup_{0\leq k<\beta_i}[f_i^k(x)]_{E_i}.$$
\end{proof}

In summary, if the nonfree part is nonempty, focusing on the nonfree part, we can find a Borel complete section $S$ and decompose it into finitely many $E\upharpoonright S$-invariant sets where on each set we may consider a function graph with exactly one of the original functions removed. The whole procedure stops only when all of the decomposants are free or all functions are removed, at which time each class is finite. Thus, we obtain the following result.

\begin{theorem}\label{thm:nonfree} Let $N\in\mathbb{N}^+$. Suppose for any $n<N$, for any standard Borel space $Y$ and commuting countable-to-one Borel functions $g_1,\dots, g_n\colon Y\to Y$, $E_{g_1,\dots, g_n}\upharpoonright F(Y)$ is hyperfinite.
Then for any standard Borel space $X$ and commuting countable-to-one Borel functions $f_1,\dots, f_N\colon X\to X$, $E_{f_1,\dots, f_N}\upharpoonright (X\setminus F(X))$ is hyperfinite.
\end{theorem}

\begin{proof} We prove the theorem by induction on $N$. 
The case $N=1$ follows from \cite[Section 8]{DoughertyJacksonKechris1994}.
We assume $N\geq 2$.  Fix a standard Borel space $X$ and commuting countable-to-one Borel functions $f_1,\dots, f_N\colon X\to X$. For notational simplicity, let $E=E_{f_1,\dots, f_N}$. We assume $X\setminus F(X)$ is nonempty.  


For any family of $N-1$ commuting countable-to-one Borel functions,
the generated relation is hyperfinite on the free part by assumption
and on the nonfree part by induction. Since these are invariant
Borel sets, the whole relation is hyperfinite.


Let $S$ be the Borel complete section of the nonfree part defined above, and let $S_1,\dots,S_N$ and $E_i$ be as in Lemma~\ref{lem:hpart}.
Since each $E_i$ is generated by $N-1$ commuting countable-to-one Borel functions, it is hyperfinite.
By Lemma~\ref{lem:hpart} and \cite[Proposition 1.3(vii)]{JacksonKechrisLouveau2002}, $E\upharpoonright S_i$ is hyperfinite for every $1\le i\le N$.
Since the $S_i$ form an invariant Borel partition of $S$, $E\upharpoonright S$ is hyperfinite. 
Thus $E\upharpoonright(X\setminus F(X))$ is hyperfinite by \cite[Proposition 5.2(4)]{DoughertyJacksonKechris1994}.
\end{proof}

The following corollaries are immediate.


\begin{corollary}\label{cor:nonfree}
For any $N\in\mathbb{N}^+$, the following statements are equivalent:
\begin{enumerate}
\item Every graph generated by $N$ commuting countable-to-one Borel functions is hyperfinite.
\item The free part of every graph generated by $n$ commuting countable-to-one Borel functions is hyperfinite for every $1\leq n\leq N$.
\item The nonfree part of every graph generated by $N+1$
commuting countable-to-one Borel functions is hyperfinite.
\end{enumerate}
\end{corollary}

\begin{corollary}\label{cor:2fs} Let $X$ be a standard Borel space and $f_1, f_2\colon X\to X$ be commuting countable-to-one Borel functions. Then $E_{f_1,f_2}$ is hyperfinite if and only if $E_{f_1,f_2}\upharpoonright F(X)$ is hyperfinite.
\end{corollary}

\subsection{U-amenability and hyperfiniteness}

	In this subsection, we show some results connecting u-amenability to hyperfiniteness. 

\begin{theorem}\label{thm: sasi uamen}
Let $(X, \rho)$ be a Borel extended metric space with $E_\rho$ countable. If $\sasi(X, \rho)<\infty$, then $E_\rho$ is u-amenable with respect to $\rho$.
\end{theorem}

\begin{proof} Assume that $\sasi(X, \rho)\leq m$ for some $m\in\mathbb{N}^+$. Then for $r>0$, there exists a bounded smooth Borel equivalence relation $E_r\subseteq E_\rho$ such that each ball with radius $r$ meets at most $m+1$ many $E_r$-classes. Let $s_r$ be a Borel selector of $E_r$. Let $T_r=\{y\in X\colon s_r(y)=y\}$. For $x\in X$ and $y\in T_r$, define
$$ h_r(x,y)=\max\big\{0, r-\rho(x, [y]_{E_r})\big\}. $$
Note that if $h_r(x,y)>0$, then $\rho(x, [y]_{E_r})<r$, that is, there exists $z\in [y]_{E_r}$ such that $\rho(x,z)<r$; thus $B_\rho(x,r)\cap [y]_{E_r}\neq\varnothing$. Therefore, $|\{y\in T_r\colon h_r(x,y)>0\}|\leq m+1$.

For any $x\in X$, let 
$$ H_r(x)=\displaystyle\sum_{y\in T_r} h_r(x,y). $$
Then $H_r(x)\geq r$, since $h_r(x, s_r(x))=r-\rho(x, [x]_{E_r})=r$. For $x\in X$ and $r>0$, define $\lambda_{r,x}\colon [x]_{E_\rho}\to \mathbb{R}_{\geq 0}$ by
$$ \lambda_{r,x}=\displaystyle\frac{1}{H_r(x)}\sum_{y\in T_r}h_r(x,y)\delta_y, $$
where 
$$ \delta_y(z)=\left\{\begin{array}{ll}
        1 & \mbox{if $y=z$;}\\
        0 & \mbox{otherwise.}
    \end{array}\right.$$
Then we have
$$ \|\lambda_{r, x}\|_1=\displaystyle\frac{1}{H_r(x)}\sum_{y\in T_r}h_r(x,y)=1. $$
Next we verify that for every $k>0$,
$$\sup_{\{(x,x')\in E_\rho\colon \rho(x,x')<k\}}\|\lambda_{r, x}-\lambda_{r,x'}\|_1\longrightarrow 0 \quad \mbox{ as $r\to\infty$.}$$
For this, let $k>0$ and $x, x'\in X$ with $\rho(x,x')<k$. 
Note that $h_r(x,y)=h_r(x',y)=0$ for every $y\in T_r\setminus[x]_{E_\rho}$.
For every $y\in T_r\cap[x]_{E_\rho}$, we have 
$$ \left|h_r(x,y)-h_r(x',y)\right|\leq \left|\rho(x,[y]_{E_r})-\rho(x',[y]_{E_r})\right|\leq \rho(x,x')\leq k. $$ 
Then
$$\begin{array}{rl} & \displaystyle\sum_{y\in T_r}\left| h_r(x,y)-h_r(x',y)\right| \\ \\
\leq &\displaystyle\sum_{y\in T_r,\ h_r(x,y)>0}\left| h_r(x,y)-h_r(x',y)\right|+
\sum_{y\in T_r,\ h_r(x',y)>0}\left| h_r(x,y)-h_r(x',y)\right| \\ \\
\leq & 2(m+1)\rho(x,x') \leq 2(m+1)k. 
\end{array}$$
Finally,
$$\begin{array}{rcl} \|\lambda_{r,x}-\lambda_{r,x'}\|_1 &=& \displaystyle\sum_{y\in T_r}\left|\frac{h_r(x,y)}{H_r(x)}-\frac{h_r(x',y)}{H_r(x')}\right| \\ \\
&\leq & \displaystyle\frac{1}{H_r(x)}\sum_{y\in T_r}\left| h_r(x,y)-h_r(x',y)\right| +\left|\frac{1}{H_r(x)}-\frac{1}{H_r(x')}\right| \sum_{y\in T_r} h_r(x',y) \\ \\
& =&  \displaystyle\frac{1}{H_r(x)}\sum_{y\in T_r}\left| h_r(x,y)-h_r(x',y)\right| + \frac{|H_r(x)-H_r(x')|}{H_r(x)} \\ \\
&\leq & 2 \displaystyle\frac{1}{H_r(x)}\sum_{y\in T_r}\left| h_r(x,y)-h_r(x',y)\right|  \\ \\
&\leq & \displaystyle\frac{4(m+1)k}{r}\longrightarrow 0 \quad \mbox{ as $r\to \infty$.}
\end{array}
$$
Thus, $E_\rho$ is u-amenable with respect to $\rho$.
\end{proof}

The following is an immediate corollary of Theorems~\ref{thm: sasi uamen} and \ref{thm: hyperuamenable}.

\begin{corollary} Let $(X, \rho)$ be a Borel extended metric space with $E_\rho$ countable. If $\sasi(X,\rho)<\infty$ and $E_\rho$ is treeable, then $E_\rho$ is hyperfinite.
\end{corollary}

Next we show that finitely many
commuting countable-to-one Borel functions
generate a u-amenable equivalence relation.
    
\begin{theorem}\label{gfuamenable}
  Let $X$ be a standard Borel space, $n\in\mathbb{N}^+$, and $f_1,\dots,f_n\colon X\to X$ be commuting countable-to-one Borel functions. Let $\rho$
be the graph metric of $G_{f_1,\dots,f_n}$. Then
$E=E_{f_1,\dots,f_n}$ is u-amenable with
respect to $\rho$.
\end{theorem}
\begin{proof}
    For $m\ge 1$, let $F_m=\{0,\dots,m-1\}^n$. 
    For $m\geq 1$ and $x\in X$, define $\lambda_{m,x}\colon [x]_E\to \mathbb{R}_{\geq 0}$ by 
$$
\lambda_{m,x}
=\frac{1}{m^n}\sum_{\alpha\in F_m}
\delta_{f^\alpha(x)},
$$
where 
$$ \delta_y(z)=\left\{\begin{array}{ll}
        1 & \mbox{if $y=z$;}\\
        0 & \mbox{otherwise.}
    \end{array}\right.$$
    Then for each $x\in X$, we have $$\|\lambda_{m,x}\|_1=\frac{\big|\{\alpha\in F_m:\ \exists z\in [x]_E,\,f^\alpha(x)=z\}\big|}{m^n}=\frac{|F_m|}{m^n}=1.$$ 
Fix $1\leq i\leq n$. We have
$$
\lambda_{m,f_i(x)}-\lambda_{m,x}=\frac{1}{m^n}\sum_{\alpha\in F_m}\left(\delta_{f_if^\alpha(x)}-\delta_{f^\alpha(x)}\right)
=\frac{1}{m^n}
\sum_{\substack{\alpha\in F_m\\\alpha_i=0}}
\left(\delta_{f_i^m f^\alpha(x)}
-\delta_{f^\alpha(x)}\right).
$$
Hence,
$$
\|\lambda_{m,f_i(x)}-\lambda_{m,x}\|_1
\leq \sum_{z\in[x]_E}\big|\lambda_{m,f_i(x)}(z)-\lambda_{m,x}(z)\big|\le\frac{2m^{n-1}}{m^n}=\frac{2}{m}.
$$
Consequently, for any $x,y\in X$
with $\rho(x,y)<\infty$, we have
$$
\|\lambda_{m,x}-\lambda_{m,y}\|_1
\le\frac{2\rho(x,y)}{m}.
$$
Thus, for every $r>0$,
$$
\sup_{\{(x,y)\in E:\rho(x,y)<r\}}
\|\lambda_{m,x}-\lambda_{m,y}\|_1
\le\frac{2r}{m}\longrightarrow0 \quad \mbox{ as $m\to \infty$.}
$$
Therefore, $E$ is u-amenable with
respect to $\rho$.
\end{proof}

Using the preceding theorem, we obtain
the following relationship between
hyperfiniteness and treeability for
countably many commuting Borel functions.


\begin{corollary}
Let $X$ be a standard Borel space, and let
$\{f_i\}_{i\ge1}$ be a countable sequence of commuting countable-to-one
Borel functions on $X$.
Then $E_{\{f_i\}_{i\ge1}}$ is hyperfinite if and
only if it is treeable.
\end{corollary}

\begin{proof}
For each $n\ge1$, let
$G_n=G_{f_1,\ldots,f_n}$, and let
$G=G_{\{f_i\}_{i\ge1}}$.
By Theorem~\ref{gfuamenable}, each $G_n$
is u-amenable.
Since $G_n\subseteq G_{n+1}$ and
$G=\bigcup_{n\ge1}G_n$, $E_G$ is hyper-u-amenable.
Thus, if $E_G$ is treeable, it is hyperfinite
by Theorem~\ref{thm: hyperuamenable}. 
The converse follows from the standard fact
that every hyperfinite Borel equivalence relation
is treeable.
\end{proof}

\subsection{Commuting finite-to-one Borel functions}
In this final subsection we give a sufficient condition for
hyperfiniteness of graphs generated by
commuting finite-to-one Borel functions.

\begin{theorem}\label{thm:finite to one}
Let $X$ be a standard Borel space, and let
$\{f_i\}_{i\ge1}$ be a countable sequence of
commuting finite-to-one Borel functions
on $X$.
Suppose that for every $i\ge1$ there is
a Borel function $\varphi_i\colon X\to\mathbb N^+$
such that $|f_i^{-1}(f_i(x))|\le \varphi_i(x)$, and $\varphi_i(f_j(x))=\varphi_i(x)$ for $i\ne j$ and $x\in X$.
Then $E_{\{f_i\}_{i\ge1}}$ is hyperfinite.
\end{theorem}
\begin{proof}
For each $m\ge1$ and $1\le i\le m$, let
$$
A_{i,m}=\{x\in X\colon \varphi_i(x)\le m\},
$$
and define
$$
f_{i,m}(x)=
\left\{\begin{array}{ll}
f_i(x)& \mbox{if $x\in A_{i,m}$;} \\
x&\mbox{otherwise.}
\end{array}\right.
$$
Then $f_{i,m}$ is a bounded-to-one Borel function.

For distinct $i,j\le m$, since $\varphi_i(f_j(x))=\varphi_i(x)$, we have
$$
x\in A_{i,m}
\iff f_j(x)\in A_{i,m}.
$$
Thus, a direct calculation shows that $f_{i,m}$ and
$f_{j,m}$ commute.

Let
$G_m=G_{f_{1,m},\ldots,f_{m,m}}$,
and let $\rho_m$ be its graph metric.
Since the sets $A_{i,m}$ increase to $X$ as $m\to\infty$ for each fixed $i$ with $m\ge i$,
 we have
$$
G_m\subseteq G_{m+1},
\qquad
G_{\{f_i\}_{i\ge1}}=\bigcup_{m\ge1}G_m.
$$

By Remark~\ref{remark}, we have
$\sasd(X,\rho_m)<\infty$ for every $m\ge1$.
Thus, Proposition~\ref{prop: increasingunion}
implies that $E_{\{f_i\}_{i\ge1}}$ is hyperfinite.
\end{proof}

As a direct application of
Theorem~\ref{thm:finite to one},
we obtain the following hyperfiniteness result
for the situation where a finite-to-one Borel function commutes with each member of a countable family of 
commuting Borel bijections.

\begin{corollary}
Let $X$ be a standard Borel space.
Let $g\colon X\to X$ be a finite-to-one Borel
function, and let $\{f_i\}_{i\ge1}$ be a countable sequence of 
commuting Borel bijections
of $X$. Suppose that $g\circ f_i=f_i\circ g$ for every $i$.
Then $E_{\{g\}\cup\{f_i\}_{i\ge1}}$ is hyperfinite.
\end{corollary}

We now introduce the notion of $*$-commuting functions, as studied in \cite{MaloneyWilis12}.

\begin{definition}
    Let $f,g$ be commuting functions on $X$. 
        We say that $f$ and $g$ are \emph{$*$-commuting} if for all $u,v\in X$ with $f(u)=g(v)$, there is a unique $x\in X$ such that $f(x)=v$ and $g(x)=u$. 
        A family of functions $\mathcal F$ is called \emph{$*$-commuting} if its members are pairwise $*$-commuting.   
\end{definition}

Theorem~\ref{thm:finite to one} also applies
to $*$-commuting finite-to-one  Borel functions, yielding the following
corollary.

\begin{corollary}
Let $X$ be a standard Borel space, and let
$\{f_i\}_{i\ge1}$ be a countable sequence of $*$-commuting 
finite-to-one Borel functions on $X$.
Then $E_{\{f_i\}_{i\ge1}}$ is hyperfinite.
\end{corollary}

\begin{proof}
For every $i\ne j$ and $x\in X$,
the $*$-commuting property implies that
$$
f_j\colon f_i^{-1}(x)
\longrightarrow f_i^{-1}(f_j(x))
$$
is a bijection. Hence,
$$
|f_i^{-1}(f_j(x))|=|f_i^{-1}(x)|.
$$
In particular, letting $\varphi_i(x)=|f_i^{-1}(f_i(x))|$, we have $\varphi_i(f_j(x))=\varphi_i(x)$ for all $i\neq j$.
The conclusion follows from
Theorem~\ref{thm:finite to one}.
\end{proof}





\bibliographystyle{amsalpha}
\bibliography{references}
\end{document}